\documentclass[a4paper,11pt]{article}
\usepackage[utf8]{inputenc}
\usepackage{geometry}
\usepackage{graphicx,graphics}
\usepackage{amsmath,amsthm,amsfonts}
\usepackage{comment}
\usepackage{cite}

\theoremstyle{plain}
\newtheorem{theorem}{Theorem}[section]
\newtheorem{lemma}[theorem]{Lemma}

\newtheorem{remark}[theorem]{Remark}
\newtheorem{proposition}[theorem]{Proposition}

\theoremstyle{definition}

\numberwithin{equation}{section}
\title{Concentration of solutions to Finsler double-phase problems with nonlocal reaction via  penalization method}

\author{Monti Das$^1$, Sweta Tiwari\footnote{Corresponding author (swetatiwari@iitg.ac.in). $^1$d.monti@iitg.ac.in   } \\
$^{1, *}$Department of Mathematics, 
Indian Institute of Technology Guwahati, Guwahati, India.\\ 
}
\date{}

\begin{document}
\maketitle
\sloppy
\begin{abstract}	 
	
The present paper is devoted to the study of the following Finsler double-phase problem involving a Choquard-type reaction:
\begin{equation*}
	\begin{aligned}
		&-\operatorname{div}\big(
		H(\nabla u)^{p-1}\nabla_\xi H(\nabla u)
		+a_\epsilon(x)H(\nabla u)^{q-1}\nabla_\xi H(\nabla u)
		\big) +V_\epsilon(x)\big(
		|u|^{p-2}u+a_\epsilon(x)|u|^{q-2}u
		\big)\\
		&\qquad \qquad \qquad \qquad \qquad \qquad=
		\left(\int_{\mathbb{R}^N}
		\frac{F(u(y))}{H^0(x-y)^\mu}\,dy\right)f(u)
		\quad\text{in }\mathbb{R}^N,
	\end{aligned}
\end{equation*}
where $N\geq 2$, $H:\mathbb{R}^N\to[0,\infty)$ is a Minkowski norm, $H^0$ denotes its dual norm, $1<p<q<N$, $q<\min\{2p,p^*\}$ with $p^*=\frac{Np}{N-p}$, $0<\mu<p$, and $\epsilon>0$ is a small parameter. The weight function $a:\mathbb{R}^N\to\mathbb{R}$ is continuous and nonnegative, with $a_\epsilon(x)=a(\epsilon x)$, while $V:\mathbb{R}^N\to\mathbb{R}$ is a positive potential satisfying a local minimum condition, with $V_\epsilon(x)=V(\epsilon x)$. The nonlinearity $f:\mathbb{R}\to\mathbb{R}$ is continuous with subcritical growth, and $F$ denotes its primitive. 
Under suitable assumptions on $a$, $V$, and $f$, we establish
the existence and multiplicity of positive solutions for
sufficiently small $\epsilon>0$ by combining the Nehari
manifold method, penalization technique, and
Lusternik--Schnirelmann category theory. Furthermore, we show that these solutions concentrate near the common minimum points of $V$ and $a$ as $\epsilon\to0$. We also establish uniform exponential decay estimates in terms of the dual Finsler norm $H^0$, without imposing additional differentiability or strict positivity assumptions on $a$.
\end{abstract}



\section{Introduction and main results}	
 In this paper, we investigate the existence, multiplicity, and concentration of positive solutions to the following anisotropic double-phase problem:
\begin{equation} \label{Finsdblcon1}
	\begin{aligned}
		&-\operatorname{div}\big( H(\nabla u)^{p-1} \nabla_\xi H(\nabla u) + a_\epsilon(x) H(\nabla u)^{q-1} \nabla_\xi H(\nabla u) \big)
		+ V_\epsilon(x)\big(|u|^{p-2}u+a_\epsilon(x)|u|^{q-2}u\big)\\
		&\qquad \qquad \qquad \qquad \qquad =\left(\int_{\mathbb{R}^N}\frac{F(u(y))}{H^0(x-y)^\mu}\,dy\right)f(u)
		\quad\text{in }\mathbb{R}^N,
	\end{aligned}
\end{equation}
where $N\geq 2$, $H:\mathbb{R}^N\to[0,\infty)$ is a positively homogeneous Minkowski norm, $\nabla_\xi$ denotes the gradient with respect to $\xi$, and $H^0$ denotes the dual Finsler norm. We assume that $1<p<q<N$, $q<\min\{2p,p^*\}$, where $p^*=\frac{Np}{N-p}$, $0<\mu<p$, and $\epsilon>0$ is a parameter. The function $a:\mathbb{R}^N\to\mathbb{R}$ is continuous, with $a_\epsilon(x)=a(\epsilon x)$, while $V:\mathbb{R}^N\to\mathbb{R}$ is the absorption potential, with $V_\epsilon(x)=V(\epsilon x)$, and $F$ denotes a primitive of the nonlinearity $f$.


The Finsler $p$-Laplacian, also known as the anisotropic
$p$-Laplacian, defined by
\[
\Delta_{H,p}u
=\operatorname{div}\big(
H(\nabla u)^{p-1}\nabla_\xi H(\nabla u)
\big),
\]
arises naturally in the Euler--Lagrange equation
associated with the energy functional
\[
E_H(u)=\frac{1}{p}\int_\Omega H(\nabla u)^p\,dx.
\]
In the isotropic case $H(\xi)=|\xi|$, it reduces to
the classical $p$-Laplacian and, in particular, to
the ordinary Laplacian when $p=2$.
This operator has attracted considerable attention
due to its applications in mathematical physics,
continuum mechanics, and materials science.
Its anisotropic structure is closely related to
the Wulff shape, also known as the equilibrium
crystal shape, which minimizes the anisotropic
surface energy $\int_{\partial\Omega}H(\nu)\,d\sigma$
among domains of prescribed volume, where $\nu$
denotes the outward unit normal to $\partial\Omega$.
This connection, originating from the classical
work of Wulff \cite{Wulff01}, plays an important role
in the study of anisotropic surface tensions and
crystalline structures. For further details on
the Finsler $p$-Laplacian and its geometric properties,
we refer to \cite{BCS, Xia19, WangXia11} and the references therein.


The principal operator in problem \eqref{Finsdblcon1}
is associated with the anisotropic double-phase
energy functional
\begin{equation}\label{umapstoint}
	u\mapsto\int_{\Omega}
	\big(H(\nabla u)^p+a(x)H(\nabla u)^q\big)\,dx,
\end{equation}
whose integrand
$\mathcal H(x,\xi)=H(\xi)^p+a(x)H(\xi)^q$
exhibits unbalanced $(p,q)$-growth, namely,
\[
C_1|\xi|^p\leq H(\xi)^p
\leq\mathcal H(x,\xi)
\leq C_2\big(1+H(\xi)^q\big)
\leq C_3\big(1+|\xi|^q\big),
\]
for some constants $C_1,C_2, C_3>0$.
The distinctive feature of this functional is that
its growth and ellipticity depend on the spatial
variable: it exhibits $p$-growth where $a(x)=0$
and $q$-growth where $a(x)>0$.
Thus, the energy density switches between two
different phases of elliptic behavior.
In the Euclidean setting, such functionals were first introduced by Zhikov \cite{Zhikov86} in the study of strongly anisotropic materials; see also the monograph by Zhikov--Kozlov--Oleinik \cite{ZhiKozOle94}. Subsequently, their regularity properties have been extensively investigated, particularly in the works of Baroni--Colombo--Mingione \cite{BarColMin18} and Colombo--Mingione \cite{ColMin15}. For earlier contributions to the regularity theory of functionals with nonstandard $(p,q)$-growth, we refer to Marcellini \cite{Marcellini91} and the references therein.


The nonlocal elliptic equation
\begin{equation}\label{eq:nonlocal-elliptic}
	-\epsilon^2\Delta u+V(x)u
	=\epsilon^{\mu-N}
	\left(\int_{\mathbb R^N}
	\frac{G(u(y))}{|x-y|^\mu}\,dy\right)g(u(x))
	\quad\text{in }\mathbb R^N,
\end{equation}
is commonly referred to as a Choquard-type equation.
In the classical three-dimensional Coulomb case,
its origin can be traced back to the pioneering
work of Pekar  \cite{Pekar54} in 1954, in connection
with the quantum theory of a polaron at rest.
The equation subsequently reappeared in 1976 in the work
of P. Choquard, in connection with an approximation to
the Hartree--Fock theory of a one-component plasma
(see \cite{Lieb96}). Since then, Choquard-type equations have
attracted considerable attention due to their
applications in mathematical physics, particularly
in the study of nonlocal interactions in
Bose--Einstein condensates (see \cite{FSPS99})
and the self-gravitational collapse of
quantum mechanical wave functions (see \cite{Pen98}).
For a comprehensive overview of the mathematical
theory of Choquard-type equations and related
developments, we refer the reader to \cite{MorSch17}
and the references therein.

Notice that if $u$ is a solution of
\eqref{eq:nonlocal-elliptic} and
$x_0\in\mathbb R^N$, then the function
$v(x)=u(x_0+\epsilon x)$ satisfies
\begin{equation}\label{eq:rescaled-choquard}
	-\Delta v+V(x_0+\epsilon x)v
	=\left(\int_{\mathbb R^N}
	\frac{G(v(y))}{|x-y|^\mu}\,dy\right)g(v(x))
	\quad\text{in }\mathbb R^N.
\end{equation}
This suggests that, as $\epsilon\to0$, the family
of suitably rescaled solutions of
\eqref{eq:nonlocal-elliptic} may converge to a
solution of the limiting problem
\begin{equation}\label{eq:limit-choquard}
	-\Delta v+V(x_0)v
	=\left(\int_{\mathbb R^N}
	\frac{G(v)}{|x-y|^\mu}\,dy\right)g(v)
	\quad\text{in }\mathbb R^N.
\end{equation}
Such an asymptotic behavior is known as the
semiclassical limit of the nonlocal Choquard
equation \eqref{eq:nonlocal-elliptic}.
For a survey on this topic, we refer to
\cite{AmbMal07, BenFor14} and the references therein.

The study of semiclassical states for the nonlinear Schr\"odinger equation
\begin{equation}\label{Schrodinger}
	-\epsilon^2\Delta u+V(x)u=g(u)
	\quad\text{in }\mathbb R^N,
\end{equation}
goes back to the pioneering work of Floer and Weinstein \cite{FloWei86}. Since then, considerable attention has been devoted to the existence, multiplicity, and concentration of semiclassical solutions under various assumptions on the potential and the nonlinearity; see, for instance, \cite{Rab92,DinLin07,FloWei86,GuiWei99,JeaTan04,DelFel96,DelFel98} and the references therein.

In the nonlocal setting, the question of the existence of semiclassical solutions to \eqref{eq:nonlocal-elliptic} was raised by Ambrosetti and Malchiodi \cite{AmbMal07}. Subsequently, Wei and Winter \cite{WeiWin09} constructed solutions concentrating near nondegenerate critical points of $V$ by means of the Lyapunov--Schmidt reduction method. Cingolani, Secchi and Squassina \cite{CinSecSqu10} established the existence of solutions concentrating around several minimum points of $V$ using a global penalization method. The penalization method, originally introduced by del Pino and Felmer \cite{DelFel96}, consists of suitably modifying the nonlinearity outside a prescribed bounded region to recover compactness of the associated variational functional. Later, Moroz and Van Schaftingen \cite{MorSch15} developed a nonlocal penalization technique to obtain solutions concentrating near local minima of $V$. Alves, Gao, Squassina and Yang \cite{AlvGaoSquYan17} investigated the existence, multiplicity, and concentration of semiclassical solutions for Choquard equations involving two variable potentials and critical growth. 



When $a(x)\equiv0$ and $H(\xi)=|\xi|$, problem \eqref{Finsdblcon1} reduces to the following
quasilinear Choquard equation involving the
$p$-Laplacian:
\begin{equation}\label{eq:quasilinear-choquard}
	-\Delta_p u+V_\epsilon(x)|u|^{p-2}u
	=\left(\int_{\mathbb R^N}
	\frac{F(u(y))}{|x-y|^\mu}\,dy\right)f(u(x))
	\quad\text{in }\mathbb R^N.
\end{equation}
For this class of problems, Alves and Yang \cite{AlvYan14}
established the existence and multiplicity of
semiclassical solutions concentrating near global
minimum points of $V$ by combining variational
methods with Lusternik--Schnirelmann category
theory. Subsequently, using the penalization
method, they extended these results to potentials
satisfying a local minimum condition (see \cite{AlvYan16}).


In the isotropic setting $H(\xi)=|\xi|$ and
$a(x)\equiv1$, the principal operator in
\eqref{Finsdblcon1} reduces to the classical
$(p,q)$-Laplacian. Several contributions have
addressed the existence, multiplicity, and
concentration of solutions for problems driven
by this operator. Under a global condition on
the potential $V$ introduced by Rabinowitz \cite{Rab92},
Ambrosio and Repov\v{s} \cite{AmbRep21} established
multiplicity and concentration results by
combining variational methods with
Lusternik--Schnirelmann category theory.
Subsequently, Ambrosio \cite{Amb23} investigated
the existence and concentration of solutions
under more general Berestycki--Lions type
assumptions on the nonlinearity, using
variational and penalization techniques.
In the presence of a nonlocal Choquard reaction,
Zhang, Zhang and R\u{a}dulescu \cite{ZhaZhaRad22b} established
the existence of ground state solutions,
together with multiplicity and concentration
results. For further related
developments, we refer to \cite{ZhaZhaRad22a, CosFig22} and the
references therein.


The study of double-phase problems in $\mathbb R^N$
is still relatively recent, with comparatively few
results concerning the existence and multiplicity
of solutions (see \cite{GeYua24, LiuDai20, Ste22, ZhaZuo26}). 
In this direction, Zhang, Zuo and R\u{a}dulescu \cite{ZhaZuoRad24}
investigated the multiplicity and concentration
of solutions for double-phase problems with local
nonlinearities. On the other hand, the literature on Finsler double-phase problems is still scarce. Finsler double-phase
problems were first studied by Farkas and Winkert
\cite{FarWin21}, who established the existence of a weak
solution in the presence of a singular nonlinearity
and critical growth. Subsequently, Garain and
Mukherjee \cite{GarMuk23} considered Finsler double-phase
problems involving singular and sign-changing
nonlinearities, proving the existence of two solutions
with opposite energy signs in the subcritical case
and one negative-energy solution in the critical case.
However, to the best of our knowledge, the semiclassical
concentration of solutions for Finsler double-phase
problems has not yet been investigated, even in the
single-phase case $a(x)\equiv0$. 
Motivated by the aforementioned works, we investigate, for the
first time, the existence, multiplicity, localized concentration,
and decay estimates of solutions to the Finsler double-phase
problem \eqref{Finsdblcon1} involving a nonlocal Choquard-type
reaction, using the Nehari manifold method, penalization
technique, and Lusternik--Schnirelmann category theory.

To formulate our main results, we impose the following assumptions on the weight function $a$ and the potential function $V$:
\begin{itemize}
	\item[$(A_0)$] $a: \mathbb{R}^N \to \mathbb{R}$ is a continuous, non-negative function such that $a \in L^\infty(\mathbb{R}^N)$;
	\item[$(V_1)$] $V: \mathbb{R}^N \to \mathbb{R}$ is continuous and there exists a constant $V_0 >0$ such that $V_0 = \inf_{x \in \mathbb{R}^N} V(x)$;
	\item[$(V_2)$] there exists an open and bounded set $\Lambda \subset \mathbb{R}^N$ such that 
	\[ V_0 = \inf_{x \in \Lambda} V(x) < \min_{x \in \partial \Lambda} V(x);\]
	\item[$(V_3)$] there exists $x_{\min} \in \Lambda$ such that $V_0 = V(x_{\min})$ and $a(x_{\min}) = \inf_{x \in \mathbb{R}^N} a(x) = a_0\ge0.$
\end{itemize}
We define the local minimum point set $\mathcal{O}= \{ x \in \Lambda : V_0 =V(x) \, \,\, \text{and } a_0= a(x)\}$. Without loss of generality, we may assume that $0 \in \mathcal{O}$. 

Furthermore, we assume that the nonlinearity $f$ satisfies the following conditions:
\begin{itemize}
	\item[$(f_1)$] $f: \mathbb{R}\to \mathbb{R}$ is a continuous function and $f(s) =0$ for all $s <0;$
	\item[$(f_2)$] $\lim_{s \to 0^+} \frac{f(s)}{s^{p-1}}=0;$
	\item[$(f_3)$] there exists $\tau \in (q, p_\mu^*)$ such that
	$ \lim_{s \to +\infty} \frac{f(s)}{s^{\tau -1}}=0, $
	where $p_\mu^*= \frac{p(N-\mu)}{2(N-p)};$
	\item[$(f_4)$] there exists $\theta > q$ such that
	\[ 0< \theta F(s) = \theta \int_{0}^{s} f(t)\, dt \le f(s) s \quad \text{for all } s >0;\]
	\item[$(f_5)$] $s \mapsto \frac{f(s)}{s^{q-1}}$ is increasing for all $s \in (0, \infty)$.
\end{itemize}




Our first result concerns the existence and localized
concentration of positive solutions and is stated as follows.
\begin{theorem}\label{MainTheorem1con1}
		Suppose that $(A_0)$, $(V_1)$--$(V_3)$ and
		$(f_1)$--$(f_5)$ hold. Then there exists $\epsilon_0>0$
		such that, for every $\epsilon\in(0,\epsilon_0)$,
		problem \eqref{Finsdblcon1} admits a positive solution
		$u_\epsilon$, which attains its global maximum at
		a point $z_\epsilon$.
		
		Setting $\widehat u_\epsilon(x)=u_\epsilon(x/\epsilon)$
		and $x_\epsilon=\epsilon z_\epsilon$, we have
		\[
		\lim_{\epsilon\to0}\operatorname{dist}(x_\epsilon,\mathcal O)=0
		\quad\text{and}\quad
		\lim_{\epsilon\to0}V(x_\epsilon)=V_0.
		\]
		
		Moreover, along a subsequence,
		$\widehat u_\epsilon(\epsilon x+x_\epsilon)\to u(x)$ as $\epsilon\to0$,
		where $u$ is a positive solution of the limit problem
		\[
		\begin{aligned}
			&-\operatorname{div}\big(
			H(\nabla u)^{p-1}\nabla_\xi H(\nabla u)
			+a_0H(\nabla u)^{q-1}\nabla_\xi H(\nabla u)
			\big) +V_0\big(|u|^{p-2}u+a_0|u|^{q-2}u\big)\\
			&\qquad \qquad \qquad \qquad \qquad=
			\left(\int_{\mathbb R^N}
			\frac{F(u(y))}{H^0(x-y)^\mu}\,dy\right)f(u(x))
			\quad\text{in }\mathbb R^N.
		\end{aligned}
		\]
		
		In addition, there exist constants $c,C>0$,
		independent of $\epsilon$, such that
		\[
		\widehat u_\epsilon(x)
		\leq C\exp\left(-\frac{c}{\epsilon}
		H^0(x-x_\epsilon)\right).
		\]
	
\end{theorem}

 In the second part of the paper,
we study the multiplicity of semiclassical solutions
to problem \eqref{Finsdblcon1} using
Lusternik-Schnirelmann category theory.
For $\delta>0$, let us define the set
\[
\mathcal{O}_\delta
=
\Big\{
x\in\mathbb{R}^N:
\operatorname{dist}(x,\mathcal{O})\le\delta
\Big\}.
\]

\begin{theorem}\label{Mainthm2Con1}
		Suppose that $(A_0)$, $(V_1)$--$(V_3)$ and
		$(f_1)$--$(f_5)$ hold. Then, for every $\delta>0$,
		there exists $\epsilon_\delta>0$ such that,
		for every $\epsilon\in(0,\epsilon_\delta)$,
		problem \eqref{Finsdblcon1} admits at least
		$\operatorname{cat}_{\mathcal O_\delta}(\mathcal O)$
		positive solutions.
		
		Furthermore, if $u_\epsilon$ denotes one of these
		solutions and $z_\epsilon\in\mathbb R^N$ is a global
		maximum point of $u_\epsilon$, then
		\[
		\lim_{\epsilon\to0}V(\epsilon z_\epsilon)=V_0.
		\]

\end{theorem}

 
 We briefly outline the main difficulties and the strategies employed in the proofs of Theorems \ref{MainTheorem1con1} and \ref{Mainthm2Con1}. The first difficulty stems from the anisotropic double-phase structure, whose growth depends on the possibly vanishing coefficient $a(x)$, together with the nonlocal Choquard interaction and the lack of compactness in $\mathbb{R}^N$. To overcome these difficulties, we work in a suitable Musielak--Orlicz--Sobolev framework and combine an anisotropic Hardy--Littlewood--Sobolev inequality with a penalization procedure. We then establish the Palais--Smale compactness condition for the modified functional and use the associated autonomous problem to identify the concentration points near the common minimum set $\mathcal{O}$.

An important part of our analysis concerns the decay behavior of solutions. Although uniform vanishing at infinity has been established for non-autonomous local double-phase problems (see \cite{ZhaZuoRad24}), obtaining a quantitative exponential decay estimate in the present setting requires further arguments. Indeed, the double-phase operator involves a spatially dependent coefficient $a(x)$, which is assumed to be merely continuous, nonnegative, and bounded. This prevents the direct application of the standard exponential-barrier method employed in \cite{ZhaZhaRad26}, since the usual construction of an exponential supersolution formally involves $\nabla a(x)$, whose existence and sign are not guaranteed under assumption $(A_0)$. To overcome this difficulty, we employ an alternative approach based on a Caccioppoli-type inequality, an iterative estimate for the exterior double-phase energy, and a local boundedness argument, without imposing additional regularity assumptions on $a$.

For the multiplicity result, the main difficulty arises from the mere continuity of $f$, which does not ensure that the Nehari set is a $C^1$ manifold. We therefore adapt the Nehari reduction method of Szulkin and Weth \cite{SzuWet10} to a positive cone defined on the whole space, reflecting the nonlocal character of the Choquard interaction. Combining this reduction with the barycenter construction of Benci--Cerami \cite{BenCer94} and Lusternik--Schnirelmann category theory, we obtain multiple solutions concentrating near $\mathcal{O}$.


\section{Notations and preliminaries}
In this section, we introduce the main properties and embedding results for Musielak--Orlicz--Sobolev spaces, together with the functional setting associated with Finsler double-phase operator. We begin with some basic concepts and properties of the Finsler--Minkowski norm that will be used throughout the paper.

Let $ H: \mathbb{R}^N \to [ 0, \infty) $ be a convex function of class $C^2( \mathbb{R}^N \setminus \{ 0\})$, which is even and positively homogeneous of degree 1, i.e. $ H(t \xi) = |t| H( \xi)$
for any $ t \in \mathbb{R}, \, \xi \in \mathbb{R}^N.$
We assume further that 
$ H( \xi) > 0 \, \, \, \text{for any} \, \, \xi \neq 0,$
and $\text{Hess}(H^2)$ is positive definite in $ \mathbb{R}^N \setminus \{ 0\}.$ The most well-known example is $ H( \xi) =  \Big( \sum_{i=1 }^{N} | \xi_i|^q  \Big)^{1/q}$ for $ q \in (1, \infty).$ By homogeneity of $H$, there exist constants $ 0< C_1 \le C_2< \infty$ such that
\begin{equation} \label{equivC12Hnorm}
	C_1 |\xi| \le H( \xi) \le C_2 |\xi| \quad \text{for any} \, \, \xi \in \mathbb{R}^N.
\end{equation}

Let $H^0$ be the support function of $K= \{ x \in \mathbb{R}^N : H(x) < 1\},$ which is defined by
\[ H^0 (x) = \sup_{ \xi \in K} \langle x, \xi \rangle.\] 
One can easily check that $ H^0 : \mathbb{R}^N \to [ 0, \infty) $ is also a convex and homogeneous function of class  $C^2 ( \mathbb{R}^N \setminus \{ 0\})$. Actually $H^0$ is dual to $H$ in the sense that 
\[ H^0(x) = \sup_{\xi \in \mathbb{R}^N \setminus \{ 0\} } \frac{\langle x, \xi \rangle}{H(\xi)}, \qquad  H(x) = \sup_{\xi \in \mathbb{R}^N \setminus \{ 0\} } \frac{\langle x, \xi \rangle}{H^0(\xi)}.  \]

\noindent
We consider the map 
$ \Phi : \mathbb{S}^{N-1} \to \mathbb{R}^N$ such that $\Phi ( \xi) = H_\xi ( \xi) .$
The image $ \Phi (\mathbb{S}^{N-1})$ is a smooth, convex hypersurface in $\mathbb{R}^N$, which is called the Wulff shape or equilibrium crystal shape of $H$ and $\Phi \big( \mathbb{S}^{N-1} \big) = \{ x \in \mathbb{R}^N : H^0 (x) =1\} $.
We denote $ \mathcal{W}_r (x_0) = \{ x \in \mathbb{R}^N : H^0 (x- x_0) \le r \}$,  a Wulff ball of radius $r$ with center at $x_0$
and $ \kappa_N = | \mathcal{W}_1 (0)|$, the Lebesgue measure of $ \mathcal{W}_1 (0).$

Next, we recall the following standard properties of the Finsler norm $H$ and its dual norm $H^0$ from \cite{Xia19, BCS}.
\begin{lemma}[see \cite{Xia19, BCS}]\label{LH}
 For every $ x, y, \xi \in {\mathbb{R}}^N \backslash \{0\}$ and $t \in \mathbb{R} \backslash \{0\}$ we have 
	\begin{itemize}
		\item[$(i)$]  $|H(x)-H(y)| \le H(x+y) \le H(x) + H(y) ;$
		\item[$(ii)$] $ \langle x , \nabla H(x) \rangle = H(x) $, $\, \, \langle x , \nabla H^0(x) \rangle = H^0(x); $
		\item[$(iii)$]  $ \nabla_\xi H(t \xi) = sgn(t) \nabla_\xi H( \xi) ; $
		\item[$(iv)$]  $ \frac{1}{C} \le |\nabla H(x) | \le C \,  $ and $ \, \frac{1}{C} \le |\nabla H^0(x) | \le C$ for some positive constant $C; $
		\item[$(v)$]  $ H( \nabla H^0 (x) ) =1, \, \,  H^0( \nabla H (x) ) =1;$
		\item[$(vi)$] $ \int_{ \partial \mathcal{W}_r (0)} \frac{1}{ | \nabla H^0 (x) |} \, ds = N \kappa_N r^{N-1} ( \text{co-area formula with respect to} \, H^0).$
	\end{itemize}
\end{lemma}

\begin{lemma}[see \cite{Xia19, BCS}] \label{SM}	
	Let $ 1< p < \infty$.  There exists a positive constant $C=C(p) $,  such that for every $x, y \in \mathbb{R}^N $,
	\begin{equation*}
		\langle H(x)^{p-1} \nabla_\xi H(x) - H(y)^{p-1} \nabla_\xi H(y), x-y \rangle \ge C H(x-y)^p \quad \text{ if } \, p \ge 2, 
	\end{equation*}
	and 
	\begin{equation*}	\langle H(x)^{p-1} \nabla_\xi H(x) - H(y)^{p-1} \nabla_\xi H(y), x-y \rangle \ge  C \frac{H(x-y)^2}{\big( H(x) + H(y) \big)^{2-p}} \quad \, \text{if} \,
		\, 1<p<2.
	\end{equation*}
\end{lemma}

\noindent
As a consequence of Lemma \ref{SM}, we have
\begin{equation}
	 \langle H(x)^{p-1} \nabla_\xi H(x) - H(y)^{p-1} \nabla_\xi H(y), x-y \rangle > 0, \quad  \text{for all }   x \neq y.
\end{equation}


For any $p \in [1, \infty]$, we denote by ${\lVert u \rVert}_{L^p(\mathbb{R}^N)}$ the standard norm in the usual Lebesgue space $L^p(\mathbb{R}^N)$. For any $p \in ({1, \infty})$, we denote by $W^{1, p}(\mathbb{R}^N)$ the usual Sobolev space endowed with the anisotropic Sobolev norm
\[ {\lVert u \rVert}_{1, H} = \left( \int_{\mathbb{R}^N} \big( H(\nabla u)^p + |u|^p \big) \, dx \right)^{\frac{1}{p}}. \]
We recall the following embedding property for the Sobolev space $W^{1, p}(\mathbb{R}^N)$.
\begin{lemma}[see \cite{Ada75}]
 If $p \in (1, N)$, then $W^{1, p}(\mathbb{R}^N)$ is continuously embedded in $L^s(\mathbb{R}^N)$ for every $s \in [p, p^*]$ and compactly embedded in $L_{\text{loc}}^s(\mathbb{R}^N)$ for every $s \in [p, p^*).$
\end{lemma}

We also recall the following Lions concentration compactness lemma, which is useful in establishing our main results.
\begin{lemma}[see \cite{AlvFig11}]\label{LemLionsconcomcon1}
	 Let $1< p< N$, and let $\{ u_n \}$ be a bounded sequence in $W^{1, p}(\mathbb{R}^N)$  satisfying
	\[ \lim_{n \to \infty} \sup_{y \in \mathbb{R}^N} \int_{B_R (y)} |u_n|^p \, dx =0 \]
	for some $R >0.$ Then $u_n \to 0$ in $L^s(\mathbb{R}^N)$ for every $s \in (p, p^*)$.
\end{lemma}

Now, we define the functions $\mathcal{H}_{a_\epsilon}: \mathbb{R}^N \times [0, \infty) \to [0, \infty)$ and $\mathcal{H}_{a_\epsilon, V_\epsilon}: \mathbb{R}^N \times [0, \infty) \to [0, \infty)$ by
\[ \mathcal{H}_{a_\epsilon}(x, t) = t^p + a_\epsilon (x) t^q \quad \text{and} \quad \mathcal{H}_{a_\epsilon, V_\epsilon}(x, t) = V_\epsilon(x)( t^p + a_\epsilon (x) t^q). \]
Let $L^{\mathcal{H}_{a_\epsilon}} (\mathbb{R}^N)$ be the Musielak--Orlicz--Lebesgue space defined by
\[ L^{\mathcal{H}_{a_\epsilon}} (\mathbb{R}^N) = \left\{ u: \mathbb{R}^N \to \mathbb{R} \, \, \, \text{measurable } : 
\int_{\mathbb{R}^N}   \mathcal{H}_{a_\epsilon} (x, |u|) \, dx < \infty \right\}, \]
equipped with the Luxemburg norm
\[ {\lVert u \rVert}_{\mathcal{H}_{a_\epsilon} } = \inf\left\{ \lambda >0 : \int_{\mathbb{R}^N} \mathcal{H}_{a_\epsilon}  \left(x, \left|\frac{u}{\lambda}\right|\right) \, dx  \le 1 \right\}. \]
Similarly, let $L^{\mathcal{H}_{a_\epsilon, V_\epsilon}} (\mathbb{R}^N)$ be the Musielak--Orlicz--Lebesgue space defined by
\[ L^{\mathcal{H}_{a_\epsilon, V_\epsilon}} (\mathbb{R}^N) = \left\{ u: \mathbb{R}^N \to \mathbb{R} \, \, \, \text{measurable } : 
\int_{\mathbb{R}^N}   \mathcal{H}_{a_\epsilon, V_\epsilon} (x, |u|) \, dx < \infty \right\},  \]
equipped with the Luxemburg norm
\[ {\lVert u \rVert}_{\mathcal{H}_{a_\epsilon, V_\epsilon} } = \inf\left\{ \lambda >0 : \int_{\mathbb{R}^N} \mathcal{H}_{a_\epsilon, V_\epsilon}  \left(x, \left|\frac{u}{\lambda}\right|\right) \, dx  \le 1 \right\}. \]

We introduce the weighted Musielak--Orlicz--Sobolev space
\[
E_{a_\epsilon}
=\left\{
u\in L^{\mathcal H_{a_\epsilon,V_\epsilon}}(\mathbb R^N):
H(\nabla u)\in L^{\mathcal H_{a_\epsilon}}(\mathbb R^N)
\right\}.
\]

The associated modular
$\varrho_\epsilon:E_{a_\epsilon}\to[0,\infty)$
is defined by
\[ \varrho_\epsilon (u) = {\lVert u \rVert}_{p, \epsilon}^p + {\lVert u \rVert}_{q, a_\epsilon}^q, \]
where 
\[ {\lVert u \rVert}_{p, \epsilon}^p  = \int_{\mathbb{R}^N} \big( H(\nabla u)^p + V_\epsilon (x) |u|^p \big) \, dx \, \, \,\,\, \text{and } \,\,\,  {\lVert u \rVert}_{q, a_\epsilon}^q  = \int_{\mathbb{R}^N}a_\epsilon (x) \big( H(\nabla u)^q + V_\epsilon (x) |u|^q \big) \, dx. \]

The space $E_{a_\epsilon}$ is endowed with the Luxemburg norm
\[
\|u\|_\epsilon
=\inf\left\{
\lambda>0:
\varrho_\epsilon\left(\frac{u}{\lambda}\right)\leq1
\right\},
\]
which is equivalent to the norm
\[
\|H(\nabla u)\|_{\mathcal H_{a_\epsilon}}
+\|u\|_{\mathcal H_{a_\epsilon,V_\epsilon}}.
\]

Clearly, $E_{a_\epsilon}$ is a separable and reflexive Banach space (see \cite{ColSqu16}), and the following embedding result holds.
\begin{lemma}[see \cite{LiuDai20}]\label{Eepslnemb}
	 $E_{a_\epsilon}$ is continuously embedded in $W^{1, p}(\mathbb{R}^N).$ Hence, $E_{a_\epsilon}$ is continuously embedded in $L^s(\mathbb{R}^N)$ for every $s \in [p, p^*]$ and compactly embedded in $L_{\text{loc}}^s(\mathbb{R}^N)$ for every $s \in [1, p^*).$
\end{lemma}

The following lemma summarizes the relationship between
the norm $\|\cdot\|_\epsilon$ and the modular
$\varrho_\epsilon$.
\begin{lemma} [see \cite{LiuDai18}]\label{reluepsrho}
 Assume that $(A_0)$ and $(V_1)$ hold. Then:
\begin{itemize}
	\item[$(i)$] if $u \neq 0,$ then ${\lVert u \rVert}_\epsilon = \lambda$ if and only if $\varrho_\epsilon \left(\frac{u}{\lambda}\right)=1 ;$
	\item[$(ii)$] ${\lVert u \rVert}_\epsilon <1 \, ( \text{resp.} >1, = 1)$ if and only if $\varrho_\epsilon (u) < 1  \, ( \text{resp.} >1, = 1);$
	\item[$(iii)$] if ${\lVert u \rVert}_\epsilon <1,$ then ${\lVert u \rVert}_\epsilon^q \le \varrho_\epsilon (u) \le {\lVert u \rVert}_\epsilon^p; $
	\item[$(iv)$] if ${\lVert u \rVert}_\epsilon >1,$ then ${\lVert u \rVert}_\epsilon^p \le \varrho_\epsilon (u) \le {\lVert u \rVert}_\epsilon^q; $
	\item[$(v)$] ${\lVert u \rVert}_\epsilon \to 0$ if and only if $\varrho_\epsilon \to 0;$
	\item[$(vi)$] ${\lVert u \rVert}_\epsilon \to \infty$ if and only if $\varrho_\epsilon \to \infty.$
\end{itemize}
\end{lemma}


The nonlocal interaction in Choquard type problems is governed by  the well-known  Hardy-Littlewood-Sobolev inequality \cite{LieLos01}.  It states that there exists a constant 
$C(N, \mu, t, s),$ independent of $\phi, \psi $ such that 
\begin{equation}\label{5hlsi}
	\int_{\mathbb{R}^N} \int_{\mathbb{R}^N} \frac{\phi(x) \psi(y)}{ |x-y|^\mu } \, dx dy \le C(N, \mu, t, s) {\lVert \phi \rVert}_{L^t (\mathbb{R}^N)} {\lVert \psi \rVert}_{L^s (\mathbb{R}^N)},
\end{equation}
where $1< t, s < \infty, \, 0< \mu <N$ with $ \frac{1}{t} + \frac{\mu }{N} + \frac{1}{s} =2, \,  \phi \in L^t ( \mathbb{R}^N)$ and $ \psi \in L^s ( \mathbb{R}^N)$.
Since problem \eqref{Finsdblcon1} involves a nonlocal nonlinearity, we establish an anisotropic version of the
Hardy-Littlewood-Sobolev inequality involving the Finsler type convolution kernel. More precisely, replacing the Euclidean distance by the Finsler distance $H^0$, we obtain the following anisotropic Hardy-Littlewood-Sobolev inequality.
\begin{proposition} \label{FHLS} ${(\text{Anisotropic Hardy-Littlewood-Sobolev Inequality}).}$
	Let $t, s > 1$ and $ 0< \mu <N$ with $ \frac{1}{t} + \frac{\mu}{N} + \frac{1}{s} =2, \, \, \phi \in L^t ( \mathbb{R}^N)$ and $ \psi \in L^s ( \mathbb{R}^N)$. There exists a constant 
	$C(N, \mu, t, s),$ independent of $\phi, \psi$ such that
	\[ \int_{\mathbb{R}^N} \int_{\mathbb{R}^N} \frac{\phi(x) \psi(y)}{ H^0(x-y)^\mu } \, dx dy \le C(N, \mu, t, s) {\lVert \phi \rVert}_{L^t (\mathbb{R}^N)} {\lVert \psi \rVert}_{L^s (\mathbb{R}^N)} .\]
\end{proposition} 	
\begin{proof}
	There exist positive constants $C_1$ and $C_2$ such that 
	\begin{equation}  \label{equivC12H0}
		 C_1 |\xi| \le H^0(\xi) \le C_2 |\xi|, \quad \text{for all } \, \xi \in \mathbb{R}^N.
	\end{equation}
	Consequently, 
	\begin{align*}
		\int_{\mathbb{R}^N} \int_{\mathbb{R}^N} \frac{\phi(x) \psi(y)}{ H^0(x-y)^\mu } \, dx dy 
		\le \frac{1}{C_1} \int_{\mathbb{R}^N} \int_{\mathbb{R}^N} \frac{\phi(x) \psi(y)}{  |x-y|^\mu } \, dx dy 
		\le C(N, \mu, t, s) {\lVert \phi \rVert}_{L^t (\mathbb{R}^N)} {\lVert \psi \rVert}_{L^s (\mathbb{R}^N)},
	\end{align*}
	where the last inequality follows from the Hardy-Littlewood-Sobolev inequality \eqref{5hlsi}.
\end{proof}

We note that, if $F(u)= |u|^\tau$ for some $\tau >0,$ Proposition \ref{FHLS} implies that the integral
\[  \int_{\mathbb{R}^N} \int_{\mathbb{R}^N} \frac{F(u(x)) F(u(y))}{H^0(x-y)^\mu} \, dx dy \]
is well defined provided $F(u) \in L^s(\mathbb{R}^N)$ for some $s >1$ satisfying $\frac{2}{s} + \frac{\mu}{N}=2.$ Since $u \in E_{a_\epsilon}$, in order to ensure that this integral is well defined, we require $s\tau \in [p, p^*]$ by Lemma \ref{Eepslnemb}. 

Moreover, we can infer from conditions $(f_2)$ and $(f_3)$ that, for any $\epsilon >0,$ there exists a constant $C=C(\epsilon)>0$ such that
\begin{equation} \label{fFinqptau1}
	|f(s)| \le \epsilon |s|^{p-1} + C(\epsilon) |s|^{\tau -1}  \quad \text{and} \quad 	|F(s)| \le \epsilon |s|^p + C(\epsilon) |s|^\tau.
\end{equation}

	\begin{remark}
		The Stein--Weiss inequality \cite{SteWei58} provides a
		weighted extension of the Hardy--Littlewood--Sobolev
		inequality. However, the presence of singular weights
		destroys the translation invariance of the associated
		nonlocal functional. Consequently, the usual
		concentration--compactness and energy-level comparison
		arguments cannot be directly applied to establish
		concentration near local or global minima of the potential.
		In particular, the interaction between the singular weights
		and the potential may influence the location of concentration
		points. Establishing semiclassical concentration results for
		problems involving the $p$-Laplacian or double-phase operators
		with Stein--Weiss-type reactions therefore remains an
		interesting open problem.
	\end{remark}


\section{The modified problem}
Since the energy functional associated with problem \eqref{Finsdblcon1} does not satisfy the Palais-Smale compactness condition under the local minimum assumption $(V_2)$, we do not treat problem \eqref{Finsdblcon1}  directly. Instead, we employ the penalization method introduced by del Pino and Felmer \cite{DelFel96} to construct a suitable modified problem whose associated energy functional satisfies the Palais-Smale condition.

To this end, we choose two positive constants $l_0$ and $d_0$ such that $f(d_0)= \frac{V_0}{l_0} d_0^{p-1},$ and define the truncated nonlinearity
\[ \tilde{f}(s)= \begin{cases}
&	f(s) \qquad \text{if } s \le d_0,\\
& \frac{V_0}{l_0} s^{p-1}  \quad \text{if } s >d_0.
\end{cases}\]
Let $g : \mathbb{R}^N \times \mathbb{R} \to \mathbb{R}$ be a Carath\'{e}odory function defined by
\[ g(x, s) = \begin{cases}
	&	\chi_\Lambda (x) f(s) +  (1- \chi_\Lambda (x)) \tilde{f}(s)  \quad \text{if } s >0,\\
	& 0  \qquad \qquad  \qquad \qquad \qquad  \qquad \quad \text{if } s \le 0,
\end{cases}  \]
where $\chi_\Lambda$ is the characteristic function on $\Lambda$. 
We further define $G(x, s) = \int_{0}^{s} g(x, t) \, dt.$ It then follows from assumptions $(f_1)$--$(f_5)$ that $g$ satisfies the following properties:
\begin{itemize}
	\item[$(g_1)$] $\lim_{s \to 0^+} \frac{g(x, s)}{s^{p-1}}=0$ uniformly for $x \in \mathbb{R}^N;$ 
	
	\item[$(g_2)$] $g(x, s) \le f(s)$ for all $x \in \mathbb{R}^N$ and $s > 0;$
	
	\item[$(g_3)$] $0< \theta G(x, s)\le g(x, s)s$  for every $x \in \Lambda$ and $s >0,$ and $0 \le p G(x, s) \le g(x, s) s \le \frac{V_0}{l_0} s^p$ for every $x \in \Lambda^c$ and $s >0;$ 
	
	\item[$(g_4)$] for every $x \in \Lambda, s \mapsto \frac{g(x, s)}{t^{q-1}}$ is increasing in $(0, \infty)$, and for every $x \in \Lambda^c, s \mapsto \frac{g(x, s)}{t^{p-1}}$ is increasing in $(0, d_0).$
\end{itemize}

Now, we consider the following modified problem
\begin{equation}\label{modiprbcon1}
		\begin{aligned}
		&- \text{div}\big( H(\nabla u)^{p-1} \nabla_\xi H(\nabla u) + a_\epsilon (x) H(\nabla u)^{q-1} \nabla_\xi H(\nabla u)  \big) +V_\epsilon (x) \big( |u|^{p-2} u + a_\epsilon(x) |u|^{q-2}u \big) \\
		&\qquad \qquad \qquad \qquad \qquad \qquad = \left( \int_{\mathbb{R}^N}  \frac{G_\epsilon(y, u)}{H^0(x-y)^\mu} \, dy \right) g_\epsilon(x, u) \quad \text{in} \, \, \mathbb{R}^N,
	\end{aligned}
\end{equation}
where $g_\epsilon (x, u)= g(\epsilon x, u)$ and $G_\epsilon (x, u)= G(\epsilon x, u).$
Suppose that $u$ is a solution of \eqref{modiprbcon1} satisfying
\[ u(x) < d_0 \, \, \, \text{for all } x \in \Lambda_\epsilon^c, \, \, \, \text{where } \Lambda_\epsilon= \{ x \in \mathbb{R}^N : \epsilon x \in \Lambda\}.\]
Then, we have $g_\epsilon (x, u)= f(u)$ and $G_\epsilon (x, u)= F(u)$. Hence, $u$ is a solution of problem \eqref{Finsdblcon1}.

We define the energy functional associated with the modified problem \eqref{modiprbcon1} by
\[ I_\epsilon (u) = \frac{1}{p} {\lVert u \rVert}_{p, \epsilon}^p + \frac{1}{q} {\lVert u \rVert}_{q, a_\epsilon}^q - \frac{1}{2} \int_{\mathbb{R}^N} \left( \int_{\mathbb{R}^N}  \frac{G_\epsilon(y, u)}{H^0(x-y)^\mu}\, dy   \right) G_\epsilon(x, u)\, dx.  \]
It is straightforward to verify that $I_\epsilon \in C^1(E_{a_\epsilon}, \mathbb{R})$, with its derivative given by
\begin{align*}  
	\langle I_\epsilon^\prime (u), \varphi \rangle & = \int_{\mathbb{R}^N} \Big( H(\nabla u)^{p-1} \nabla_\xi H(\nabla u) \nabla \varphi + a_\epsilon (x) H(\nabla u)^{q-1} \nabla_\xi H(\nabla u) \nabla \varphi \Big) \, dx \\
&\quad + \int_{\mathbb{R}^N} V_\epsilon (x) \big( |u|^{p-2} u + a_\epsilon (x) |u|^{q-2} u  \big) \varphi \, dx - \int_{\mathbb{R}^N} \left(\int_{\mathbb{R}^N} \frac{G_\epsilon (y, u)}{H^0(x-y)^\mu }\, dy  \right) g_\epsilon (x, u) \varphi \, dx,
 \end{align*}
for all $u, \varphi \in E_{a_\epsilon}$. Therefore, the solutions of problem \eqref{modiprbcon1}  correspond to the critical points of $I_\epsilon$.

We next verify that the functional $I_\epsilon$ satisfies the geometric conditions of the mountain-pass theorem.
\begin{lemma}\label{LemMPcon1}
The functional $I_\epsilon$ satisfies the following conditions: 
\begin{itemize}
	\item[$(i)$] there exist $\gamma, \rho >0$ such that $ I_\epsilon (u) \ge \gamma$ for every $u \in E_{a_\epsilon}$ with ${\lVert u \rVert}_\epsilon = \rho;$
	\item[$(ii)$] there exists $e \in E_{a_\epsilon}$ with ${\lVert e \rVert}_\epsilon >\rho$ such that $I_\epsilon (e)<0.$
\end{itemize}
\end{lemma}

\begin{proof}
$(i)$	In view of $(g_1)$--$(g_2)$, for every $\zeta >0$, there exists a constant $C(\zeta) >0$ such that
	\begin{equation}
		|G_\epsilon (x, s)| \le \zeta |s|^p + C(\zeta) |s|^\tau \quad \text{for all } x \in \mathbb{R}^N, \, s \in \mathbb{R}.
	\end{equation} 
	Then, by Proposition \ref{FHLS} and Lemma \ref{Eepslnemb}, we obtain
	\begin{equation} \label{GxGyinq}
		\begin{aligned}
			\left|   \int_{\mathbb{R}^N} \int_{\mathbb{R}^N} \frac{G_\epsilon (x, u) G_\epsilon (y, u)}{H^0(x-y)^\mu} \, dx dy\right| 
			& \le C(N, \mu, t, s) {\lVert G_\epsilon (x, u) \rVert}_{L^{\frac{2N}{2N-\mu}} (\mathbb{R}^N)}^2 \\
			& \le C(N, \mu, t, s, \zeta)  \left(   {\lVert u \rVert}_{L^{\frac{2Np}{2N-\mu}} (\mathbb{R}^N)}^{2p}   +   {\lVert u \rVert}_{L^{\frac{2N\tau}{2N-\mu}} (\mathbb{R}^N)}^{2\tau}  \right) \\
			& \le C_1(N, \mu, t, s, \zeta) \left( {\lVert u \rVert}_\epsilon^{2p} + {\lVert u \rVert}_\epsilon^{2\tau}  \right).
		\end{aligned}
	\end{equation}
Therefore, by Lemma \ref{reluepsrho}, for every $u \in E_{a_\epsilon}$ with ${\lVert u \rVert}_\epsilon <1$, we have
\begin{align*}
	I_\epsilon (u) & \ge  \frac{1}{p} {\lVert u \rVert}_{p, \epsilon}^p + \frac{1}{q} {\lVert u \rVert}_{q, a_\epsilon}^q - \frac{1}{2} C_1(N, \mu, t, s, \zeta) \left( {\lVert u \rVert}_\epsilon^{2p} + {\lVert u \rVert}_\epsilon^{2\tau}  \right)\\
	& \ge \frac{1}{q} \left( {\lVert u \rVert}_{p, \epsilon}^p + {\lVert u \rVert}_{q, a_\epsilon}^q \right) - C_1(N, \mu, t, s, \zeta) {\lVert u \rVert}_\epsilon^{2p} \\
	& \ge \frac{1}{q} {\lVert u \rVert}_\epsilon^{q}- C_1(N, \mu, t, s, \zeta) {\lVert u \rVert}_\epsilon^{2p}
\end{align*}
Since $q < 2p$,  there exist $\gamma, \rho>0$ with $\rho <1$ such that $I_\epsilon (u) \ge \gamma$ for every $u \in E_{a_\epsilon}$ satisfying $\lVert u \rVert_\epsilon = \rho.$

$(ii)$  We fix $u_0 \in E_{a_\epsilon}\setminus \{0\}$ such that $\text{supp}(u_0) \subset \Lambda_\epsilon$ and $u_0 \ge 0$ in $\mathbb{R}^N$.
Consider the function
\begin{align*}
	h(t)= \int_{\mathbb{R}^N} \int_{\mathbb{R}^N}  \frac{G_\epsilon (x, t u_0) G_\epsilon (y, t u_0)}{H^0(x-y)^\mu} \, dx dy = \int_{\mathbb{R}^N} \int_{\mathbb{R}^N}  \frac{F(t u_0(x)) F(t u_0(y))}{H^0(x-y)^\mu} \, dx dy.
\end{align*}
By assumption $(f_4)$, we obtain
\begin{equation} \label{hprimt}
	\begin{aligned}
	h^\prime (t) & = 2  \int_{\mathbb{R}^N} \int_{\mathbb{R}^N}  \frac{F(t u_0(x)) f(t u_0(y))  u_0(y)}{H^0(x-y)^\mu} \, dx dy \\
	& \ge \frac{2 \theta}{t}  \int_{\mathbb{R}^N} \int_{\mathbb{R}^N}  \frac{F(t u_0(x)) F(t u_0(y))}{H^0(x-y)^\mu} \, dx dy = \frac{2\theta}{t} h(t).
\end{aligned}
\end{equation}
Integrating \eqref{hprimt} over $[1, t]$ for $t>1$, we deduce that 
\[ h(t) \ge h(1) t^{2\theta}. \]
Consequently,
\[ I_\epsilon (t u_0) \le \frac{t^p}{p} {\lVert u_0 \rVert}_{p, \epsilon}^p  + \frac{t^q}{q} {\lVert u_0 \rVert}_{q, a_\epsilon}^q - \frac{h(1)}{2} t^{2\theta}.  \]
Since $\theta >q$, we have $2\theta >q$, and hence
\[  I_\epsilon (t u_0) \to -\infty \quad \text{as } t \to \infty.  \]
Taking $e = tu_0$ for $t>0$ sufficiently large, we conclude that condition $(ii)$ holds.
\end{proof}


According to Lemma \ref{LemMPcon1}, we can use a version of mountain-pass theorem without the Palais-Smale condition (see \cite{Wil96}) to obtain the existence of a Palais-Smale sequence $\{u_n\}$ at level $c_\epsilon$, namely
\[ I_\epsilon(u_n) \to c_\epsilon \quad \text{and} \quad I_\epsilon^\prime (u_n) \to 0,\]
where $c_\epsilon$ denotes the mountain-pass level of $I_\epsilon$, given by
\begin{equation} \label{cepsilondef}
	 c_\epsilon = \inf_{\gamma \in \Gamma} \max_{t \in [0, 1]} I_\epsilon (\gamma(t))  = \inf_{ u \in E_{a_\epsilon}  \setminus \{0\} }      \max_{t \ge 0} I_\epsilon (tu), 
\end{equation}
and 
\[  \Gamma = \left\{ \gamma \in C([0, 1], E_{a_\epsilon}) : \gamma (0) = 0, I_\epsilon (\gamma(1)) <0 \right\}. \]

We observe that, since $\text{supp}(u_0) \subset \Lambda_\epsilon,$  there exists a constant $c^* >0$, independent of $\epsilon, l_0, d_0$ such that
\[ c_\epsilon = \inf_{ u \in E_{a_\epsilon}  \setminus \{0\} } \max_{t \ge 0} I_\epsilon (tu) < c^*. \]

\begin{lemma} \label{LemPSseqbcon1}
	Let $\{ u_n\}$ be a Palais-Smale sequence for $I_\epsilon$ at the level $0 < c_\epsilon < c^*$. Then $\{ u_n\}$ is bounded in $E_{a_\epsilon}$ and ${\lVert u_n^- \rVert}_\epsilon =o_n(1)$. Moreover, for all sufficiently large
	$n\in\mathbb{N}$, we have
	\begin{equation} \label{rhoepstheinq}
		\varrho_\epsilon (u_n) \le \frac{q\theta}{\theta -q} (c^* +1).
	\end{equation}
\end{lemma}

\begin{proof}
	Let $\{u_n\}$  be a Palais-Smale sequence of $I_\epsilon$ at the level $0< c_\epsilon < c^*$. Then, by $(g_3)$, we have
	\begin{equation} \label{rhoepsb1}
		\begin{aligned}
			c^* + o_n(1) \lVert u_n \rVert_\epsilon & \ge I_\epsilon (u_n) - \frac{1}{\theta} \langle I_\epsilon^\prime (u_n), u_n \rangle \\
			& = \left(\frac{1}{p} - \frac{1}{\theta}\right) \lVert u_n \rVert_{p, \epsilon}^p +  \left(\frac{1}{q} - \frac{1}{\theta}\right) \lVert u_n \rVert_{q, a_\epsilon}^q \\
			& \qquad \quad + \int_{\mathbb{R}^N} \left( \int_{\mathbb{R}^N} \frac{G_\epsilon (y, u_n)}{H^0(x-y)^\mu} \, dy  \right) \left(\frac{1}{\theta} g_\epsilon (x, u_n) u_n - \frac{1}{2} G_\epsilon (x, u_n) \right) \, dx \\
			& \ge \left(\frac{1}{q} - \frac{1}{\theta}\right) \left( \lVert u_n \rVert_{p, \epsilon}^p  + \lVert u_n \rVert_{q, a_\epsilon}^q \right) \\
			& = \left(\frac{1}{q} - \frac{1}{\theta}\right) \varrho_\epsilon (u_n).
		\end{aligned}
	\end{equation}
	Suppose, to the contrary, that $\lVert u_n \rVert_\epsilon \to \infty$.  Then Lemma \ref{reluepsrho} yields $\varrho_\epsilon (u_n) \to \infty$, which contradicts \eqref{rhoepsb1}. Hence, $\{u_n\}$ is bounded in $E_{a_\epsilon}$, consequently, $\langle I_\epsilon^\prime(u_n), u_n^- \rangle= o_n (1)$. Applying Lemma \ref{SM}, there exists a constant $C>0$ such that
\begin{equation} \label{inqun-pqcon1}
\begin{aligned}
		C\left( {\lVert u_n^-\ \rVert}_{p, \epsilon}^p + {\lVert u_n^- \rVert}_{q, a_\epsilon}^q  \right) 
	& \le   \int_{\mathbb{R}^N} H(\nabla u_n)^{p-1} \nabla_\xi H(\nabla u_n) \nabla u_n^- \, dx 
	   + \int_{\mathbb{R}^N} V_\epsilon (x) |u_n|^{p-2}u_n u_n^- \, dx  \\
	& \, \, 	+\int_{\mathbb{R}^N} a_\epsilon (x) H(\nabla u_n)^{q-1}\nabla_\xi H(\nabla u_n) \nabla u_n^- \, dx
	  + \int_{\mathbb{R}^N} V_\epsilon (x) a_\epsilon(x) |u_n|^{q-2}u_n u_n^- \, dx \\
	 & = \int_{\mathbb{R}^N} \left( \int_{\mathbb{R}^N} \frac{G_\epsilon (y, u_n)}{H^0(x-y)^\mu} \, dy \right) g_\epsilon(x, u_n) u_n^- \, dx = o_n(1), 
\end{aligned}
\end{equation}
which implies that $\varrho_\epsilon (u_n^-) \to 0$, and hence $\lVert u_n^- \rVert_\epsilon \to 0$ in $E_{a_\epsilon}$. Consequently, we may assume, without loss of generality, that $u_n \ge 0$ for all $n \in \mathbb{N}$. Thus, \eqref{rhoepstheinq} follows directly from \eqref{rhoepsb1}. This completes the proof.
\end{proof}


Next, we consider the set
\[ \mathcal{X} = \left\{ u \in E_{a_\epsilon} : \varrho_\epsilon (u) \le \frac{q\theta}{\theta -q} (c^* +1)  \right\}. \]

\begin{lemma} \label{Leml0Gep}
	There exists a constant $l_0 >0$ such that
	\begin{equation} \label{inqmainGl02}
		 \sup_{u \in \mathcal{X}} \left|  \int_{\mathbb{R}^N} \frac{G_\epsilon (y, u)}{H^0(x-y)^\mu} \, dy \right| < \frac{l_0}{2}. 
	\end{equation}
\end{lemma}

\begin{proof}
	In view of \eqref{fFinqptau1} and $(g_2)$, we have
\begin{equation} \label{Gptauinqcon1}
	|G_\epsilon(y, u)| \le \epsilon |u|^p + C(\epsilon) |u|^\tau \quad \text{for any } y \in \mathbb{R}^N \, \, \, \text{and } u \in \mathbb{R}.
\end{equation}
Using \eqref{Gptauinqcon1} and Lemma \ref{Eepslnemb}, for each $u \in \mathcal{X}$, we deduce that
\begin{equation} \label{inqGlo2ptau}
	\begin{aligned}
	\left|	\int_{\mathbb{R}^N} \frac{G_\epsilon (y, u)}{H^0(x-y)^\mu} \, dy \right| 
	& \le C_1 \left| \int_{\mathbb{R}^N} \frac{|u|^p + |u|^\tau}{H^0(x-y)^\mu} \, dy    \right|  \\
	& \le C_1 \left(  \int_{ H^0(x-y) \le 1  } \frac{|u|^p + |u|^\tau}{H^0(x-y)^\mu} \, dy  +  \int_{ H^0(x-y) \ge 1  } (|u|^p + |u|^\tau ) \, dy  \right) \\
	& \le C_1  \int_{ H^0(x-y) \le 1  } \frac{|u|^p + |u|^\tau}{H^0(x-y)^\mu} \, dy +C_2.
	\end{aligned}
\end{equation}
Since $0 < \mu < q$, we can choose $t \in \left(\frac{N}{N-\mu}, \frac{N}{N-q}\right)$ such that $N- \frac{t\mu}{t-1} >0$. Applying H\"{o}lder's inequality and the coarea formula from Lemma \ref{LH}--$(vi)$, we obtain
\begin{equation} \label{inqGlo2p}
\begin{aligned}
	\int_{ H^0(x-y) \le 1  } \frac{|u|^p }{H^0(x-y)^\mu} \, dy
	&  \le \left(   \int_{ H^0(x-y) \le 1  } |u|^{tp} \, dy \right)^{\frac{1}{t}} \left( \int_{ H^0(x-y) \le 1  }    \frac{1}{H^0(x-y)^{\frac{t\mu}{t-1}}} \, dy \right)^{\frac{t-1}{t}} \\
	& \le C_3 \left( \int_{0}^{1}   r^{N-1-\frac{t\mu}{t-1}} \, dr \right)^{\frac{t-1}{t}} \le C_4.
\end{aligned}
\end{equation}
Similarly, since $\tau \in (q, p_\mu^*)$, choosing $s \in (\frac{N}{N-\mu}, \frac{pN}{2\tau (N-p)})$ such that $N- \frac{s\mu}{s-1}>0$, we obtain
\begin{equation} \label{inqGlo2tau}
\begin{aligned}
	\int_{ H^0(x-y) \le 1  } \frac{|u|^\tau}{H^0(x-y)^\mu} \, dy &  \le \left(   \int_{ H^0(x-y) \le 1  } |u|^{s\tau} \, dy \right)^{\frac{1}{s}} \left( \int_{ H^0(x-y) \le 1  }    \frac{1}{H^0(x-y)^{\frac{s\mu}{s-1}}} \, dy \right)^{\frac{s-1}{s}} \\
	& \le C_5 \left( \int_{0}^{1}   r^{N-1-\frac{s\mu}{s-1}} \, dr \right)^{\frac{s-1}{s}} \le C_6.
\end{aligned}
\end{equation}
Consequently, \eqref{inqGlo2ptau}, \eqref{inqGlo2p} and \eqref{inqGlo2tau} imply the existence of a constant $l_0 >0$ such that \eqref{inqmainGl02} holds. This completes the proof.
\end{proof}


\begin{lemma} \label{Lemlimsupleseps}
	Let $\{u_n\}$ be a Palais-Smale sequence for $I_\epsilon$ at the level $0< c_\epsilon < c^*$. Then, for any $\epsilon >0$, there exists $R=R(\epsilon) >0$ such that 
	\begin{equation} \label{inq3.4eps}
		\limsup_{n \to \infty} \int_{\mathcal{W}_R^c(0)} \Big[   H(\nabla u_n)^p + a_\epsilon (x) H(\nabla u_n)^q + V_\epsilon (x) ( |u_n|^p + a_\epsilon(x)|u_n|^q)        \Big] \, dx < \epsilon.
	\end{equation}
\end{lemma}

\begin{proof}
	For any $R >0$  and some $C>0$ independent of $R$, let $\varphi_R \in C^\infty (\mathbb{R}^N)$ be such that 
	\[ 0 \le \varphi_R(x) \le 1,  \, \, \, \varphi_R(x) =0 \, \, \text{in } \mathcal{W}_{\frac{R}{2}}(0), \, \, \,  \varphi_R(x) =1 \, \, \text{in } \mathcal{W}_R^c(0) \, \, \, \text{and } |\nabla \varphi_R(x)| \le \frac{C}{R}. \]
	From Lemma \ref{LemPSseqbcon1}, we know that $\{u_n\}$ is bounded in $E_{a_\epsilon}$. Moreover, there exists $n_0 \in \mathbb{N}$ such that
	\begin{equation}  \label{rhon0inqcon1}
		\varrho_\epsilon (u_n) \le \frac{q\theta}{\theta -q} (c^* +1) \quad \text{for all } n \ge n_0.
	\end{equation}
Using \eqref{rhon0inqcon1} and Lemma \ref{Leml0Gep}, we infer that 
\[ \sup_{n \ge n_0}  \left\lVert  \int_{\mathbb{R}^N} \frac{G_\epsilon (y, u_n)}{H^0(x-y)^\mu} \, dy   \right\rVert_{L^\infty(\mathbb{R}^N)}  \le \frac{l_0}{2}. \]
On the other hand, the boundedness of $\{u_n\}$ implies that $\langle I_\epsilon^\prime (u_n), \varphi_R u_n \rangle =o_n(1)$, which gives
\begin{align*}
	& \int_{\mathbb{R}^N} \big( H(\nabla u_n)^p + a_\epsilon (x) H(\nabla u_n)^q + V_\epsilon (x) (|u_n|^p + a_\epsilon(x) |u_n|^q)  \big) \varphi_R \, dx \\
	 & = \int_{\mathbb{R}^N} \left(\int_{\mathbb{R}^N}  \frac{G_\epsilon (y, u_n)}{H^0(x-y)^\mu} \, dy  \right) g_\epsilon (x, u_n) u_n \varphi_R \, dx   \\
	& \qquad - \int_{\mathbb{R}^N}  \big(  H(\nabla u_n)^{p-1} \nabla_\xi H(\nabla u_n) \nabla \varphi_R + a_\epsilon (x) H(\nabla u_n)^{q-1} \nabla_\xi H(\nabla u_n) \nabla \varphi_R   \big)u_n \, dx + o_n(1).
\end{align*}
Now, choosing $R$ such that $\Lambda_\epsilon \subset \mathcal{W}_{\frac{R}{2}}(0)$, and using $(g_3)$, Lemma \ref{Eepslnemb},  H\"{o}lder's inequality and the properties of $H$, we obtain
\begin{align*}
& \int_{\mathcal{W}_{\frac{R}{2}}^c(0)} \big( H(\nabla u_n)^p + a_\epsilon (x) H(\nabla u_n)^q + V_\epsilon (x) (|u_n|^p + a_\epsilon(x) |u_n|^q)  \big) \, dx \\
&\le  \int_{\mathcal{W}_{\frac{R}{2}}^c(0)} \left(  \sup_{n \ge n_0}  \left\lVert  \int_{\mathbb{R}^N} \frac{G_\epsilon (y, u_n)}{H^0(x-y)^\mu} \, dy   \right\rVert_{L^\infty(\mathbb{R}^N)} \right) g_\epsilon (x, u_n) u_n \, dx \\
&  \quad  +  \frac{C_1}{R} \int_{\mathcal{W}_{\frac{R}{2}}^c(0)} H(\nabla u_n)^{p-1} |u_n| \, dx +  \frac{C_2}{R} \int_{\mathcal{W}_{\frac{R}{2}}^c(0)} H(\nabla u_n)^{q-1} |u_n| \, dx + o_n(1)\\
& \le \frac{1}{2}\int_{\mathcal{W}_{\frac{R}{2}}^c(0)} V_\epsilon (x) (|u_n|^p + |u_n|^q) \, dx + \frac{C_3}{R} + o_n(1).
\end{align*}
	Since $R$ can be chosen arbitrarily large, \eqref{inq3.4eps} follows.
\end{proof}


To show that the modified functional $I_\epsilon$ satisfies the Palais-Smale compactness condition, we first establish the almost everywhere convergence of the gradients of a Palais-Smale sequence.

\begin{lemma} \label{Lemcon1gradcon}
	For any $c \in \mathbb{R}$, if $\{u_n\}$ is a Palais-Smale  sequence of $I_\epsilon$ at  level $c$, then, up to a subsequence, there exists $u \in E_{a_\epsilon}$ such that  $\nabla u_n \to \nabla u$ a.e. in $\mathbb{R}^N$. Moreover, as $n \to \infty,$
	\[ H(\nabla u_n)^{p-1} \nabla_\xi H(\nabla u_n) \rightharpoonup H(\nabla u)^{p-1} \nabla_\xi H(\nabla u) \quad \text{weakly in } \big( L^{\frac{p}{p-1}}(\mathbb{R}^N) \big)^N.  \]
\end{lemma}

\begin{proof}
	According to Lemma \ref{LemPSseqbcon1}, the sequence $\{u_n\}$ is bounded in $E_{a_\epsilon}$. Therefore, up to a subsequence, still denoted by $\{u_n\},$ there exists $u \in E_{a_\epsilon}$ such that,     
	as $n \to \infty$,
	\begin{equation} \label{unconucon1}
	\begin{aligned}
	\begin{cases}
		& u_n \rightharpoonup u \quad \text{weakly in } E_{a_\epsilon}, \\
		& u_n \to u \quad \text{strongly in } L_\text{loc}^r (\mathbb{R}^N), \\
		& u_n(x) \to u(x) \quad \text{point-wise a.e. in } \mathbb{R}^N.
	\end{cases}
	\end{aligned}
\end{equation}

Let $R> 0$ be such that $\Lambda_\epsilon \subset \mathcal{W}_R(0)$. Define $\eta_R \in C_c^\infty(\mathbb{R}^N)$ such that 
	\[ \eta_R(x) = 1\, \, \text{in } \mathcal{W}_R(0)  ,  \, \, \, \eta_R(x) =0 \, \, \text{in } \mathcal{W}_{2R}^c (0),  \, \, \, \text{and } |\nabla \eta_R(x)| \le \frac{2}{R}. \]
	Observe that $\{ (u_n -u)\eta_R\}$ is bounded in $E_{a_\epsilon}.$ Therefore, $\langle I_\epsilon^\prime (u_n), (u_n -u)\eta_R  \rangle= o_n(1).$ This implies that
\begin{equation}
\begin{aligned}
	& \int_{\mathbb{R}^N} H(\nabla u_n)^{p-1} \nabla_\xi H(\nabla u_n) (\nabla u_n -\nabla u)  \eta_R \, dx 
	+ \int_{\mathbb{R}^N} (u_n -u)  H(\nabla u_n)^{p-1} \nabla_\xi H(\nabla u_n) \nabla \eta_R \, dx  \\
	& \qquad \qquad + \int_{\mathbb{R}^N} a_\epsilon (x)  H(\nabla u_n)^{q-1} \nabla_\xi H(\nabla u_n) (\nabla u_n -\nabla u)  \eta_R \, dx \\
	 &\qquad \qquad  + \int_{\mathbb{R}^N} a_\epsilon (x) (u_n -u)  H(\nabla u_n)^{q-1} \nabla_\xi H(\nabla u_n) \nabla \eta_R \, dx  \\
	 &\qquad \qquad  + \int_{\mathbb{R}^N} V_\epsilon (x)  ( |u_n|^{p-2}u_n + a_\epsilon (x) |u_n|^{q-2} u_n) (u_n - u)  \eta_R \, dx  \\
	 & \qquad \qquad =
	 \int_{\mathbb{R}^N} \left( \int_{\mathbb{R}^N}  \frac{G_\epsilon(y, u_n)}{H^0(x-y)^\mu}  \, dy \right) g_\epsilon (x, u_n) (u_n -u) \eta_R \, dx +o_n(1)
\end{aligned}
\end{equation}

We now prove the lemma in the following steps.\\
Step $1:$ Using \eqref{fFinqptau1}, $(g_2)$, Lemma \ref{Leml0Gep}, H\"{o}lder's inequality and \eqref{unconucon1}, we obtain
\begin{equation}\label{concon01}
\begin{aligned}
&	\left| \int_{\mathbb{R}^N} \left( \int_{\mathbb{R}^N}  \frac{G_\epsilon(y, u_n)}{H^0(x-y)^\mu}  \, dy \right) g_\epsilon (x, u_n) (u_n -u) \eta_R \, dx \right| \\
&	\le \frac{l_0}{2} \int_{\mathbb{R}^N} \big| g_\epsilon(x, u_n) (u_n-u) \eta_R \big| \, dx \\
& \le C \int_{\mathcal{W}_{2R}(0)} (|u_n|^{p-1} + |u_n|^{\tau -1}) |u_n -u| \, dx \\
& \le C_1 \left( \int_{\mathcal{W}_{2R}(0)} |u_n|^p \, dx \right)^{\frac{p-1}{p}} \left(\int_{\mathcal{W}_{2R}(0)} |u_n -u|^p \, dx \right)^{\frac{1}{p}} \\
& \qquad \qquad \qquad +C_2 \left(\int_{\mathcal{W}_{2R}(0)} |u_n|^\tau \right)^{\frac{\tau -1}{\tau}}
\left(\int_{\mathcal{W}_{2R}(0)} |u_n - u|^\tau \, dx  \right)^{\frac{1}{\tau}} \\
& \to 0 \quad \text{as } n \to \infty.
\end{aligned}
\end{equation}

\noindent
Step $2:$ Using the properties of $H$ and H\"{o}lder's inequality, we obtain
\begin{equation}
\begin{aligned}
	& \int_{\mathbb{R}^N} (u_n -u) H(\nabla u_n)^{p-1} \nabla_\xi H(\nabla u_n)  \nabla\eta_R \, dx \\
	& \le \frac{C}{R} \left(\int_{\mathcal{W}_{2R}(0)} |u_n - u|^p \, dx \right)^{\frac{1}{p}} \left(\int_{\mathcal{W}_{2R}(0)} H(\nabla u_n)^p \, dx \right)^{\frac{p-1}{p}} \\
	& \to 0 \quad \text{as } n \to \infty.
\end{aligned}
\end{equation}

Similarly,
\begin{equation}
	\int_{\mathbb{R}^N}  a_\epsilon (x) (u_n - u) H(\nabla u_n)^{q-1} \nabla_\xi H(\nabla u_n)  \nabla \eta_R \, dx \to 0 \quad \text{as } n \to \infty. 
\end{equation}

\noindent
Step $3:$ Using \eqref{unconucon1} and the boundedness of $\{u_n\}$ in $E_{a_\epsilon}$, we obtain
\begin{equation}\label{concon02}
\begin{aligned}
&\left|  \int_{\mathbb{R}^N} V_\epsilon (x)  ( |u_n|^{p-2}u_n + a_\epsilon (x) |u_n|^{q-2} u_n) (u_n - u)  \eta_R \, dx  \right| \\
& \le C \int_{\mathcal{W}_{2R}(0)} ( |u_n|^{p-1}+ |u_n|^{q-1}) |u_n -u| \, dx \\
& \to 0 \quad \text{as } n \to \infty.
\end{aligned}
\end{equation}

	Thus, by \eqref{concon01}---\eqref{concon02}, we have
\begin{equation} \label{HaH0conmain}
\begin{aligned}
&	\int_{\mathbb{R}^N} H(\nabla u_n)^{p-1} \nabla_\xi H(\nabla u_n) (\nabla u_n -\nabla u)  \eta_R \, dx \\
&	\qquad \qquad 	+ \int_{\mathbb{R}^N} a_\epsilon (x)  H(\nabla u_n)^{q-1} \nabla_\xi H(\nabla u_n) (\nabla u_n -\nabla u)  \eta_R \, dx \to 0 \quad \text{as } n \to \infty.
\end{aligned}
\end{equation}

\noindent
Step $4:$ From Lemma \ref{SM}, for $1 <p<2$, we deduce that
\begin{equation} \label{1<p<2inq}
	H(x-y)^p \le C \Big[  \big(H(x)^{p-1} \nabla_\xi H(x) - H(y)^{p-1} \nabla_\xi H(y) \big) (x-y)  \Big]^{\frac{p}{2}}	
	\big( H(x)^p + H(y)^p\big)^{\frac{2-p}{2}} \quad \text{for all } x, y \in \mathbb{R}^N.
\end{equation}
By \eqref{1<p<2inq}, \eqref{HaH0conmain}, H\"{o}lder's inequality, and the boundedness of $\{u_n\}$ in $E_{a_\epsilon}$, we obtain
\begin{equation} \label{gradcon1<p<2.1}
\begin{aligned}
	&\int_{\mathcal{W}_{R}(0)} H(\nabla u_n - \nabla u)^p \, dx \\
	& \le C \int_{\mathcal{W}_{R}(0)} \Big[  \big(H(\nabla u_n)^{p-1} \nabla_\xi H(\nabla u_n) - H(\nabla u)^{p-1} \nabla_\xi H(\nabla u) \big) (\nabla u_n-\nabla u)  \Big]^{\frac{p}{2}}	\\
	& \qquad \qquad \qquad \qquad \times \big( H(\nabla u_n )^p + H(\nabla u )^p\big)^{\frac{2-p}{2}} \, dx\\
	& \le C \left[  \int_{\mathcal{W}_{R}(0)}   \big(H(\nabla u_n)^{p-1} \nabla_\xi H(\nabla u_n) - H(\nabla u)^{p-1} \nabla_\xi H(\nabla u) \big) (\nabla u_n-\nabla u)  \, dx \right]^{\frac{p}{2}} \\
	& \qquad \qquad \qquad \qquad \times \left( \int_{\mathcal{W}_{R}(0)} \big( H(\nabla u_n )^p + H(\nabla u )^p \big) \, dx \right)^{\frac{2-p}{2}} \\
	& \to 0 \quad \text{as } n \to \infty.
\end{aligned}
\end{equation}
	Again, by Lemma \ref{SM}, for $p \ge 2$, we have
\begin{equation} \label{gradconpge2.2}
\begin{aligned}
	&\int_{\mathcal{W}_{R}(0)} H(\nabla u_n - \nabla u)^p \, dx \\
	& \le C \int_{\mathcal{W}_{R}(0)}  \big(H(\nabla u_n)^{p-1} \nabla_\xi H(\nabla u_n) - H(\nabla u)^{p-1} \nabla_\xi H(\nabla u) \big) (\nabla u_n-\nabla u)  \, dx \\
	& \to 0 \quad \text{as } n \to \infty.	
\end{aligned}
\end{equation}
	It follows from \eqref{gradcon1<p<2.1} and \eqref{gradconpge2.2} that $\nabla u_n \to \nabla u$ strongly in $L^p(\mathcal{W}_R(0))$. Since $R>0$ is arbitrary, we infer that 
	\[ \nabla u_n (x) \to \nabla u(x) \quad \text{for a.e. in } \mathbb{R}^N.\]
Hence, we have 
\[ \lim_{n \to \infty} H(\nabla u_n (x))^{p-1} \nabla_\xi H(\nabla u_n (x)) = H(\nabla u (x))^{p-1} \nabla_\xi H(\nabla u(x)) \quad \text{for a.e. in } \mathbb{R}^N. \]
Moreover, by the properties of $H$ and Lemma \ref{Eepslnemb}, we observe that
\[  \lVert  H(\nabla u_n (x))^{p-1} \nabla_\xi H(\nabla u_n (x)) \rVert_{L^{\frac{p}{p-1}}(\mathbb{R}^N) }^{\frac{p}{p-1}} \le C_1 \lVert u_n \rVert_{1, H} \le C_2, \]
for some positive constants $C_1$ and $C_2$ that are independent of $n$. Consequently, 
\[ H(\nabla u_n)^{p-1} \nabla_\xi H(\nabla u_n) \rightharpoonup H(\nabla u)^{p-1} \nabla_\xi H(\nabla u) \quad \text{weakly in } \big( L^{\frac{p}{p-1}}(\mathbb{R}^N) \big)^N \quad \text{as } n \to \infty.  \]
\end{proof}


\begin{lemma} \label{LemPScomcon1}
	$I_\epsilon$ satisfies the Palais-Smale compactness condition at level $c \in [c_\epsilon, c^*).$
\end{lemma}

\begin{proof}
Firstly, let $\{u_n\}$ be a Palais-Smale sequence of $I_\epsilon$ at level $c \in [c_\epsilon, c^*)$.  Then, up to a subsequence, there exists $u \in E_{a_\epsilon}$ such that \eqref{unconucon1} holds. It follows from
$\langle I_\epsilon^\prime (u_n), u_n \rangle= o_n(1)$ that
\begin{equation} \label{inqun24con1}
\begin{aligned}
	&\int_{\mathbb{R}^N} \Big(  H(\nabla u_n)^p + a_\epsilon (x) H(\nabla u_n)^q + V_\epsilon (x) ( |u_n|^p + a_\epsilon (x) |u_n|^q)        \Big)\, dx   \\
	& \qquad \qquad \qquad \qquad = \int_{\mathbb{R}^N} \left( \int_{\mathbb{R}^N} \frac{G_\epsilon(y, u_n)}{H^0(x-y)^\mu}\, dy \right) g_\epsilon(x, u_n) u_n \, dx.
\end{aligned}
\end{equation}
 Moreover, $\langle I_\epsilon^\prime (u_n), u \rangle= o_n(1)$ implies that
\begin{equation} \label{Iunuequcon1}
 \begin{aligned}
 	&\int_{\mathbb{R}^N} \Big(  H(\nabla u_n)^{p-1}  \nabla_\xi H(\nabla u_n )\nabla u + a_\epsilon (x) H(\nabla u_n)^{q-1} \nabla_\xi H(\nabla u_n) \nabla u \Big) \, dx \\
 	& \qquad + \int_{\mathbb{R}^N} V_\epsilon (x) \big( |u_n|^{p-2} u_n + a_\epsilon(x) |u_n|^{q-2} u_n \big) u \, dx = \int_{\mathbb{R}^N} \left( \int_{\mathbb{R}^N} \frac{G_\epsilon(y, u_n)}{H^0(x-y)^\mu}\, dy \right) g_\epsilon(x, u_n) u \, dx.
\end{aligned}
\end{equation}
	Then, by \eqref{Iunuequcon1} and Lemma \ref{Lemcon1gradcon}, we have
\begin{equation} \label{inqun26con1}
	\begin{aligned}
		&\int_{\mathbb{R}^N} \Big(  H(\nabla u)^p + a_\epsilon (x) H(\nabla u)^q + V_\epsilon (x) ( |u|^p + a_\epsilon (x) |u|^q)        \Big)\, dx   \\
		& \qquad \qquad \qquad \qquad = \int_{\mathbb{R}^N} \left( \int_{\mathbb{R}^N} \frac{G_\epsilon(y, u_n)}{H^0(x-y)^\mu}\, dy \right) g_\epsilon(x, u_n) u \, dx.
	\end{aligned}
\end{equation}

	Our aim is to show that 
	\begin{equation} \label{rhoconvergcon1}
	   \varrho_\epsilon(u_n) \to \varrho_\epsilon(u) \quad \text{as } n \to \infty.
	 \end{equation}
	
From Lemma \ref{LemPSseqbcon1}, we have $\{u_n\} \subset \mathcal{X}.$ Therefore, using Lemma \ref{Leml0Gep}, $\Lambda_\epsilon \subset \mathcal{W}_R (0)$, assumption $(g_3)$, and \eqref{fFinqptau1}, we obtain
\begin{equation} \label{inqPScomcon1}
\begin{aligned}
	&  \left| \int_{\mathbb{R}^N}  \left( \int_{\mathbb{R}^N} \frac{G_\epsilon(y, u_n)}{H^0(x-y)^\mu}\, dy \right)     g_\epsilon(x, u_n) (u_n - u) \, dx  \right| \\
	& \le \frac{l_0}{2} \int_{\mathbb{R}^N}  |g_\epsilon(x, u_n)| |u_n - u| \, dx \\
	& \le C \int_{\mathcal{W}_{R}(0)} ( |u_n|^{p-1} + |u_n|^{\tau -1}) |u_n -u| \, dx + \frac{V_0}{2} \int_{  \mathcal{W}_R^c (0)} |u_n|^{p-1} |u_n -u| \, dx. 
\end{aligned}
\end{equation}
Using H\"{o}lder's inequality and \eqref{unconucon1}, we deduce that
\begin{equation}
	\int_{\mathcal{W}_{R}(0)} ( |u_n|^{p-1} + |u_n|^{\tau -1}) |u_n -u| \, dx \to 0 \quad \text{as } n \to \infty.
\end{equation}

Furthermore, by Lemma \ref{Lemlimsupleseps}, H\"{o}lder's inequality, and the boundedness of $\{u_n\}$ in $E_{a_\epsilon}$, we obtain
\begin{equation} \label{inqPScom2con1}
\begin{aligned}
	& V_0 \int_{\mathcal{W}_R^c(0)} |u_n|^{p-1} |u_n -u| \, dx \\
	& \le V_0 \int_{\mathcal{W}_R^c(0)} |u_n|^p \, dx + V_0 \int_{  \mathcal{W}_R^c (0)} |u_n|^{p-1} |u| \, dx \\
	& \le \int_{\mathcal{W}_R^c(0)}  \Big(  H(\nabla u_n)^p + a_\epsilon (x) H(\nabla u_n)^q + V_\epsilon (x) ( |u_n|^p + |u_n|^q)        \Big)\, dx \\
	& \qquad \qquad + V_0 \left( \int_{\mathcal{W}_R^c(0)} |u_n|^p \, dx \right)^{\frac{p-1}{p}} \left( \int_{\mathcal{W}_R^c(0)} |u|^p \, dx  \right)^{\frac{1}{p}} \\
	& \le \epsilon + o_n(1).
\end{aligned}
\end{equation}

In view of the above inequalities \eqref{inqPScomcon1}--\eqref{inqPScom2con1}, we infer that
\begin{equation}
	\int_{\mathbb{R}^N}  \left( \int_{\mathbb{R}^N} \frac{G_\epsilon(y, u_n)}{H^0(x-y)^\mu}\, dy \right)     g_\epsilon(x, u_n) (u_n - u) \, dx  \le \frac{\epsilon}{2} + o_n(1).
\end{equation}
Since  $\epsilon >0$ is arbitrary, it follows from \eqref{inqun24con1} and \eqref{inqun26con1} that \eqref{rhoconvergcon1} holds. Consequently, $u_n \to u$ in $E_{a_\epsilon}$.
\end{proof}

Based on Lemmas \ref{LemMPcon1} and  \ref{LemPScomcon1}, we can apply the mountain-pass theorem \cite{Wil96} to establish the existence of a solution to the modified problem \eqref{modiprbcon1}.

\begin{lemma} \label{uepssolmodprbcon1}
	The modified problem \eqref{modiprbcon1} admits at least one nontrivial nonnegative solution for all sufficiently small $\epsilon >0$.
\end{lemma}

\begin{proof}
	By Lemmas \ref{LemMPcon1} and Lemma \ref{LemPScomcon1}, and applying the mountain-pass theorem \cite{Wil96}, we can infer that, for all sufficiently small $\epsilon >0$, there exists $u_\epsilon \in E_{a_\epsilon}\setminus \{0\}$ such that 
	\begin{equation} \label{Iuepsindentity}
		 I_\epsilon (u_\epsilon) = c_\epsilon \quad \text{and} \quad  I_\epsilon^\prime (u_\epsilon ) = 0.
    \end{equation}
	Furthermore, let $u_\epsilon^- = \min\{ u_\epsilon, 0\}$. Recalling that $g_\epsilon (x, s) =0$ for all $s \le 0,$ and using $\langle I_\epsilon^\prime (u_\epsilon), u_\epsilon^- \rangle =0$, we can argue as in \eqref{inqun-pqcon1} to obtain $\lVert u_\epsilon^- \rVert_\epsilon =0$. Hence, $u_\epsilon \ge 0$ and $u_\epsilon \not \equiv 0$. This completes the proof. 
\end{proof}


\section{The autonomous problem}
In this section, we consider the autonomous problem 
	\begin{equation} \label{FinsAutoprcon1}
	\begin{aligned}
		&- \text{div}\big( H(\nabla u)^{p-1} \nabla_\xi H(\nabla u) + a_0 H(\nabla u)^{q-1} \nabla_\xi H(\nabla u)  \big) +V_0 \big( |u|^{p-2} u + a_0 |u|^{q-2}u \big) \\
		&\qquad \qquad \qquad \qquad \qquad \qquad = \left( \int_{\mathbb{R}^N}  \frac{F(u)}{H^0(x-y)^\mu} \, dy \right) f(u) \quad \text{in} \, \, \mathbb{R}^N,
	\end{aligned}
\end{equation}
and investigate the existence of positive ground state solutions. 

Let $Y_{a_0, V_0}$ denote $W^{1, p} (\mathbb{R}^N)$ if $a_0 =0,$ and $Y_{a_0, V_0} = W^{1, p} (\mathbb{R}^N) \cap W^{1, q} (\mathbb{R}^N)$ if $ a_0 >0$, which is equipped with the norm 
\[ {\lVert u \rVert}_{a_0, V_0}= {\lVert u \rVert}_{p, V_0} + a_0 {\lVert u \rVert}_{q, V_0}, \]
where
\[ {\lVert u \rVert}_{p, V_0}^p = \int_{\mathbb{R}^N} \big( H(\nabla u)^p + V_0 |u|^p \big)\, dx \quad \text{and} \quad {\lVert u \rVert}_{q, V_0}^q = \int_{\mathbb{R}^N} \big( H(\nabla u)^q + V_0 |u|^q \big)\, dx. \]

The corresponding energy functional associated with problem \eqref{FinsAutoprcon1} is defined by
\[ J_{a_0, V_0}(u)= \frac{1}{p} {\lVert u \rVert}_{p, V_0}^p + \frac{a_0}{q} {\lVert u \rVert}_{q, V_0}^q - \frac{1}{2} \int_{\mathbb{R}^N} \left(  \int_{\mathbb{R}^N} \frac{F(u)}{H^0(x-y)^\mu} \, dy \right) F(u) \, dx.   \]
It is straightforward to verify that $J_{a_0, V_0} \in C^1(Y_{a_0, V_0}, \mathbb{R})$. Moreover, for any
 $u, \varphi \in Y_{a_0, V_0}$, 
\begin{align*}  
	\langle J_{a_0, V_0}^\prime (u), \varphi \rangle & = \int_{\mathbb{R}^N} \Big( H(\nabla u)^{p-1} \nabla_\xi H(\nabla u) \nabla \varphi + a_0 H(\nabla u)^{q-1} \nabla_\xi H(\nabla u) \nabla \varphi \Big) \, dx \\
	&\quad + \int_{\mathbb{R}^N} V_0 \big( |u|^{p-2} u + a_0 |u|^{q-2} u  \big) \varphi \, dx - \int_{\mathbb{R}^N} \left(\int_{\mathbb{R}^N} \frac{F(u)}{H^0(x-y)^\mu }\, dy  \right) f( u) \varphi \, dx.
\end{align*}

We define the following Nehari manifold
\[  \mathcal{N}_{a_0, V_0} =  \{ u \in Y_{a_0, V_0} \setminus \{0\}: \langle J_{a_0, V_0}^\prime (u), u \rangle =0   \}.   \]
Analogous to arguments used in section $3$, it is easy to check that $J_{a_0, V_0}$ has the mountain-pass geometry. Hence, by the mountain-pass theorem, there exists a Palais-Smale sequence $\{u_n\} \subset Y_{a_0, V_0}$ at the level $c_{a_0, V_0}$ of $J_{a_0, V_0}.$ Moreover, using $(f_5)$ and a standard argument \cite{Wil96}, we obtain the following minimax characterization
\[ c_{a_0, V_0} = \inf_{u \in Y_{a_0, V_0} \setminus\{0\} }  \max_{t \ge 0} J_{a_0, V_0} (tu) = \inf_{u \in \mathcal{N}_{a_0, V_0} } J_{a_0, V_0} (u).    \]


\begin{lemma} \label{Lemalterholdcon1}
	Let $\{u_n\} \subset Y_{a_0, V_0}$ be a Palais-Smale sequence for $J_{a_0, V_0}$ at the level $c \in \mathbb{R}.$ Then one of the following alternatives holds: 
	\begin{itemize}
		\item[$(i)$] $u_n \to 0$ in $Y_{a_0, V_0};$
		\item[$(ii)$] there exist a sequence $\{y_n\} \subset \mathbb{R}^N$ and constants $R, \sigma >0$ such that
		\[ \liminf_{n \to \infty} \int_{B_{R}(y_n)} |u_n|^p \, dx \ge  \sigma. \]
	\end{itemize}
\end{lemma}

\begin{proof}
	By the assumptions of this lemma, we infer that $\{u_n\}$ is bounded in $Y_{a_0, V_0}$, 
	\begin{equation}
		J_{a_0, V_0} (u_n) \to c \quad \text{and} \quad \langle J_{a_0, V_0}^\prime (u_n), u_n \rangle =o_n(1).
	\end{equation}
	Suppose that $(ii)$ does not occur. Then, for any $R>0$,
	\begin{equation}
		\lim_{n \to \infty} \sup_{y \in \mathbb{R}^N} \int_{B_{R}(y)} |u_n|^p \, dx =0. 
	\end{equation}
	In view of Lemma \ref{LemLionsconcomcon1}, we have $u_n \to 0$ in $L^s(\mathbb{R}^N)$ for every $s \in (p, p^*)$. Hence, by Proposition \ref{FHLS} and \eqref{fFinqptau1}, we obtain
	\[  \int_{\mathbb{R}^N} \left(\int_{\mathbb{R}^N} \frac{F(u_n)}{H^0(x-y)^\mu }\, dy  \right) f( u_n) u_n \, dx= o_n(1). \]
	Finally, since $\langle J_{a_0, V_0}^\prime (u_n), u_n \rangle = o_n(1)$, we obtain
	$ {\lVert u_n \rVert}_{p, V_0}^p + a_0 {\lVert u_n \rVert}_{q, V_0}^q= o_n(1),$ which implies that $u_n \to 0$ in $Y_{a_0, V_0}$ as $n \to \infty$.
\end{proof}


We now present the main result concerning the autonomous problem \eqref{FinsAutoprcon1}.
\begin{lemma} \label{Lemautoprbgrndsol}
	Problem \eqref{FinsAutoprcon1} admits a positive ground state solution $w$ satisfying $J_{a_0, V_0} (w) = c_{a_0, V_0}.$
\end{lemma}

\begin{proof}
	Let $\{u_n\}$ be a Palais-Smale sequence  for $J_{a_0, V_0}$ at the level $c_{a_0, V_0} >0$. By $(f_4)$ and Lemma \ref{LemPSseqbcon1}, the sequence $\{u_n\}$ is bounded in $Y_{a_0, V_0}$. Hence, up to a subsequence, there exists $u \in Y_{a_0, V_0}$ such that $u_n \rightharpoonup u$ weakly in $Y_{a_0, V_0}$, $u_n \to u$ strongly in $L_{\text{loc}}^s (\mathbb{R}^N)$ for all $s \in (p, p^*),$ and $u_n(x) \to u(x)$ a.e. in $\mathbb{R}^N$. It is easy to derive that
	$\langle J_{a_0, V_0}^\prime (u), \varphi \rangle =0$ for all $\varphi \in Y_{a_0, V_0}$.

	Now, if $u =0$, then $u_n \not \to 0$ in $Y_{a_0, V_0}$ because $c_{a_0, V_0} >0$. Thus, in view of Lemma \ref{Lemalterholdcon1}, we can deduce that there exist a sequence $\{y_n\} \subset \mathbb{R}^N$ and constants $R, \sigma >0$ such that
	\begin{equation} 
		\int_{B_{R}(y_n)} |u_n|^p \, dx > \sigma.
	\end{equation}
	Define $w_n (x) = u_n (x+y_n)$. Then
\begin{equation} \label{inqsigma1con}
	\int_{B_{R}(0)} |w_n|^p \, dx \ge \sigma.
\end{equation}
	 
Since $J_{a_0, V_0}$ and $J_{a_0, V_0}^\prime$ are invariant under translations,
we have
\begin{equation} \label{inqtranscon1}
	 	J_{a_0, V_0} (w_n) \to c_{a_0, V_0} \quad \text{and} \quad J_{a_0, V_0}^\prime (w_n) \to 0.
\end{equation}
	Passing to a further subsequence, there exists $w \in Y_{a_0, V_0}$ such that $w_n \rightharpoonup w$ weakly in $Y_{a_0, V_0}$, $w_n \to w$ strongly in $L_{\text{loc}}^s(\mathbb{R}^N)$ for all $s \in (p, p^*) ,$ and $w_n(x) \to w(x)$ a.e. in $\mathbb{R}^N$. Moreover, from \eqref{inqsigma1con} and \eqref{inqtranscon1}, we infer that $w \neq 0$ and $J_{a_0, V_0}^\prime (w)=0$. Consequently, $w \in \mathcal{N}_{a_0, V_0}$ and $J_{a_0, V_0}(w) \ge c_{a_0, V_0}$.

On the other hand, by Fatou's lemma and $(f_4)$, we obtain
\begin{equation}
\begin{aligned}
	c_{a_0, V_0} &= \lim_{n \to \infty} \Big[ J_{a_0, V_0} (w_n) - \frac{1}{\theta} \langle J_{a_0, V_0}^\prime(w_n), w_n \rangle \Big] \\
	& = \lim_{n \to \infty} \left[   \left(\frac{1}{p} - \frac{1}{\theta}\right) \lVert w_n \rVert_{p, V_0}^p + a_0 \left(  \frac{1}{q} - \frac{1}{\theta}\right)  \lVert w_n \rVert_{q, V_0}^q \right. \\
	&  \qquad \qquad \quad  \left. +  \int_{\mathbb{R}^N}   \left(  \int_{\mathbb{R}^N} \frac{F(w_n)}{H^0(x-y)^\mu}   \, dy  \right)  \left(  \frac{1}{\theta} f(w_n) w_n - \frac{1}{2} F(w_n)  \right) \, dx  \right] \\
	& \ge  \left(  \frac{1}{p} - \frac{1}{\theta} \right) \lVert w \rVert_{p, V_0}^p + a_0 \left( \frac{1}{q} - \frac{1}{\theta}\right) \lVert w \rVert_{q, V_0}^q \\
	&  \qquad \qquad \quad + \int_{\mathbb{R}^N} \left(  \int_{\mathbb{R}^N} \frac{F(w)}{H^0(x-y)^\mu } \, dy \right) \left( \frac{1}{\theta} f(w) w - \frac{1}{2} F(w) \right) \, dx \\
	& = J_{a_0, V_0} (w) - \frac{1}{\theta} \langle  J_{a_0, V_0}^\prime (w), w \rangle = J_{a_0, V_0}(w).
\end{aligned}
\end{equation}
	Thus, $J_{a_0, V_0} (w) = c_{a_0, V_0}$. Hence, $w$ is a ground state solution of problem \eqref{FinsAutoprcon1}. It remains to show that $w$ is positive. Since $f(s) =0$ for $s \le 0$ and $ \langle J_{a_0, V_0}^\prime (w), w^{-} \rangle =0,$ we conclude that $w \ge 0$ in $\mathbb{R}^N$. By the regularity results \cite{HeLi08}, we have  $w \in L^\infty (\mathbb{R}^N) \cap C_{\text{loc}}^{1, \alpha} (\mathbb{R}^N)$ for some $\alpha \in (0,1)$. Finally, the Harnack inequality \cite{Tru67} implies that $w > 0$ in $\mathbb{R}^N$. 
\end{proof}


\section{Existence and localized concentration of positive solutions}
In this section, we prove Theorem \ref{MainTheorem1con1}. We first establish
an important relation between $c_\epsilon$ and $c_{a_0,V_0}$, which plays a
fundamental role in the subsequent analysis.

\begin{lemma} \label{Lemcepsa0V0relcon1}
	We have 
	\[ \limsup_{\epsilon \to 0} c_\epsilon \le c_{a_0, V_0}. \]
\end{lemma}

\begin{proof}
	By Lemma \ref{Lemautoprbgrndsol}, there exists a positive ground state solution $u\in \mathcal{N}_{a_0, V_0}$ of problem \eqref{FinsAutoprcon1} such that $J_{a_0, V_0} (u)= c_{a_0, V_0}$. Let $\eta \in C^\infty(\mathbb{R})$ be such that $0 \le \eta \le 1$, $\eta =1$ on $[-1, 1],$ and $\eta =0$ on $\mathbb{R} \setminus (-2, 2)$. Since $0 \in \mathcal{O} \subset \Lambda,$ we may
	assume, without loss of generality, that $B_2(0) \subset \Lambda$. Define $u_\epsilon (x) = \eta (2 \epsilon |x|) u(x)$. Then $\text{supp}(u_\epsilon (x)) \subset \Lambda_\epsilon$. Moreover, as $\epsilon \to 0,$ we have
	\begin{equation} \label{conuepsuJa0v0}
		\lVert u_\epsilon - u \rVert_{a_0, V_0} \to 0 \quad \text{and} \quad J_{a_0, V_0} (u_\epsilon) \to J_{a_0, V_0}(u).
	\end{equation} 
	
On the other hand, by the definition of $c_\epsilon$ in
\eqref{cepsilondef}, there exists $t_\epsilon>0$ such that
\begin{equation} \label{cepsinqIepscon1}
\begin{aligned}
	c_\epsilon & \le \max_{t \ge 0} I_\epsilon (t u_\epsilon) = I_\epsilon (t_\epsilon u_\epsilon) \\
	& = \frac{t_\epsilon^p}{p} \lVert u_\epsilon \rVert_{p, \epsilon}^p + \frac{t_\epsilon^q}{q} \lVert u_\epsilon \rVert_{q, a_\epsilon}^q - \frac{1}{2} \int_{\mathbb{R}^N} \left( \int_{\mathbb{R}^N} \frac{F(t_\epsilon u_\epsilon)}{ H^0(x-y)^\mu} \, dy  \right) F(t _\epsilon u_\epsilon ) \, dx.
\end{aligned}
\end{equation}
It follows from \eqref{cepsinqIepscon1} that $\frac{d}{dt} \big(I_\epsilon(t u_\epsilon) \big) \Big|_{t=t_\epsilon} =0$. Consequently,
\begin{equation} \label{ddtIepsgives}
	t_\epsilon^p \lVert u_\epsilon \rVert_{p, \epsilon}^p + t_\epsilon^q \lVert u_\epsilon \rVert_{q, a_\epsilon}^q - \int_{\mathbb{R}^N} \left(  \int_{\mathbb{R}^N} \frac{F(t_\epsilon u_\epsilon)}{H^0(x-y)^\mu} \, dy  \right) f(t_\epsilon u_\epsilon) t_\epsilon u_\epsilon \, dx=0. 
\end{equation}
Using $(f_5)$, together with \eqref{conuepsuJa0v0} and \eqref{ddtIepsgives}, it is easy to deduce that $t_\epsilon \to 1$ as $\epsilon \to 0$. Therefore, by the Lebesgue dominated convergence theorem and
\eqref{cepsinqIepscon1}, we obtain
\begin{equation}
	\limsup_{\epsilon \to 0} c_\epsilon \le \limsup_{\epsilon \to 0} I_\epsilon(t_\epsilon u_\epsilon) = J_{a_0, V_0} (u) = c_{a_0, V_0}.
\end{equation}
This completes the proof.
\end{proof}

Now we return to the study of the modified problem \eqref{modiprbcon1} and consider the mountain-pass solutions $u_\epsilon$ obtained in Lemma \ref{uepssolmodprbcon1}.
\begin{lemma} \label{Lemintroyepscon1}
	Let $u_\epsilon$ be a nontrivial solution obtained in Lemma \ref{uepssolmodprbcon1}. Then there exist positive constants $R, \epsilon_0, \sigma$ and a sequence $\{y_\epsilon\} \subset \mathbb{R}^N$ such that
	\[ \int_{B_{R}(y_\epsilon)} |u_\epsilon|^p \, dx \ge \sigma \quad \text{for all } \epsilon \in (0, \epsilon_0). \]
\end{lemma}

\begin{proof}
	Since $u_\epsilon$ satisfies \eqref{Iuepsindentity}, we first show that there exists $\sigma_0>0$ such that
	\begin{equation} \label{inquepsnormsign0}
		\lVert u_\epsilon \rVert_\epsilon \ge \sigma_0 \quad \text{for all } \epsilon >0.
	\end{equation}
	
	Indeed, by Lemma \ref{Eepslnemb} and Proposition \ref{FHLS}, together with $(f_4)$, $(g_2)$, and \eqref{fFinqptau1}, we obtain
	\begin{equation}
	\begin{aligned}
	\varrho_\epsilon(u_\epsilon)=	\lVert u_\epsilon \rVert_{p, \epsilon }^p + \lVert u_\epsilon \rVert_{q, a_\epsilon}^q 
		& = \int_{\mathbb{R}^N} \left(   \int_{\mathbb{R}^N}     \frac{G_\epsilon (y, u_\epsilon)}{H^0(x-y)^\mu } \, dy \right) g_\epsilon(x, u_\epsilon) u_\epsilon \, dx\\
		& \le C_1 \left( \epsilon \lVert u_\epsilon \rVert_{ L^{ \frac{2Np}{2N-\mu} } (\mathbb{R}^N) }^p      +   
		 C(\epsilon ) \lVert u_\epsilon \rVert_{ L^{ \frac{2N\tau }{2N-\mu} } (\mathbb{R}^N) }^\tau   \right)^2 \\
		& \le C_2 \big( \lVert u_\epsilon \rVert_\epsilon^{2p} + C(\epsilon) \lVert u_\epsilon \rVert_\epsilon^{p+\tau} + C(\epsilon) \lVert u_\epsilon \rVert_\epsilon^{2\tau} \big). 
	\end{aligned}
	\end{equation}
	If $\lVert u_\epsilon\rVert_\epsilon\ge1$, then \eqref{inquepsnormsign0} is immediate. Hence, we may assume that $\lVert u_\epsilon \rVert_\epsilon <1$. In this case, by Lemma \ref{reluepsrho}, the above estimate yields \eqref{inquepsnormsign0}.

We now prove the assertion by contradiction. Let $\{\epsilon_n\}\subset(0,\infty)$ be a sequence such that $\epsilon_n\to0$. Suppose that, for some $R>0$,
\[ \lim_{n \to \infty} \sup_{y \in \mathbb{R}^N} \int_{B_{R}(y)} |u_{\epsilon_n}|^p \, dx =0. \]
	Then, by Lemma \ref{LemLionsconcomcon1}, $u_{\epsilon_n} \to 0$ in $L^s(\mathbb{R}^N)$
for all $s \in (p, p^*)$. Consequently, in view of \eqref{fFinqptau1} and \eqref{Iuepsindentity}, we can infer that
$\lVert u_{\epsilon_n} \rVert_\epsilon \to 0$ as $n \to \infty$, which contradicts  \eqref{inquepsnormsign0}. This completes the proof.
\end{proof}


\begin{lemma} \label{Lemepsnyncony0con1}
For any $\epsilon_n \to 0$, consider the sequences $\{y_n\}=\{y_{\epsilon_n}\}$ and $\{u_n\}= \{u_{\epsilon_n}\}$ given in Lemma \ref{Lemintroyepscon1}, and let $w_n(x)= u_n(x+y_n)$.  Then, there exists a subsequence of $\{w_n\}$, still denoted by $\{w_n\}$, and some $w \in Y_{a_0, V_0} \setminus \{0\}$ such that
$w_n \to w$ strongly in $Y_{a_0, V_0}.$ Furthermore, there exists $y_0 \in \mathcal{O}$ such that $\epsilon_n y_n \to y_0$, up to a subsequence. 
\end{lemma}

\begin{proof}
	Since each $\{u_n\}$ satisfies \eqref{Iuepsindentity}, arguing as in the proof of Lemma \ref{LemPSseqbcon1} and using Lemma \ref{Lemcepsa0V0relcon1}, we deduce that  $\{u_n\}$ is bounded in $Y_{a_0, V_0}.$ Consequently, the sequence $\{w_n\}$ is also bounded in $Y_{a_0, V_0}.$ Hence, up to a subsequence, there exists $w \in Y_{a_0, V_0} \setminus \{0\}$ such that 
	\begin{equation} \label{weakconwntowcon1}
		w_n \rightharpoonup w \, \, \, \text{in } Y_{a_0, V_0}\setminus \{0\} \, \, \, \text{as } n \to \infty.
	\end{equation}
Moreover, by Lemma \ref{Lemintroyepscon1}, we have
\begin{equation}\label{inqposwcon1}
	\int_{B_R(0)} |w|^p \, dx \ge \sigma >0.
\end{equation}

We now prove the lemma in several steps.

\noindent
Claim $1.$ The sequence $\{\epsilon_n y_n\}$ is bounded. 

To prove the claim, we first show that
\begin{equation} \label{dist0ninftyC1}
	\liminf_{n \to \infty} \text{dist}(\epsilon_n y_n, \bar{\Lambda}) =0.
\end{equation}
Suppose, by contradiction, that \eqref{dist0ninftyC1} does not hold. Then, there exist $\delta >0$ and a subsequence of $\{\epsilon_n y_n\},$ still denoted by $\{\epsilon_n y_n\},$ such that
\begin{equation}
	\text{dist}(\epsilon_n y_n, \bar{\Lambda}) \ge \delta \quad \text{for all } n \in \mathbb{N}.
\end{equation}

Consequently, there exists $r>0$ such that $B_r(\epsilon_n y_n) \subset \Lambda^c$ for all $n \in \mathbb{N}$. Since $w \ge 0$, there exists a sequence $\{\varphi_i\} \subset Y_{a_0, V_0}$ such that $\varphi_i \ge 0$, each $\varphi_i$ has compact support in $\mathbb{R}^N,$ and $\varphi_i \to w$ strongly in $Y_{a_0, V_0}$ as $i \to \infty$. Fix $i \in \mathbb{N}.$ Taking $\varphi_i$ as a test function, we obtain
\begin{equation} \label{Hpqinq001}
\begin{aligned}
	& \int_{\mathbb{R}^N} \Big(  H(\nabla w_n)^{p-1} \nabla_\xi H(\nabla w_n) \nabla \varphi_i  +  a_{\epsilon_n}(x+y_n)   H(\nabla w_n)^{q-1} \nabla_\xi H(\nabla w_n) \nabla \varphi_i   \Big) \, dx \\
	& \qquad \qquad \qquad \qquad \quad + \int_{\mathbb{R}^N} V_{\epsilon_n} (x+y_n) \Big( |w_n|^{p-2} w_n \varphi_i + a_{\epsilon_n} (x+y_n) |w_n|^{q-2} w_n \varphi_i  \Big) \, dx \\
	& = \int_{\mathbb{R}^N} \left(    \int_{\mathbb{R}^N}  \frac{G_{\epsilon_n} (y+y_n, w_n ) }  {H^0(x-y)^\mu } \, dy \right) g_{\epsilon_n}(x+y_n, w_n) \varphi_i \, dx.
\end{aligned}
\end{equation}

We observe that, for $x \in B_{ \frac{r}{\epsilon_n}} (0)$,  $\epsilon_n x + \epsilon_n y_n \in B_r(\epsilon_n y_n) \subset \Lambda^c$. Therefore, for $n$ sufficiently large, it follows from $(g_2), (g_3)$ and Lemma \ref{Leml0Gep} that
\begin{equation}\label{Gepsinq002}
\begin{aligned}
& \int_{\mathbb{R}^N} \left(    \int_{\mathbb{R}^N}  \frac{G_{\epsilon_n} (y+y_n, w_n ) }  {H^0(x-y)^\mu } \, dy \right) g_{\epsilon_n}(x+y_n, w_n) \varphi_i \, dx \\
& \le \frac{l_0}{2} \int_{\mathbb{R}^N} g_{\epsilon_n}(x+y_n, w_n) \varphi_i \, dx \\
& = \frac{l_0}{2} \int_{B_{\frac{r}{\epsilon_n}} (0)} g_{\epsilon_n}(x+y_n, w_n) \varphi_i \, dx + \frac{l_0}{2} \int_{B_{\frac{r}{\epsilon_n}}^c (0)} g_{\epsilon_n}(x+y_n, w_n) \varphi_i \, dx \\
& \le \frac{V_0}{2} \int_{\mathbb{R}^N} ( |w_n|^{p-1} + |w_n|^{q-1}  ) \varphi_i \, dx + C \int_{B_{\frac{r}{\epsilon_n}}^c (0)} f(w_n) \varphi_i \, dx.
\end{aligned}
\end{equation}

Furthermore, combining \eqref{Hpqinq001} and \eqref{Gepsinq002}, we obtain
\begin{equation} \label{comb001con1}
	\begin{aligned}
		&\int_{\mathbb{R}^N} \Big(  H(\nabla w_n)^{p-1} \nabla_\xi H(\nabla w_n) \nabla \varphi_i  +  a_0  H(\nabla w_n)^{q-1} \nabla_\xi H(\nabla w_n) \nabla \varphi_i   \Big) \, dx \\
		& \qquad \qquad \qquad \qquad \qquad \qquad  + \int_{\mathbb{R}^N} V_0 \Big( |w_n|^{p-2} w_n \varphi_i + a_0 |w_n|^{q-2} w_n \varphi_i  \Big) \, dx \\
		& \le C \int_{B_{\frac{r}{\epsilon_n}}^c (0)} f(w_n) \varphi_i \, dx.
	\end{aligned}
\end{equation}
Since $\varphi_i$ has compact support, it follows from \eqref{fFinqptau1} and \eqref{weakconwntowcon1}
 that
\begin{equation} \label{comb002con1}
	\int_{B_{\frac{r}{\epsilon_n}}^c (0)} f(w_n) \varphi_i \, dx \to 0,
\end{equation}
and 
\begin{equation} \label{com003c0n1}
\begin{aligned}
	 &\int_{\mathbb{R}^N} \Big(  H(\nabla w_n)^{p-1} \nabla_\xi H(\nabla w_n) \nabla \varphi_i  +  a_0  H(\nabla w_n)^{q-1} \nabla_\xi H(\nabla w_n) \nabla \varphi_i   \Big) \, dx \\
	 & \qquad \qquad \qquad \qquad \qquad \qquad  \qquad + \int_{\mathbb{R}^N} V_0 \Big( |w_n|^{p-2} w_n \varphi_i + a_0 |w_n|^{q-2} w_n \varphi_i  \Big) \, dx \\
	 & \to \int_{\mathbb{R}^N} \Big(  H(\nabla w)^{p-1} \nabla_\xi H(\nabla w) \nabla \varphi_i  +  a_0  H(\nabla w)^{q-1} \nabla_\xi H(\nabla w) \nabla \varphi_i   \Big) \, dx \\
	 & \qquad \qquad \qquad \qquad \qquad \qquad \qquad  + \int_{\mathbb{R}^N} V_0 \Big( |w|^{p-2} w \varphi_i + a_0 |w|^{q-2} w \varphi_i  \Big) \, dx \\
\end{aligned}
\end{equation}
as $n \to \infty$. Combining \eqref{comb001con1}, \eqref{comb002con1} and \eqref{com003c0n1}, we obtain
\begin{equation}\label{inqlesseq0con1}
	\begin{aligned}
    &	\int_{\mathbb{R}^N} \Big(  H(\nabla w)^{p-1} \nabla_\xi H(\nabla w) \nabla \varphi_i  +  a_0  H(\nabla w)^{q-1} \nabla_\xi H(\nabla w) \nabla \varphi_i   \Big) \, dx \\
	& \qquad \qquad \qquad \qquad \quad + \int_{\mathbb{R}^N} V_0 \Big( |w|^{p-2} w \varphi_i + a_0 |w|^{q-2} w \varphi_i  \Big) \, dx \le 0
	 \end{aligned}
\end{equation}
Passing to the limit as $i \to \infty$ in \eqref{inqlesseq0con1}, we infer that
\begin{equation}
	\int_{\mathbb{R}^N} \Big( H(\nabla w)^p  + a_0 H(\nabla w)^q + V_0 (|w|^p + a_0 |w|^q )  \Big) \, dx=0.
\end{equation}
Therefore, $w \equiv 0$ in $\mathbb{R}^N,$ which contradicts \eqref{inqposwcon1}. Hence, Claim $1$ is proved.

From \eqref{dist0ninftyC1}, there exist a subsequence of $\{\epsilon_n y_n\}$, still denoted by $\{\epsilon_n y_n\},$ and $y_0 \in \bar{\Lambda}$ such that $\epsilon_n y_n \to y_0$.

\noindent
Claim $2$. $y_0 \in \Lambda.$

Indeed,  $w_n$ is a solution of the following problem
	\begin{equation} \label{wnsolprobcon1}
	\begin{aligned}
		&\qquad \qquad \qquad - \text{div}\big( H(\nabla u)^{p-1} \nabla_\xi H(\nabla u) + a_{\epsilon_n}(x+y_n) H(\nabla u)^{q-1} \nabla_\xi H(\nabla u)  \big) \\
		& \quad+V_{\epsilon_n} (x+ y_n) \big( |u|^{p-2} u + a_{\epsilon_n}(x+y_n) |u|^{q-2}u \big) 
		= \left( \int_{\mathbb{R}^N}  \frac{G_{\epsilon_n}(y+y_n, u)}{H^0(x-y)^\mu} \, dy \right) g_{\epsilon_n}(x+y_n, u) \quad \text{in} \, \, \mathbb{R}^N,
	\end{aligned}
\end{equation}
where $V_{\epsilon_n} (x+y_n) = V(\epsilon_n x + \epsilon_n y_n),$ $g_{\epsilon_n}(x+y_n, u) = g(\epsilon_n x + \epsilon_n y_n, u)$ and $G_{\epsilon_n}(y+y_n, u) = G(  \epsilon_n y + \epsilon_n y_n, u  ).$
Then, by passing to the limit as  $n \to \infty$, we deduce that the weak limit $w$ is a critical point of the limiting energy functional
\begin{align*}
	\tilde{L}_0 (u) & = \frac{1}{p} \int_{\mathbb{R}^N} \big( H(\nabla u)^p + V(y_0) |u|^p \big) \, dx + \frac{1}{q} \int_{\mathbb{R}^N} a(y_0)  \big( H(\nabla u)^q + V(y_0) |u|^q \big) \, dx \\
	&   \qquad \qquad \qquad \qquad - \frac{1}{2} \int_{\mathbb{R}^N} \left(   \int_{\mathbb{R}^N}     \frac{G(y_0, u)}{H^0(x-y)^\mu } \, dy \right) G(y_0, u) \, dx,
\end{align*}
where 
\[ G(y_0, u) = \chi(y_0) F(u) + (1- \chi(y_0)) \tilde{F}(u). \]

We also define the following energy functional $L_0 : Y_{a_0, V_0} \to \mathbb{R}$ by 
\begin{align*}
	L_0(u) & = \frac{1}{p} \int_{\mathbb{R}^N} \big( H(\nabla u)^p + V(y_0) |u|^p \big) \, dx + \frac{1}{q} \int_{\mathbb{R}^N} a(y_0)  \big( H(\nabla u)^q + V(y_0) |u|^q \big) \, dx \\
	&   \qquad \qquad \qquad \qquad - \frac{1}{2} \int_{\mathbb{R}^N} \left(   \int_{\mathbb{R}^N}     \frac{F(u)}{H^0(x-y)^\mu } \, dy \right) F(u) \, dx.
\end{align*}
Let $\tilde{c}_0$ denote the mountain-pass level of $\tilde{L}_0$, and let $c_0$ denote the mountain-pass level associated with $L_0.$ Since $G(y_0, s) \le F(s)$ for all $s>0$, it follows immediately that
 $c_0 \le \tilde{c}_0.$
 Furthermore, by Fatou's lemma and Lemma \ref{Lemcepsa0V0relcon1}, we obtain
\begin{align*}
c_0 & \le \tilde{c}_0\le \tilde{L}_0(w) = \tilde{L}_0 (w) - \frac{1}{\theta } 
           \langle  \tilde{L}_0^\prime (w), w \rangle \\
& = \left( \frac{1}{p} - \frac{1}{\theta}  \right) \int_{\mathbb{R}^N} \Big(  H(\nabla w)^p + V(y_0) |w|^p  \Big) \, dx + \left( \frac{1}{q} - \frac{1}{\theta}  \right) \int_{\mathbb{R}^N} a(y_0)\Big(  H(\nabla w)^q + V(y_0) |w|^q  \Big) \, dx \\
& \qquad \qquad \quad  + \int_{\mathbb{R}^N} \left( \int_{\mathbb{R}^N}  \frac{G(y_0, w)}{H^0(x-y)^\mu}  \, dy \right)   
\left(   \frac{1}{\theta} g(y_0, w) w - \frac{1}{2} G(y_0, w)  \right) \, dx \\
& \le \liminf_{n \to \infty}   \left[      \left( \frac{1}{p} - \frac{1}{\theta}  \right) \int_{\mathbb{R}^N} \Big(  H(\nabla w_n)^p + V_{\epsilon_n}(x+y_n) |w_n|^p  \Big) \, dx \right. \\
&   \left.  \qquad \qquad   \quad   + \left( \frac{1}{q} - \frac{1}{\theta}  \right) \int_{\mathbb{R}^N} a_{\epsilon_n}(x+y_n) \Big(  H(\nabla w_n)^q + V_{\epsilon_n}(x+y_n) |w_n|^q  \Big) \, dx \right. \\
& \left. \qquad \qquad \quad + \int_{\mathbb{R}^N} \left( \int_{\mathbb{R}^N}  \frac{G_{\epsilon_n}(y+y_n, w_n)}{H^0(x-y)^\mu}  \, dy \right)   
\left(   \frac{1}{\theta} g_{\epsilon_n}(x+y_n, w_n) w_n - \frac{1}{2} G_{\epsilon_n}(x+y_n, w_n)  \right) \, dx 
\right] \\
& = \liminf_{n \to \infty} \left[ I_{\epsilon_n} (u_n) - \frac{1}{\theta}  \langle  I_{\epsilon_n}^\prime (u_n), u_n  \rangle \right] \\
& = \liminf_{n \to \infty} c_{\epsilon_n} \le c_{a_0, V_0}.
\end{align*}

Consequently, $c_0 \le c_{a_0, V_0}$, which implies that $V(y_0) \le V_0 = V(0)$ and $a(y_0) \le a_0 = a(0)$. Then, by conditions $(V_1)$ and $(V_2)$, we can see that $y_0 \notin \partial \Lambda$, and hence $y_0 \in \Lambda.$ Furthermore, we  have $V(y_0)= V_0$ and $a(y_0) = a_0$. Therefore, $y_0 \in \mathcal{O}.$

\noindent
Claim $3$.  $w_n \to w$ in $Y_{a_0, V_0}$ as $n \to \infty$. \\
We first define 
 \[ \Lambda_n = \frac{\Lambda - \epsilon_n y_n}{\epsilon_n}, \]
and 
\[ \chi_n^1 (x) = \begin{cases}
	&1 \quad \text{if } x \in \Lambda_n, \\
	& 0 \quad \text{if } x \in \Lambda_n^c,
\end{cases}  
\qquad \qquad \chi_n^2 (x) = 1- \chi_n^1 (x).
\]

Let us consider the following functions:
\begin{align*}
& m_n^1(x)= \left[     \left(   \frac{1}{p} - \frac{1}{\theta }  \right)  V_{\epsilon_n} (x + y_n) |w_n|^p + \left(   \frac{1}{q} - \frac{1}{\theta }   \right) a_{\epsilon_n} ( x + y_n )   V_{\epsilon_n} (x + y_n) |w_n|^q  \right] \chi_n^1 (x), \\
&   m_n^2(x)= \left[     \left(   \frac{1}{p} - \frac{1}{\theta }  \right)  V_{\epsilon_n} (x + y_n) |w_n|^p + \left(   \frac{1}{q} - \frac{1}{\theta }   \right) a_{\epsilon_n} ( x + y_n )   V_{\epsilon_n} (x + y_n) |w_n|^q \right. \\
& \qquad \qquad   \left.     +    \left( \int_{\mathbb{R}^N}  \frac{G_{\epsilon_n}(y+y_n, w_n)}{H^0(x-y)^\mu}  \, dy \right)   
 \left(   \frac{1}{\theta} g_{\epsilon_n}(x+y_n, w_n) w_n - \frac{1}{2} G_{\epsilon_n}(x+y_n, w_n)  \right)        \right] \chi_n^2 (x), \\
& m_n^3 (x) = \left[      \left( \int_{\mathbb{R}^N}  \frac{G_{\epsilon_n}(y+y_n, w_n)}{H^0(x-y)^\mu}  \, dy \right)   
\left(   \frac{1}{\theta} g_{\epsilon_n}(x+y_n, w_n) w_n - \frac{1}{2} G_{\epsilon_n}(x+y_n, w_n)  \right)    \right] \chi_n^1 (x). 
\end{align*}

It follows from assumptions $(f_4)$ and $(g_3)$ that 
\[ m_n^i(x) \ge 0, \quad i=1, 2, 3,   \quad x \in \mathbb{R}^N.\] 
Furthermore, since
\[ w_n (x) \to w(x) \, \, \text{a.e. in } \mathbb{R}^N \, \, \text{and } \epsilon_n y_n \to y_0 \in \Lambda, \]
we have 
\[ \chi_n^1 (x) \to 1, \,\,  m_n^1(x) \to m^1 (x), \, \, m_n^2(x) \to 0 \, \, \text{and }   m_n^3(x) \to m^3(x) \, \,  \text{a.e. in } \mathbb{R}^N, \]

where 
\begin{align*}
	& m^1(x) =     \left(   \frac{1}{p} - \frac{1}{\theta }  \right)  V(y_0) |w|^p + \left(   \frac{1}{q} - \frac{1}{\theta }   \right) a(y_0) V( y_0) |w|^q , \\
	& m^3(x) = \left(    \int_{\mathbb{R}^N}  \frac{F(w)}{H^0(x-y)^\mu } \, dy  \right) \left(   \frac{1}{\theta } f(w)w - \frac{1}{2} F(w) \right). 
\end{align*}

Then, by Fatou's lemma and Lemma \ref{Lemcepsa0V0relcon1}, we obtain
\begin{equation} \label{wnstroconwconls1}
\begin{aligned}
	c_{a_0, V_0}&  \ge \limsup_{n \to \infty} c_{\epsilon_n} = \limsup_{n \to \infty} \left[  I_{\epsilon_n}(u_n) - \frac{1}{\theta} \langle I_{\epsilon_n}^\prime (u_n), u_n  \rangle    \right] \\
	& \ge \limsup_{n \to \infty} \left[   \left( \frac{1}{p} - \frac{1}{\theta}  \right) \int_{\mathbb{R}^N}  H(\nabla w_n)^p    \, dx   + \left( \frac{1}{q} - \frac{1}{\theta}  \right) \int_{\mathbb{R}^N} a_{\epsilon_n}(x+y_n)   H(\nabla w_n)^q \, dx \right. \\
	& \left. \qquad \qquad \qquad  \quad  + \int_{\mathbb{R}^N}    \big(  m_n^1(x) + m_n^2(x) + m_n^3(x) \big)  \, dx  \right] \\
	& \ge \liminf_{n \to \infty} \left[   \left( \frac{1}{p} - \frac{1}{\theta}  \right) \int_{\mathbb{R}^N}  H(\nabla w_n)^p    \, dx   + \left( \frac{1}{q} - \frac{1}{\theta}  \right) \int_{\mathbb{R}^N} a_{\epsilon_n}(x+y_n)   H(\nabla w_n)^q \, dx \right. \\
	& \left. \qquad \qquad \qquad  \quad  + \int_{\mathbb{R}^N}    \big(  m_n^1(x) + m_n^2(x) + m_n^3(x) \big)  \, dx  \right] \\
	& \ge   \left( \frac{1}{p} - \frac{1}{\theta}  \right) \int_{\mathbb{R}^N}  H(\nabla w)^p    \, dx   + \left( \frac{1}{q} - \frac{1}{\theta}  \right) \int_{\mathbb{R}^N} a(y_0)   H(\nabla w)^q \, dx
	 \\ 
	 & \qquad \qquad \qquad  \quad + \int_{\mathbb{R}^N}    \big(  m^1(x) + m^3(x) \big)  \, dx  
	  \ge c_{a_0, V_0}.
\end{aligned}
\end{equation}
It follows from \eqref{wnstroconwconls1} that
\begin{equation} \label{wntow1con11}
\int_{\mathbb{R}^N}  \big( H(\nabla w_n)^p    + a_{\epsilon_n}(x+y_n)   H(\nabla w_n)^q \big) \, dx \to \int_{\mathbb{R}^N}  \big( H(\nabla w)^p    + a(y_0)  H(\nabla w)^q \big) \, dx,
\end{equation}
and 
\begin{equation} \label{wntow2con11}
	m_n^1 \to m^1, \quad m_n^2 \to 0, \quad  m_n^3 \to m^3 \quad \text{in } L^1(\mathbb{R}^N).
\end{equation}
Consequently,
\begin{equation} \label{wntow3con11}
  \int_{\mathbb{R}^N}	V_{\epsilon_n} (x + y_n) \big( |w_n|^p +  a_{\epsilon_n} ( x + y_n )    |w_n|^q \big)  \, dx \to \int_{\mathbb{R}^N} V(y_0) \big( |w|^p + a(y_0)|w|^q  \big) \, dx.
\end{equation}
Combining \eqref{wntow1con11}, \eqref{wntow2con11}, and \eqref{wntow3con11}, we conclude that $w_n \to w$ in $Y_{a_0, V_0}$. This completes the proof.
\end{proof}


We next employ the Moser iteration method to establish uniform  $L^\infty$-bounds and the decay property of solutions. These properties will be instrumental in determining the concentration location of solutions.
\begin{lemma}\label{LemMositewninf}
	Let $w_n$ be the sequence defined  in Lemma \ref{Lemepsnyncony0con1}. Then $w_n \in L^\infty(\mathbb{R}^N),$ and there exists a constant  $C>0,$ independent of $n,$ such that 
	\[ \lVert w_n \rVert_{L^\infty(\mathbb{R}^N)}\le C \quad \text{ for all } n \in \mathbb{N}.\] Moreover, 
	\begin{equation} \label{|x|toinftyproof}
		\lim_{|x| \to \infty} w_n(x)=0 \quad \text{uniformly in } n \in \mathbb{N}. 
    \end{equation}
\end{lemma}

\begin{proof}
	Recall that $w_n$ is a solution of problem \eqref{wnsolprobcon1}. By Lemma \ref{Lemepsnyncony0con1}, the sequence $\{ w_n\}$ is bounded and $w_n \to w$ strongly in $Y_{a_0, V_0}.$ Moreover, following the argument in the proof of Lemma \ref{Leml0Gep}, we obtain, for every $n \in \mathbb{N},$
	\begin{equation} \label{GepsCnewinq}
	\left|    \int_{\mathbb{R}^N}  \frac{G_{\epsilon_n}(y+y_n, w_n)}{H^0(x-y)^\mu } \, dy  \right| \le C,
	\end{equation}
	where $C>0$ is independent of $n.$ Consequently, by the standard Moser iteration argument (see \cite[Theorem $3.1$]{GasWin20}), there exists a constant $C >0$ such that
 \begin{equation}
 	\lVert w_n \rVert_{L^\infty(\mathbb{R}^N)}\le C \quad \text{uniformly for } n \in \mathbb{N}.
 \end{equation}

 We next establish the decay estimate for the sequence  $\{w_n\}$. Let $R >0$ be arbitrary and choose $r$ such that  $0<r \le \frac{R}{2}.$ Let $\psi \in C^\infty(\mathbb{R}^N)$ be a cut-off function satisfying  $0 \le \psi \le 1$, $\psi=1$ in $\mathbb{R}^N \setminus B_R(0),$ $\psi = 0$ in $B_{R-r}(0),$ and $|\nabla \psi| \le \frac{2}{r}$. For $n \in \mathbb{N},$ let $M >0$ and $\beta >1$ to be determined later, and define  $w_{M, n}(x)= \min\{ w_n(x), M\}.$ We further introduce
	\[ z_{M, n} = \psi^q w_n w_{M, n}^{p(\beta -1)} \quad \text{and} \quad v_{M, n}= \psi w_n w_{M, n}^{\beta -1}. \]
Using $z_{M, n}$ as a test function in \eqref{wnsolprobcon1}, we obtain
		\begin{equation} \label{Moserittestfunccon1}
		\begin{aligned}
			&  \quad  \int_{\mathbb{R}^N} \big( H(\nabla w_n)^{p-1} \nabla_\xi H(\nabla w_n) \nabla z_{M, n}+ a_{\epsilon_n}(x+y_n) H(\nabla w_n)^{q-1} \nabla_\xi H(\nabla w_n)\nabla z_{M, n}  \big) \, dx \\
			& \qquad \qquad + \int_{\mathbb{R}^N} V_{\epsilon_n} (x+ y_n) \big( |w_n|^{p-2} w_n z_{M, n} + a_{\epsilon_n}(x+y_n) |w_n|^{q-2}w_n z_{M, n} \big) \, dx\\ 
			& \qquad \qquad = \int_{\mathbb{R}^N} \left( \int_{\mathbb{R}^N}  \frac{G_{\epsilon_n}(y+y_n, w_n)}{H^0(x-y)^\mu} \, dy \right) g_{\epsilon_n}(x+y_n, w_n) z_{M, n} \, dx.
		\end{aligned}
	\end{equation}
	A direct computation gives
\begin{equation}\label{nablazMnderMos}
	\nabla z_{M, n} = q \psi^{q-1} w_n w_{M, n}^{p(\beta -1)} \nabla \psi + \psi^q w_{M, n}^{p(\beta -1)} \nabla w_n + p(\beta -1) \psi^q w_n  w_{M, n}^{p(\beta -1)-1} \nabla w_{M, n}.
\end{equation}
	From \eqref{Moserittestfunccon1}, \eqref{nablazMnderMos}, and \eqref{GepsCnewinq}, we infer that
\begin{equation} \label{Moseritinqputto1}
	\begin{aligned}
	& 	\int_{\mathbb{R}^N} \psi^q w_{M, n}^{p(\beta -1)} H(\nabla w_n)^p \, dx 
	      + \int_{\mathbb{R}^N} a_{\epsilon_n} (x+y_n) \psi^q w_{M, n}^{p(\beta -1)} H(\nabla w_n)^q \, dx \\
	& \quad + q \int_{\mathbb{R}^N} \psi^{q-1} w_n w_{M, n}^{ p(\beta -1)} H(\nabla w_n)^{p-1} \nabla_\xi H(\nabla w_n) \nabla \psi \, dx  + V_0 \int_{\mathbb{R}^N} \psi^q |w_n|^p w_{M, n}^{p(\beta -1)} \, dx   \\
	& \quad +  \int_{\mathbb{R}^N} a_{\epsilon_n} (x+y_n) \Big( q \psi^{q-1} w_n w_{M, n}^{p(\beta -1)} H(\nabla w_n)^{q-1} \nabla_\xi H(\nabla w_n) \nabla \psi \, dx + V_0 \psi^{q} |w_n|^q w_{M, n}^{p(\beta -1)} \Big)\, dx \\
	&  \le C \int_{\mathbb{R}^N} f(w_n) \psi^q w_n w_{M, n}^{p(\beta -1)} \, dx.
	\end{aligned}
\end{equation}
By Young’s inequality, we have
\begin{equation}\label{Moseritinqputto2}
\begin{aligned}
&	\left|  \int_{\mathbb{R}^N} \psi^{q-1} w_n w_{M,n}^{p(\beta -1)} H(\nabla w_n)^{p-1} \nabla_\xi H(\nabla w_n) \nabla \psi \, dx  \right| \\
	& \le \frac{p-1}{p} \int_{\mathbb{R}^N} \psi^{\frac{(q-1)p}{p-1}} w_{M, n}^{p(\beta -1)} H(\nabla w_n)^p \, dx + \frac{1}{p} \int_{\mathbb{R}^N} |w_n|^p  w_{M, n}^{p(\beta -1)} |\nabla \psi |^p \, dx \\
	& \le  \frac{p-1}{p} \int_{\mathbb{R}^N} \psi^q w_{M, n}^{p(\beta -1)} H(\nabla w_n)^p \, dx + \frac{1}{p} \int_{\mathbb{R}^N} |w_n|^p  w_{M, n}^{p(\beta -1)} |\nabla \psi |^p \, dx. 
\end{aligned}
\end{equation}
Again, by Young’s inequality, we obtain
\begin{equation} \label{Moseritinqputto3}
	\begin{aligned}
		&	\left|    \int_{\mathbb{R}^N} a_{\epsilon_n} (x+y_n) \psi^{q-1} w_n w_{M, n}^{p(\beta -1)} H(\nabla w_n)^{q-1} \nabla_\xi H(\nabla w_n) \nabla \psi \, dx     \right| \\
		& \le \frac{C(q-1) }{q} \int_{\mathbb{R}^N} a_{\epsilon_n }(x+y_n) \psi^q w_{M, n}^{p(\beta -1)} H(\nabla w_n)^q \, dx + \frac{1}{q} \int_{\mathbb{R}^N} a_{\epsilon_n }(x+y_n) |w_n|^q w_{M, n}^{p(\beta -1)} |\nabla \psi|^q \, dx \\
		& \le  C_1 \int_{\mathbb{R}^N} a_{\epsilon_n }(x+y_n) \psi^q w_{M, n}^{p(\beta -1)} H(\nabla w_n)^q \, dx + C_2 \int_{\mathbb{R}^N}  |w_n|^q w_{M, n}^{p(\beta -1)} |\nabla \psi|^q \, dx.
	\end{aligned}
\end{equation}
	Combining \eqref{Moseritinqputto1}, \eqref{Moseritinqputto2}, and \eqref{Moseritinqputto3}, we have
	\begin{equation}
	\begin{aligned}
	&	\int_{\mathbb{R}^N} \psi^q w_{M, n}^{p(\beta -1)} H(\nabla w_n)^p \, dx + V_0 \int_{\mathbb{R}^N} \psi^q |w_n|^p w_{M, n}^{p(\beta -1)}  \, dx  \\
	&	\le C_3 \int_{\mathbb{R}^N} |w_n|^p w_{M, n}^{p(\beta -1)} |\nabla \psi|^p \, dx + C_4 
		 \int_{\mathbb{R}^N} |w_n|^q w_{M, n}^{p(\beta -1)} |\nabla \psi|^q \, dx + C \int_{\mathbb{R}^N} f(w_n) \psi^q w_n w_{M, n}^{p(\beta -1)} \, dx.
	\end{aligned}
	\end{equation}
Using \eqref{fFinqptau1}, we deduce
\begin{equation}
\begin{aligned}
	\int_{\mathbb{R}^N} \psi^q w_{M, n}^{p(\beta -1)} H(\nabla w_n)^p \, dx 
	& \le C_5 \int_{\mathbb{R}^N} |w_n|^p w_{M, n}^{p(\beta -1)} |\nabla \psi|^p \, dx + C_6 \int_{\mathbb{R}^N} |w_n|^q w_{M, n}^{p(\beta -1)} |\nabla \psi|^q \, dx \\
	& \qquad \qquad  \qquad \qquad + C_7 \int_{\mathbb{R}^N} \psi^q |w_n|^{p^*} w_{M, n}^{p(\beta -1)} \, dx.
\end{aligned}
\end{equation}
The Sobolev inequality yields
\begin{equation}
\begin{aligned}
&	\rVert \psi^{\frac{q}{p}} w_n w_{M, n}^{\beta -1} \rVert_{L^{p^*}(\mathbb{R}^N)}^p      
 \le C \int_{\mathbb{R}^N} \left| \nabla ( \psi^{\frac{q}{p}}  w_n w_{M, n}^{\beta -1}  )\right|^p \, dx \\
& \le C \beta^p \left(  \int_{\mathbb{R}^N} |w_n|^p w_{M, n}^{p(\beta -1)} |\nabla \psi|^p \, dx      
    + \int_{\mathbb{R}^N} |w_n|^q w_{M, n}^{p(\beta -1)} |\nabla \psi|^q \, dx   
       +  \int_{\mathbb{R}^N} \psi^q |w_n|^{p^*} w_{M, n}^{p(\beta -1)} \, dx  \right) \\
 & \le  C \beta^p \left(  \int_{\mathbb{R}^N} |w_n|^p w_{M, n}^{p(\beta -1)} |\nabla \psi|^p \, dx      
 + \int_{\mathbb{R}^N} |w_n|^p w_{M, n}^{p(\beta -1)} |\nabla \psi|^q \, dx   
 +  \int_{\mathbb{R}^N} \psi^q |w_n|^{p^*} w_{M, n}^{p(\beta -1)} \, dx  \right).
\end{aligned}
\end{equation}
Now, proceeding along the lines of the proof in \cite[Lemma $6.1$]{ZhaZuoRad24}, we conclude that \eqref{|x|toinftyproof} holds.
\end{proof}

\begin{remark}
	Since Euclidean norm $|\cdot|$ and Finsler norm $H^0$ are equivalent on $\mathbb{R}^N,$ it follows from \eqref{equivC12H0} that
	\begin{equation} \label{H0toinftyRem}
		\lim_{H^0(x) \to \infty} w_n(x)=0 \quad \text{uniformly in } n \in \mathbb{N}. 
	\end{equation}
\end{remark}


\subsection{Exponential decay estimates for Finsler double-phase equations}
The exponential decay estimates for the  classical $(p,q)$-Laplacian have been established in \cite{ZhaZhaRad26}. A similar approach can be extended to the Finsler $(p,q)$-Laplacian,  $- \Delta_{H, p} - \Delta_{H, q},$ by considering the exponential barrier
\[ \psi(x) = C_0 \exp(-c_0 H^0(x) ), \]
where $c_0, C_0 >0.$ Using the properties of the dual Finsler norm $H^0$ stated in Lemma \ref{LH}, together with 
\[  \nabla_\xi H(\nabla H^0(x)) = \frac{x}{H^0(x)},  \qquad   \text{div}\left(  \frac{x}{H^0(x)}\right) = \frac{N-1}{H^0(x)}, \quad  x \neq 0, \]
a direct computation yields
	\[ - \Delta_{H, m} \psi = \psi^{m-1} \left[  -(m-1) c_0^m + \frac{N-1}{H^0(x)} c_0^{m-1} \right], \, m \in \{p, q\}. \]
Consequently, choosing  $c_0>0$ sufficiently small, one can verify the corresponding supersolution inequality and obtain exponential decay by the comparison principle. However, due to the spatial dependence of $a(x)$, the above argument is not directly applicable under assumption $(A_0)$, as it formally involves $\nabla a(x)$. Instead, we establish exponential decay through exterior energy estimates and a local iteration argument, without imposing additional regularity assumptions on $a(x)$.


\begin{lemma}\label{LemcCexpdecay}
There exist constants  $c, C>0,$ independent of $n$, such that, for all sufficiently large $n$,
\[ w_n(x) \le C \exp( -cH^0(x)) \quad \text{for almost every } x \in \mathbb{R}^N. \]
\end{lemma}

\begin{proof}
	By Lemma \ref{LemMositewninf}, assumptions $(f_2)$ and $(g_2),$ and \eqref{GepsCnewinq}, there exists $R_0>0,$ independent of $n,$ such that 
\begin{equation*}
\begin{aligned}
\left(  \int_{\mathbb{R}^N}  \frac{G_{\epsilon_n}(y+y_n, w_n)}{H^0(x-y)^\mu } \, dy  \right) g_{\epsilon_n}(x+y_n, w_n)
&  \le \left(  \int_{\mathbb{R}^N}  \frac{G_{\epsilon_n}(y+y_n, w_n)}{H^0(x-y)^\mu } \, dy  \right) f(w_n) \\
& \le \frac{V_0}{2} \big( w_n^{p-1} + a_{\epsilon_n} (x+y_n) w_n^{q-1}  \big) \quad \text{for  all } H^0(x) \ge R.
\end{aligned}
\end{equation*}
Since $ V_{\epsilon_n}(x+y_n) \ge V_0 >0,$ it follows that 
\begin{equation} \label{neginqcon1}
\begin{aligned}
& - \text{div}\big(   H(\nabla w_n)^{p-1} \nabla_\xi H(\nabla w_n)  +   a_{\epsilon_n} (x+y_n) H(\nabla w_n)^{q-1} \nabla_\xi H(\nabla w_n)    \big) + \frac{V_0}{2} ( w_n^{p-1} + a_{\epsilon_n} (x+y_n) w_n^{q-1} ) \\
&\quad  = \left(  \int_{\mathbb{R}^N}  \frac{G_{\epsilon_n}(y+y_n, w_n)}{H^0(x-y)^\mu } \, dy  \right) g_{\epsilon_n}(x+y_n, w_n) - \left[  V_{\epsilon_n}(x+y_n) - \frac{V_0}{2}    \right] \Big(    w_n^{p-1}  + a_{\epsilon_n} (x+y_n) w_n^{q-1}  \Big) \\
& \quad \le   \left(  \int_{\mathbb{R}^N}  \frac{G_{\epsilon_n}(y+y_n, w_n)}{H^0(x-y)^\mu } \, dy  \right) f(w_n) 
       - \frac{V_0}{2} \big( w_n^{p-1} + a_{\epsilon_n} (x+y_n) w_n^{q-1}  \big) \le 0,
\end{aligned}
\end{equation}
in the exterior domain 
\[ \Omega_{R_0} = \{ x \in \mathbb{R}^N : H^0(x) > R_0\}.   \]
We first establish an exponential decay estimate for the energy of $w_n$ in the exterior domain.
For $R \ge R_0,$ choose a cutoff function $\eta_R : \mathbb{R}^N \to [0, 1]$ satisfying 
\begin{align*}
	\eta_R(x)= \begin{cases}
		 0, \quad H^0(x) \le R, \\
		 1, \quad H^0(x) \ge R+1.
	\end{cases}
\quad 	\text{and} \qquad   |\nabla \eta_R | \le C,
\end{align*}
where $C >0$ is independent of $R$.  Taking $w_n \eta_R^q$ as a test function in \eqref{neginqcon1}, we obtain
\begin{equation} \label{inqtestfunccon1}
\begin{aligned}
&	\int_{\mathbb{R}^N} \eta_R^q \Big[  H(\nabla w_n)^p + a_{\epsilon_n}(x+y_n) H(\nabla w_n)^q  \Big] \, dx + \frac{V_0}{2} \int_{\mathbb{R}^N} \eta_R^q (w_n^p + a_{\epsilon_n}(x+y_n) w_n^q ) \, dx  \\
& \le - q \int_{\mathbb{R}^N} w_n \eta_R^{q-1} [ H(\nabla w_n)^{p-1} \nabla_\xi H(\nabla w_n)  + a_{\epsilon_n}(x+y_n)   H(\nabla w_n)^{q-1} \nabla_\xi H(\nabla w_n)  ] \cdot \nabla \eta_R \, dx. 
\end{aligned}
\end{equation}
By Young's inequality, for every $\delta >0,$ we deduce
\begin{equation}
	 q w_n \eta_R^{q-1} H(\nabla w_n)^{p-1} | \nabla_\xi H(\nabla w_n) \cdot \nabla \eta_R | \le \delta \eta_R^q H(\nabla w_n)^p + C(\delta) w_n^p |\nabla \eta_R|^p.
\end{equation}
Similarly,
\begin{equation} \label{siminqqwn}
	q w_n \eta_R^{q-1 } a_{\epsilon_n}(x+y_n)   H(\nabla w_n)^{q-1} | \nabla_\xi H(\nabla w_n)  \cdot \nabla \eta_R | \le a_{\epsilon_n }(x+y_n) ( \delta   \eta_R^q H(\nabla w_n)^q + C(\delta)  w_n^q |\nabla \eta_R|^q).
\end{equation}
Choosing $\delta >0$ sufficiently small and combining \eqref{inqtestfunccon1}--\eqref{siminqqwn}, we obtain
\begin{equation}\label{R,R+1inqint}
\begin{aligned}
	& \int_{  \{ H^0(x) > R+1 \} }   \Big[ H(\nabla w_n)^p + a_{\epsilon_n}(x+y_n) H(\nabla w_n)^q + w_n^p + a_{\epsilon_n}(x+y_n) w_n^q \Big] \, dx \\
	& \le C \int_{    \{  R < H^0(x)< R+1 \}  } ( w_n^p + a_{\epsilon_n } (x+y_n) w_n^q ) \, dx,
\end{aligned}
\end{equation}
where $C >0$ is independent of $n$ and $R.$

Now define 
\[ E_n(R) = \int_{\{ H^0(x)> R \}} \Big[   H(\nabla w_n)^p + a_{\epsilon_n}(x+y_n) H(\nabla w_n)^q + w_n^p + a_{\epsilon_n}(x+y_n) w_n^q  \Big]   \, dx.  \]
From \eqref{R,R+1inqint}, it follows that
\[ E_n(R+1) \le C \big( E_n(R) - E_n(R+1)  \big).  \]
Therefore, 
\begin{equation}
	 E_n(R+1) \le \vartheta  E_n(R), \quad \vartheta= \frac{C}{1+C}\in (0, 1).  
\end{equation}
Iterating this inequality, we obtain
\[  E_n(R_0 +k) \le \vartheta^k E_n(R_0)  \quad \text{for every integer  }  k \ge 0. \]
Furthermore, the uniform energy estimates established in Lemma \ref{Lemepsnyncony0con1} imply that
\[ \sup_{n} E_n(R_0) < \infty. \]
Thus, taking $\gamma = - \log \vartheta >0,$ we deduce that there exist $C_1 >0,$ independent of $n,$ such that 
\begin{equation}
	E_n(R) \le C_1 \exp(-\gamma R) \quad \text{for all } R \ge R_0.
\end{equation}
It remains to derive the corresponding pointwise decay estimate. 
Let $z \in \mathbb{R}^N$ be such that $B_1(z) \subset \Omega_{R_0}.$ We first establish a local $L^\infty$ estimate of the form 
\begin{equation}\label{esssup1/2wn}
	\lVert  w_n \rVert_{L^{\infty} \big( B_{\frac{1}{2}} (z) \big) } \le C_2 \left(  \int_{B_1(z)} w_n^p \, dx  \right)^{\frac{1}{p}},
\end{equation}
where $C_2 >0$ is independent of $n$ and $z.$ Indeed, for $0< r < \rho \le 1,$ consider a cutoff function $\eta \in C_c^\infty(B_\rho (z))$ such that 
\[ 0 \le \eta \le 1, \quad \eta =1 \, \, \text{in } B_r(z), \quad |\nabla \eta | \le \frac{C}{\rho -r}. \]
For $k \ge 0,$ set $v = (w_n - k)^+.$ Choosing $v \eta^q$ as a test function in \eqref{neginqcon1}, we obtain by Young's inequality
\begin{equation}\label{Brhozintcon}
	\int_{B_{\rho}(z)} \eta^q \Big[    H(\nabla v)^p + a_{\epsilon_n}(x+y_n) H(\nabla v)^q   \Big] \, dx \le C \int_{B_\rho (z)} \Big[ v^p \eta^{q-p} |\nabla \eta|^p + a_{\epsilon_n}(x+y_n) v^q |\nabla \eta|^q   \Big]\, dx.
\end{equation}
By Lemma \ref{LemMositewninf}, there exists $M >0,$ independent of $n,$ such that 
\[ 0 \le w_n(x) \le M \quad \text{for almost every  }   x \in \mathbb{R}^N. \]
Since $q >p,$ assumption $(A_0)$ implies
\[ a_{\epsilon_n}(x+y_n) v^q \le {\lVert a \rVert}_{L^\infty(\mathbb{R}^N )}  M^{q-p} v^p.  \]
Consequently, \eqref{Brhozintcon} yields
\begin{equation}
	\int_{B_{\rho}(z)} \eta^q H(\nabla v)^p \, dx \le \frac{C}{( \rho -r)^q} \int_{B_\rho (z)} v^p \, dx.
\end{equation}
Applying the Sobolev inequality to $v \eta^{\frac{q}{p}}$, we obtain
\begin{equation}\label{Sobinqtovetaqp}
\left(	 \int_{B_{r}(z)} v^{p^*} \, dx \right)^{\frac{p}{p^*}} \le \frac{C}{( \rho -r)^q} \int_{B_\rho (z)} v^p \, dx.
\end{equation}
Now for $K >0$ and $j \ge 0,$ choose 
\[ r_j= \frac{1}{2} + 2^{-j-1}, \qquad k_j= K(1-2^{-j-1}),   \]
and set 
\[ Y_j = \int_{B_{r_j}(z)}  (w_n - k_j)_+^p \, dx.   \]
Applying \eqref{Sobinqtovetaqp}, and using H\"{o}lder's inequality together with 
\[ \big| \big\{ w_n   > k_{j+1}  \big\} \cap B_{r_j}(z) \big|  \le   \frac{Y_j}{  (k_{j+1} -k_j )^p },  \] 
we obtain
\begin{equation}\label{inqYj+1} 
	Y_{j+1} \le Cb^j K^{- \frac{p^2}{N} }Y_j^{ 1+ \frac{p}{N}},
\end{equation}
for some constants $C >0$ and $b>1,$ independent of $n, z,$ and $j.$

Choosing 
\[ K = C_2 \left(   \int_{B_1(z)}  w_n^p \, dx  \right)^{\frac{1}{p}},   \]
with $C_2 >0$ sufficiently large, the standard nonlinear iteration lemma applied to \eqref{inqYj+1} gives 
$Y_j \to 0,$ which proves \eqref{esssup1/2wn}. 
We now combine this estimate with the exponential decay of the exterior energy.
Since $H^0$ is a norm on $\mathbb{R}^N,$ there exists $C_H>0$ such that 
\[   H^0(\xi) \le C_H |\xi|  \quad \text{for all } \xi \in \mathbb{R}^N.\]
Thus, for every $y \in B_1(z)$, the triangle inequality gives 
\[  H^0(y) \ge H^0(z) - H^0(y-z) \ge H^0(z) - C_H, \]
Therefore, whenever $H^0(z)$ is sufficiently large,
\[ B_1(z) \subset \Omega_{R_0}, \] 
and 
\[  \int_{B_1(z)} w_n^p \, dx \le E_n \big( H^0(z) -C_H -1   \big) \le  C_1 \exp\big(  -\gamma( H^0(z) -C_H -1 )  \big).   \]
Combining this with \eqref{esssup1/2wn}, we deduce that
\[  	\lVert  w_n \rVert_{L^{\infty} \big( B_{\frac{1}{2}} (z) \big) }	 \le C_2 \left(  \int_{B_1(z)} w_n^p \, dx  \right)^{\frac{1}{p}} 
\le   C_3 \exp\left(    - \frac{\gamma}{p}  H^0(z) \right), \]
where $C_3>0$ is independent of $n$ and $z.$ It follows that
\[ w_n(x) \le C_3 \exp\left(    - \frac{\gamma}{p}  H^0(z) \right),   \]
for almost every sufficiently large $x.$ Finally, using Lemma \ref{LemMositewninf} and choosing $C_3>0$ sufficiently large, we conclude that there exist constants $c, C>0,$ independent of $n,$ such that 
\[  w_n(x) \le C \exp(-cH^0(x) ) \quad \text{for almost every } x \in \mathbb{R}^N.   \]
This completes the proof.
\end{proof}



We are now in a position to complete the proof of Theorem \ref{MainTheorem1con1}.

\vspace{0.2cm}
\noindent
\textbf{Proof of Theorem \ref{MainTheorem1con1}.} 
We first show that the solutions of the modified problem \eqref{modiprbcon1} are also solutions of the original problem \eqref{Finsdblcon1} for sufficiently small $\epsilon >0.$
By Lemma \ref{uepssolmodprbcon1}, there exists $\epsilon_0>0$ such that, for every $\epsilon\in(0,\epsilon_0)$, the modified problem \eqref{modiprbcon1} admits a nontrivial nonnegative mountain-pass solution $u_\epsilon$.

To show that $u_\epsilon$ solves the original problem \eqref{Finsdblcon1}, it is sufficient to prove that
\begin{equation}\label{LinftyLmdad0}
	\lVert u_\epsilon (x) \rVert_{L^\infty ( \Lambda_\epsilon^c)} < d_0 \quad \text{for all sufficiently small } \epsilon >0.
\end{equation}
Suppose, by contradiction, that \eqref{LinftyLmdad0} does not hold. Then there exists a sequence $\{\epsilon_n\}$, with $\epsilon_n\to0$, we can find $u_n := u_{\epsilon_n}$ such that
\begin{equation}\label{d0contraThm1.1}
		\lVert u_n (x) \rVert_{L^\infty ( \Lambda_\epsilon^c)} \ge d_0.
\end{equation}
By Lemmas  \ref{Lemintroyepscon1} and \ref{Lemepsnyncony0con1}, there exists a sequence $\{y_n\} \subset \mathbb{R}^N$ such that, up to a subsequence, $w_n = u_n(x+y_n) \to w$ strongly in $Y_{a_0, V_0},$ and $\epsilon_n y_n \to y_0 \in \mathcal{O} \subset \Lambda.$

Since $y_0 \in \mathcal{O} \subset \Lambda,$ we can choose $r >0$ such that $\mathcal{W}_r(y_0) \subset \mathcal{W}_{2r} (y_0) \subset \Lambda.$ Then $\mathcal{W}_{\frac{2r}{\epsilon_n}}\left(\frac{y_0}{\epsilon_n}\right) \subset \Lambda_{\epsilon_n}.$ Moreover,  by the triangle inequality for $H^0$, for any $x \in \mathcal{W}_{\frac{r}{\epsilon_n}}(y_n),$ we have
\begin{equation}
	H^0(x - \frac{y_0}{\epsilon_n}) \le H^0(x-y_n) + H^0(y_n - \frac{y_0}{\epsilon_n}) \le \frac{1}{\epsilon_n} (r+ o_n(1)) < \frac{2r}{\epsilon_n}
\end{equation}
for all sufficiently large $n$. Hence,
\[
\mathcal{W}_{\frac{r}{\epsilon_n}}(y_n)
\subset
\mathcal{W}_{\frac{2r}{\epsilon_n}}
\left(\frac{y_0}{\epsilon_n}\right)
\subset \Lambda_{\epsilon_n}.
\]
 Consequently, 
\begin{equation}\label{LamccontWc}
	\Lambda_{\epsilon_n}^c \subset \mathcal{W}_{\frac{r}{\epsilon_n}}^c (y_n) \quad  \text{for all sufficiently large } n.
\end{equation}
On the other hand, by Lemma \ref{LemMositewninf}, we have 
\[ w_n(x) \to 0 \quad \text{as } H^0(x) \to \infty \, \, \text{uniformly in } n \in \mathbb{N}.  \]
Thus, there exists $R>0$, independent of $n$, such that
\[ w_n(x)< d_0 \quad \text{for all } x \in \mathcal{W}_R^c(0) \, \, \text{and } n \in \mathbb{N}. \]
It follows that
\[ u_n(x)= w_n(x-y_n) < d_0 \quad \text{for all } x \in \mathcal{W}_R^c(y_n) \, \, \text{and } n \in \mathbb{N}.  \]
Since $\epsilon_n\to 0$, by \eqref{LamccontWc},
there exists $n_0\in\mathbb{N}$ such that, for every
$n\ge n_0$,
\[ \Lambda_{\epsilon_n}^c \subset  \mathcal{W}_{\frac{r}{\epsilon_n}}^c (y_n)   \subset \mathcal{W}_{R}^c (y_n).   \]
Therefore,
\[  u_n(x) < d_0 \quad \text{for all } x \in \Lambda_{\epsilon_n}^c \, \, \text{and } n \ge n_0, \]
which contradicts \eqref{d0contraThm1.1}. Consequently, by the definition of the penalized
nonlinearity $g$, we conclude that $u_\epsilon$
is a nontrivial nonnegative solution of the original
problem \eqref{Finsdblcon1} for every
$\epsilon\in(0,\epsilon_0)$.
Furthermore, by repeating the regularity argument
used in Lemma \ref{Lemautoprbgrndsol}, we deduce that $u_\epsilon \in L^\infty (\mathbb{R}^N) \cap C_{\text{loc}}^{1, \alpha} (\mathbb{R}^N)$ for some $\alpha \in (0,1).$ Finally, applying the Harnack inequality \cite{Tru67}, we infer that $u_\epsilon(x) >0$ in $\mathbb{R}^N.$

Next, we locate the maximum points and establish concentration. Let $\epsilon_n\to0$ be arbitrary and let
$\{ w_n\}$ and $\{ y_n\}$ be given by Lemmas \ref{Lemintroyepscon1} and \ref{Lemepsnyncony0con1}. By Lemma \ref{Lemintroyepscon1}, for some
$R_1,\sigma>0$,
\[
\int_{B_{R_1}(0)}|w_n|^p\,dx\ge\sigma,
\]
and therefore
\[
\lVert w_n\rVert_{L^\infty(\mathbb R^N)}
\ge
\left(\frac{\sigma}{|B_{R_1}(0)|}\right)^{1/p}
=:\nu_0>0.
\]
By Lemma \ref{LemMositewninf}, there exists $R_2>0$ such that
\[
\|w_n\|_{L^\infty(\mathcal{W}_{R_2}^c(0))}<\frac{\nu_0}{2}.
\]
for all sufficiently large $n$. Let $p_n$ be a global maximum
point of $w_n(x)$, then $\{p_n\}$ is bounded. Setting
$ z_n=y_n+p_n,$
we see that $z_n$ is a global maximum point of $u_n(x)$. Hence,
\[
\epsilon_n z_n
=\epsilon_n y_n+\epsilon_n p_n
\to y_0\in\mathcal O
\quad \text{and} \quad 
\operatorname{dist}(\epsilon_n z_n,\mathcal O)\to0.
\]

Passing to a further subsequence,  we may assume that
$p_n\to p_0$. Since Lemma \ref{Lemepsnyncony0con1}  gives
$ w_n\to w$ strongly in $Y_{a_0,V_0},$ the continuity of translations yields
\[
u_n(\,\cdot+z_n)
=w_n(\,\cdot+p_n)
\to w(\,\cdot+p_0)
\quad\text{strongly in }Y_{a_0,V_0}.
\]
Since the autonomous problem \eqref{FinsAutoprcon1} is translation invariant, $u(x):=w(x+p_0)$
is a nontrivial nonnegative solution of that problem. Finally, by Lemma \ref{LemcCexpdecay} there exist constants $c,C>0$ such that 
$w_n(x) \le C \exp( -cH^0(x)).$
Hence $u_n(x)=w_n(x-y_n)\le C \exp( -cH^0(x-y_n)).$ Using $H^0(x-y_n)\ge H^0(x-z_n)-H^0(p_n)$ and the boundedness of $p_n$, we obtain 
\[
u_n(x)\le \tilde{C} \exp( -cH^0(x-z_n)) \quad \text{for all } n,
\]
where $\tilde{C}>0$ is independent of $n$. Define
\[
\widehat u_\epsilon(x)
:=
u_\epsilon\left(\frac{x}{\epsilon}\right),
\qquad
x_\epsilon:=\epsilon z_\epsilon.
\]
Then $x_\epsilon$ is a global maximum point of $\widehat u_\epsilon$, and
$ \lim_{\epsilon\to0}
\operatorname{dist}(x_\epsilon,\mathcal O)=0.$
Moreover, up to a subsequence
\[
\widehat u_{\epsilon_n}
(\epsilon_n x+x_{\epsilon_n})
=
u_n(x+z_n)
\to u(x)
\quad\text{strongly in }Y_{a_0,V_0}.
\]
 Using the positive homogeneity
of $H^0$, we also obtain
\begin{align}
	\widehat u_\epsilon(x)
	=
	u_\epsilon\left(\frac{x}{\epsilon}\right) 
	\le
	C\exp\left(
	-cH^0\left(\frac{x}{\epsilon}-z_\epsilon\right)
	\right) 
	=
	C\exp\left(
	-\frac{c}{\epsilon}H^0(x-x_\epsilon)
	\right).
\end{align}
Thus, all the concentration
and decay assertions of Theorem \ref{MainTheorem1con1} follow. This completes the proof.


\section{ Multiplicity of positive solutions}


In this section, we investigate the multiplicity of positive solutions via  Lusternik--Schnirelmann category theory. Since $f$ is merely continuous, the Nehari set need not be a $C^1$ manifold. We therefore adapt the Nehari reduction method of Szulkin and Weth \cite{SzuWet10} to the positive part of the unit sphere.


Let $\mathcal N_\epsilon$ denote the Nehari manifold associated with $I_\epsilon$, defined by
\[\mathcal{N}_\epsilon  = \Big\{ u \in E_{a_\epsilon} \setminus \{0\} : \langle I_\epsilon^\prime(u), u \rangle =0  \Big\}. \]
We introduce the sets
\[
E_{a_\epsilon}^+
=
\Big\{
u\in E_{a_\epsilon}:u^+\not\equiv0
\Big\}
\quad\text{and}\quad
\mathbb S_\epsilon^+
=
\mathbb S_\epsilon\cap E_{a_\epsilon}^+,
\]
where $\mathbb S_\epsilon$ denotes the unit
sphere in $E_{a_\epsilon}$.
Since $\|\cdot\|_\epsilon$ is continuously
differentiable away from the origin,
$\mathbb S_\epsilon^+$ is a $C^1$
manifold of codimension one.
Moreover, for every $u\in\mathbb S_\epsilon^+$,
we have
\[
E_{a_\epsilon}
=
T_u\mathbb S_\epsilon^+\oplus\mathbb Ru,
\]
where $T_u\mathbb S_\epsilon^+$ denotes
the tangent space to $\mathbb S_\epsilon^+$
at $u$.
\begin{remark}
Unlike the local double-phase problem studied in \cite{ZhaZuoRad24}, where the positive cone is defined by requiring positivity on a set of positive measure within the penalization region, we define the positive cone by requiring the positive part to be nontrivial in the whole space. This distinction is motivated by the nonlocal Choquard interaction, which may remain nontrivial and dominate the double-phase energy along positive rays even for functions supported outside the penalization region. Thus, our choice is essential for parametrizing the entire Nehari set.
\end{remark}

We begin with the following lemma, which establishes the fundamental properties of the Nehari reduction.

\begin{lemma}\label{Lem:Nehari}
	Assume that $(A_0)$, $(V_1)$--$(V_3)$ and
	$(f_1)$--$(f_5)$ hold. Then the following assertions hold.
	\begin{enumerate}
		\item[$(i)$] For every $u\in E_{a_\epsilon}^{+}$, let
		$h_u:[0,+\infty)\to\mathbb R$ be defined by $h_u(t)=I_\epsilon(tu).$
		Then there exists a unique $t_u>0$ such that $h_u'(t)>0$ for $t\in(0,t_u),$
		and $h_u'(t)<0$ for $t\in(t_u,+\infty);$
		
		\item[$(ii)$] there exists $\delta_0>0$ such that $t_u\geq\delta_0$ for every  $u\in \mathbb{S}_\epsilon^{+}.$
		Furthermore, if $K\subset \mathbb{S}_\epsilon^{+}$ is compact,
		then there exists $C_K>0$ such that $t_u\leq C_K$ for every $u\in K;$
		
		\item[$(iii)$]
		define the mapping $\widetilde m_\epsilon: E_{a_\epsilon}^{+}\to \mathcal N_\epsilon$
		by $\widetilde m_\epsilon(u)=t_u u.$ Then $\widetilde m_\epsilon$ is continuous, and $m_\epsilon
		=\widetilde m_\epsilon\big|_{\mathbb S_\epsilon^{+}}$
		is a homeomorphism between $\mathbb S_\epsilon^{+}$ and $\mathcal N_\epsilon$. Moreover,
		$m_\epsilon^{-1}(u)
		=\frac{u}{\|u\|_\epsilon};$
		
		\item[$(iv)$]
		if $\{u_n\}\subset \mathbb S_\epsilon^{+}$ satisfies $\operatorname{dist}
		(u_n,\partial \mathbb S_\epsilon^{+})\to 0,$
		then $\|m_\epsilon(u_n)\|_\epsilon\to +\infty$
		and $I_\epsilon(m_\epsilon(u_n))
		\to +\infty.$
		
	\end{enumerate}
\end{lemma}

\begin{proof}
	\noindent\textit{$(i)$}
	Fix $u\in E_{a_\epsilon}^{+}$ and consider
	$h_u(t)=I_\epsilon(tu)$ for $t\ge0$. By the mountain-pass geometry established in
	Lemma \ref{LemMPcon1}, we have $h_u(0)=0,$ $h_u(t)>0$ for all sufficiently small $t>0,$
	and $h_u(t)\to -\infty $ as $t\to+\infty.$
	Consequently, there exists $t_u>0$ such that $h_u(t_u)=\max_{t\ge0}h_u(t).$
	In particular,	$h_u'(t_u)=0,$
	which implies that
	$t_u u\in\mathcal N_\epsilon.$
	
	We claim that $t_u$ is unique. Suppose, by contradiction, that there exist
	$t_1,t_2>0$ with $t_1<t_2$ such that $t_1u,t_2u\in\mathcal N_\epsilon.$ Then it follows that
	\begin{equation}\label{t1inq}
		 t_1^{p-q}\|u\|_{p,\epsilon}^{p}
		+\|u\|_{q,a_\epsilon}^{q}
		=
		\int_{\mathbb R^N}
		\left(
		\int_{\mathbb R^N}
		\frac{G_\epsilon(y,t_1u)}
		{t_1^{\frac{q}{2}}H^0(x-y)^\mu}\,dy
		\right)
		\frac{g_\epsilon(x,t_1u)}
		{t_1^{\frac{q}{2}-1}}u\,dx
	\end{equation}
 and
	\begin{equation} \label{t2inq}
 t_2^{p-q}\|u\|_{p,\epsilon}^{p}
		+\|u\|_{q,a_\epsilon}^{q}
		=
		\int_{\mathbb R^N}
		\left(
		\int_{\mathbb R^N}
		\frac{G_\epsilon(y,t_2 u )}
		{t_2^{\frac{q}{2}}H^0(x-y)^\mu}\,dy
		\right)
		\frac{g_\epsilon(x,t_2 u )}
		{t_2^{\frac{q}{2}-1}}u \,dx.
	\end{equation}
	By $(f_5)$, the definition of $g_\epsilon$, and $q<2p$, the functions
	$s\mapsto \frac{g_\epsilon(x,s)}{s^{\frac{q}{2}-1}}$ and $s\mapsto \frac{G_\epsilon(x,s)}{s^{\frac{q}{2}}}$
	are strictly increasing on $(0,+\infty)$ for every $x\in\mathbb R^N$. Therefore, subtracting \eqref{t2inq}
	from \eqref{t1inq}, we obtain
	\begin{align*}
		0 < ( t_1^{p-q} - t_2^{p-q}) \|u\|_{p,\epsilon}^{p} & = \int_{\mathbb R^N} \left[  	\left(
		\int_{\mathbb R^N}
		\frac{G_\epsilon(y,t_1u)}
		{t_1^{\frac{q}{2}}H^0(x-y)^\mu}\,dy
		\right)
		\frac{g_\epsilon(x,t_1u)}
		{t_1^{\frac{q}{2}-1}}  \right. \\
		& \left. \qquad \qquad -     \left(
		\int_{\mathbb R^N}
		\frac{G_\epsilon(y,t_2 u )}
		{t_2^{\frac{q}{2}}H^0(x-y)^\mu}\,dy
		\right)
		\frac{g_\epsilon(x,t_2 u )}
		{t_2^{\frac{q}{2}-1}}     \right]u \, dx <0,
	\end{align*}
	which is a contradiction. Thus $t_u$ is unique.
	
	
\noindent\textit{$(ii)$}
Similarly to the proof of \eqref{inquepsnormsign0},
we can see that there exists $\sigma_0>0$
such that $\|u\|_\epsilon\geq\sigma_0$ for every $u\in\mathcal N_\epsilon.$
Thus, for every $u\in\mathbb S_\epsilon^+$,
by assertion $(i)$, there exists $t_u>0$
such that $t_uu\in\mathcal N_\epsilon$.
Consequently, $t_u=\|t_uu\|_\epsilon\geq\sigma_0.$ It remains to establish the upper bound
on compact subsets of $\mathbb S_\epsilon^+$.
Let $K\subset\mathbb S_\epsilon^+$ be compact.
Arguing by contradiction, suppose that
there exists a sequence $\{u_n\}\subset K$
such that $t_n:=t_{u_n} \to +\infty.$
Since $K$ is compact, passing to a subsequence
if necessary, we may assume that $u_n  \to u$ strongly in $E_{a_\epsilon}$ for some $u\in K$. Arguing as in the proof of Lemma \ref{LemMPcon1},
we conclude that $I_\epsilon(t_nu_n)\to -\infty.$
On the other hand, for every
$u\in\mathcal N_\epsilon$, 
we have
\[
\begin{aligned}
	I_\epsilon(u)
	& =I_\epsilon(u)
	-\frac{1}{2p}
	\langle I_\epsilon'(u),u\rangle\\
	&=
	\left(\frac{1}{p}-\frac{ 1}{2p}\right)
	\|u\|_{p,\epsilon}^p
	+
	\left(\frac{1}{ q}-\frac{ 1}{2p}\right)
	\|u\|_{q,a_\epsilon}^q\\
	& \qquad +
	\int_{\mathbb R^N}
	\left(
	\int_{\mathbb R^N}
	\frac{G_\epsilon(y,u)}
	{H^0(x-y)^\mu}\,dy
	\right)
	\left(
	\frac{1}{2p}g_\epsilon(x,u)u
	-\frac{1}{2}G_\epsilon(x,u)
	\right)\,dx \ge 0,
\end{aligned}
\]
where the last inequality follows from
$q<2p$ and $(g_3)$. In particular, since
$t_nu_n\in\mathcal N_\epsilon$, we deduce that
$I_\epsilon(t_nu_n)\ge0$ for every $n,$
which contradicts
$I_\epsilon(t_nu_n)\to-\infty$.
Therefore, there exists $C_K>0$ such that $t_u\leq C_K$ for every $u\in K.$


\noindent\textit{$(iii)$}
	By $(i)$, the mappings $\widetilde m_\epsilon$ and $m_\epsilon$ are well defined.
	Moreover, every $u\in\mathcal N_\epsilon$
	satisfies $u^+ \in E_{a_\epsilon}^+$. Indeed, if $u^+\equiv0$, then $\langle I_\epsilon'(u),u\rangle=0$
	implies $\varrho_\epsilon(u)=0$, contradicting $u\not \equiv 0$.
	Thus, by the uniqueness of $t_u$, $m_\epsilon$ is bijective, with inverse
	$m_\epsilon^{-1}(u) =\frac{u}{\|u\|_\epsilon}, \, u\in\mathcal N_\epsilon.$
	
	It remains to prove the continuity of $\widetilde m_\epsilon$.
	Let $u_n\to u$ strongly  in $E_{a_\epsilon}$, where $u_n,u\in E_{a_\epsilon}^+$.
	Since $\widetilde m_\epsilon(tu)
	=\widetilde m_\epsilon(u)$ for every $t>0$, we may assume that
	$u_n,u\in\mathbb S_\epsilon^+$. By $(ii)$, the sequence $\{ t_n\}$
	is bounded and bounded away from zero. Hence, up to a subsequence,
	$t_{n}\to t_0>0$.
	Since $t_{n}u_n\in\mathcal N_\epsilon$
	and $I_\epsilon'$ is continuous, we obtain
	$\langle I_\epsilon'(t_0u),t_0u\rangle=0.$
	Thus $t_0u\in\mathcal N_\epsilon$, and
	the uniqueness established in $(i)$ implies $t_0=t_u$.
	Consequently, the whole sequence
	$t_{n}\to t_u$, and hence $\widetilde m_\epsilon(u_n)
	=t_{n}u_n
	\to t_uu
	=\widetilde m_\epsilon(u). $
	Therefore, $\widetilde m_\epsilon$
	is continuous. Since $m_\epsilon$
	and its inverse are continuous,
	$m_\epsilon$ is a homeomorphism.


\noindent\textit{$(iv)$}
	Let $\{u_n\}\subset\mathbb S_\epsilon^+$ be such that
	$\operatorname{dist}
	\bigl(u_n,\partial\mathbb S_\epsilon^+\bigr)\to0.$
	Consequently, there exists a sequence
	$\{v_n\}\subset\partial\mathbb S_\epsilon^+$
	such that $\|u_n-v_n\|_\epsilon\to0.$
	Since $v_n^+\equiv0$, the continuous embedding of
	$E_{a_\epsilon}$ into $L^s(\mathbb R^N)$ yields
	\begin{equation}\label{unvn0con1}
		\|u_n^+\|_{L^s(\mathbb R^N)}
		\le	\|u_n-v_n\|_{L^s(\mathbb R^N)}
		\le C_s\|u_n-v_n\|_\epsilon\to0
	\end{equation}
	for every $s\in[p,p^*]$. By $(g_2)$, \eqref{unvn0con1}, and Proposition \ref{FHLS},
	for every fixed $t>0$, we have
	\[
	\begin{aligned}
		\int_{\mathbb R^N}\int_{\mathbb R^N}
		\frac{G_\epsilon(x,tu_n) G_\epsilon(y,tu_n)}{H^0(x-y)^\mu}\,dx\,dy
		& \leq
		C(N,\mu)
		\|G_\epsilon(\cdot,tu_n)\|_{
			L^{\frac{2N}{2N-\mu}}(\mathbb R^N)}^2\\
		&\leq
		C(N, \mu) \bigg( t^p \|u_n^+\|_{
			L^{\frac{2Np}{2N-\mu}}(\mathbb R^N)}^p
		+ t^\tau \|u_n^+\|_{
			L^{\frac{2N\tau}{2N-\mu}}(\mathbb R^N)}^\tau
		\bigg)^2\\
		&=o_n(1).
	\end{aligned}
	\]
Therefore, for every fixed $t>1$, we obtain
\[
\begin{aligned}
	I_\epsilon(tu_n)
	&= \frac{t^p}{p}\|u_n\|_{p,\epsilon}^p
	      + \frac{t^q}{q}\|u_n\|_{q,a_\epsilon}^q
	-\frac{1}{2}
	\int_{\mathbb R^N}\int_{\mathbb R^N} \frac{ G_\epsilon(x,tu_n) G_\epsilon(y,tu_n)}
	{H^0(x-y)^\mu}\,dx\,dy \\
	& \ge
	\frac{t^p}{q}\varrho_\epsilon(u_n)
	-o_n(1)\\
	& \ge
	\frac{2^{1-q}}{q}t^p-o_n(1).
\end{aligned}
\]
Consequently,
\begin{equation}\label{eq:Nehari1iv}
	\liminf_{n\to\infty}I_\epsilon(tu_n)
	\geq C_0t^p
	\quad\text{for every }t>1,
\end{equation}
where $C_0=\frac{2^{1-q}}{q}>0.$ By assertion $(i)$, $t_n:= t_{u_n}$ is the unique
maximizer of the fibering map
$t\mapsto I_\epsilon(tu_n)$. Therefore, using
\eqref{eq:Nehari1iv}, we have
\[
	\liminf_{n\to\infty}
	I_\epsilon(m_\epsilon(u_n))
	\geq
	\liminf_{n\to\infty}I_\epsilon(tu_n)
	\geq C_0t^p.
\]
Since $t>1$ is arbitrary, it follows that
\begin{equation}\label{Nehariiv2eq}
	I_\epsilon(m_\epsilon(u_n))\to+\infty.
\end{equation}

Moreover, since $G_\epsilon(x,s)\geq0$, we have
\[
	I_\epsilon(m_\epsilon(u_n))
	=I_\epsilon(t_n u_n)
	\leq
	\frac{t_n^p}{p}
	\|u_n\|_{p,\epsilon}^p
	+
	\frac{t_n^q}{q}
	\|u_n\|_{q,a_\epsilon}^q
	\leq
	\frac{t_n^p}{p}
	+
	\frac{t_n^q}{q}.
\]

In view of \eqref{Nehariiv2eq}, we necessarily
have $t_n\to+\infty$. Hence,
$
\|m_\epsilon(u_n)\|_\epsilon
=
t_n \|u_n\|_\epsilon
=
t_n \to+\infty.
$
This completes the proof.
\end{proof}


Let us define the functionals $\widetilde{\Psi}_\epsilon: E_{a_\epsilon}^+\to\mathbb R$ and $\Psi_\epsilon: \mathbb S_\epsilon^+\to\mathbb R$
by
\[
\widetilde{\Psi}_\epsilon(u)
=
I_\epsilon(\widetilde m_\epsilon(u))
\quad\text{and}\quad
\Psi_\epsilon
=
\widetilde{\Psi}_\epsilon
\big|_{\mathbb S_\epsilon^+}.
\]

The following result follows from Lemma \ref{Lem:Nehari}
by adapting the arguments of Szulkin and Weth
\cite[Proposition 9 and Corollary 10]{SzuWet10}.
\begin{lemma}\label{LemPsitilPsicon1}
	Suppose that $(A_0)$, $(V_1)$--$(V_3)$ and $(f_1)$--$(f_5)$ hold. Then the
	following assertions hold:
	\begin{itemize}
		\item[$(i)$]
		$\widetilde{\Psi}_\epsilon
		\in C^1(E_{a_\epsilon}^+,\mathbb R)$
		and 
		\[
		\begin{aligned}
			\langle\widetilde{\Psi}_\epsilon'(u),v\rangle
			&=
			\frac{\|\widetilde m_\epsilon(u)\|_\epsilon}
			{\|u\|_\epsilon}
			\langle I_\epsilon'(\widetilde m_\epsilon(u)),v\rangle \quad \text{for every } u\in E_{a_\epsilon}^+ \, \,
			\text{and } v\in E_{a_\epsilon};
		\end{aligned}
		\]
		
		\item[$(ii)$]
		$\Psi_\epsilon
		\in C^1(\mathbb S_\epsilon^+,\mathbb R)$
		and $\langle\Psi_\epsilon'(u),v\rangle
			=\|m_\epsilon(u)\|_\epsilon
			\langle I_\epsilon'(m_\epsilon(u)),v\rangle$
		for every $u\in\mathbb S_\epsilon^+$
		and $v\in T_u\mathbb S_\epsilon^+$;
		
		\item[$(iii)$] if $\{u_n\}$ is a Palais-Smale sequence
		for $\Psi_\epsilon$, then
		$\{m_\epsilon(u_n)\}$ is a Palais-Smale
		sequence for $I_\epsilon$.
		Moreover, if $\{u_n\}\subset\mathcal N_\epsilon$
		is a bounded Palais-Smale sequence for $I_\epsilon$, then
		$\{m_\epsilon^{-1}(u_n)\}$ is a Palais-Smale sequence for $\Psi_\epsilon$;
		
		\item[$(iv)$]
		$u$ is a critical point of $\Psi_\epsilon$
		if and only if $m_\epsilon(u)$ is a
		nontrivial critical point of $I_\epsilon$.
		Moreover, the corresponding critical
		values coincide, and
		\[
		\inf_{u\in\mathbb S_\epsilon^+}
		\Psi_\epsilon(u)
		=
		\inf_{u\in\mathcal N_\epsilon}
		I_\epsilon(u).
		\]
		
	\end{itemize}
\end{lemma}

Clearly, from Lemmas \ref{Lem:Nehari} and
\ref{LemPsitilPsicon1}, $I_\epsilon$ satisfies the following
variational characterization:
\[
	c_\epsilon
	=
	\inf_{u\in\mathcal N_\epsilon}
	I_\epsilon(u) =
	\inf_{u\in E_{a_\epsilon}^+}
	\max_{t\geq0}I_\epsilon(tu) =
	\inf_{u\in\mathbb S_\epsilon^+}
	\max_{t\geq0}I_\epsilon(tu).
\]


\begin{lemma} \label{Lem:PsicompactPS}
	The functional $\Psi_\epsilon$ satisfies the Palais-Smale compactness condition at any
	level $c\in\mathbb R$.
\end{lemma}

\begin{proof}
Suppose that $\{u_n\}\subset\mathbb S_\epsilon^+$ is a Palais-Smale sequence for $\Psi_\epsilon$ at the level $c$. Then
	\[
	\Psi_\epsilon(u_n)\to c
	\quad\text{and}\quad
	\|\Psi_\epsilon'(u_n)\|_*\to0,
	\]
	where $\|\cdot\|_*$ denotes the norm in the
	dual space $(T_{u_n}\mathbb S_\epsilon^+)^*$. By Lemma \ref{LemPsitilPsicon1}--$(iii)$, it follows that
	$\{m_\epsilon(u_n)\}$ is a Palais-Smale
	sequence for $I_\epsilon$ at the level $c$. Thus, by Lemma \ref{LemPScomcon1}, there exists $u\in\mathbb S_\epsilon^+$ such that, up to
	a subsequence, $m_\epsilon(u_n)\to m_\epsilon(u)$ strongly in $E_{a_\epsilon}$.
	Moreover, by Lemma \ref{Lem:Nehari}--$(iii)$, we conclude
	that $u_n\to u$ strongly in $E_{a_\epsilon}.$
\end{proof}

As above, we introduce the sets
\[
Y_{a_0,V_0}^+
=
\Big\{
u\in Y_{a_0,V_0}:u^+\not\equiv0
\Big\}
\quad 
\text{and}
\quad
\mathbb S_{a_0,V_0}^+
=
\mathbb S_{a_0,V_0}\cap Y_{a_0,V_0}^+,
\]
where $\mathbb S_{a_0,V_0}$ denotes the
unit sphere in $Y_{a_0,V_0}$.

The arguments employed in the proofs of Lemmas \ref{Lem:Nehari} and
\ref{LemPsitilPsicon1} can be suitably adapted
to the autonomous problem \eqref{FinsAutoprcon1},
yielding the following result.

\begin{lemma}\label{LemautoYa0V0}
	Under the assumptions $a_0\geq0$, $V_0>0$ and $(f_1)$--$(f_5)$, the following assertions hold:
	\begin{itemize}
		
		\item[$(i)$]
		For every $u\in Y_{a_0,V_0}^+$, consider the
		fibering map $h_u:[0,\infty)\to\mathbb R$
		defined by $h_u(t)=J_{a_0,V_0}(tu)$.
		Then there exists a unique $t_u>0$ such that
		$h_u'(t)>0$ for $t\in(0,t_u)$ and
		$h_u'(t)<0$ for $t\in(t_u,+\infty)$;
		
		\item[$(ii)$]
		there exists $\delta_0>0$ such that $t_u\geq\delta_0$ for every
		$u\in\mathbb S_{a_0,V_0}^+$.
		Furthermore, if
		$K\subset\mathbb S_{a_0,V_0}^+$ is compact, then there exists $C_K>0$
		such that $t_u\le C_K$ for every $u\in K;$
		
		\item[$(iii)$]
		define the map
		$\widetilde m_{a_0,V_0}:
		Y_{a_0,V_0}^+\to\mathcal N_{a_0,V_0}$
		by $\widetilde m_{a_0,V_0}(u)=t_u u.$
		Then $\widetilde m_{a_0,V_0}$ is continuous
		and $m_{a_0,V_0}
		=
		\widetilde m_{a_0,V_0}
		\big|_{\mathbb S_{a_0,V_0}^+}$
		is a homeomorphism between
		$\mathbb S_{a_0,V_0}^+$ and
		$\mathcal N_{a_0,V_0}$. Moreover, $m_{a_0,V_0}^{-1}(u)
		=	\frac{u}{\|u\|_{a_0,V_0}};$
		
		\item[$(iv)$]
		let $\{u_n\}\subset\mathbb S_{a_0,V_0}^+$
		be a sequence such that $\operatorname{dist}
		\bigl(
		u_n,\partial\mathbb S_{a_0,V_0}^+
		\bigr)\to0.$ Then
	   $\|m_{a_0,V_0}(u_n)\|_{a_0,V_0}\to\infty$
		and $J_{a_0,V_0}(m_{a_0,V_0}(u_n))
		\to\infty.$
		
	\end{itemize}
\end{lemma}

Now, we define the functionals
\[
\widetilde\Psi_{a_0,V_0}:
Y_{a_0,V_0}^+\to\mathbb R
\quad\text{and}\quad
\Psi_{a_0,V_0}:
\mathbb S_{a_0,V_0}^+\to\mathbb R
\]
by
\[
\widetilde\Psi_{a_0,V_0}(u)
=
J_{a_0,V_0}
\bigl(\widetilde m_{a_0,V_0}(u)\bigr) \quad 
\text{and} \quad 
\Psi_{a_0,V_0}
=
\widetilde\Psi_{a_0,V_0}
\big|_{\mathbb S_{a_0,V_0}^+}.
\]


\begin{lemma}\label{LemautoPsiYa0V0}
	Under the assumptions $a_0\geq0$, $V_0>0$ and $(f_1)$--$(f_5)$, the following assertions hold:
	\begin{itemize}
		\item[$(i)$]
		$\widetilde{\Psi}_{a_0, V_0}
		\in C^1(Y_{a_0, V_0}^+,\mathbb R)$
		and 
		\[
		\begin{aligned}
			\langle\widetilde{\Psi}_{a_0, V_0}'(u),v\rangle
			&=
			\frac{\|\widetilde m_{a_0, V_0}(u)\|_{a_0, V_0}}
			{\|u\|_{a_0, V_0}}
			\langle J_{a_0, V_0}'(\widetilde m_{a_0, V_0}(u)),v\rangle \quad \text{for every } u\in Y_{a_0, V_0}^+ \, \,
			\text{and } v\in Y_{a_0, V_0};
		\end{aligned}
		\]
		
		\item[$(ii)$]
		$\Psi_{a_0, V_0}
		\in C^1(\mathbb S_{a_0, V_0}^+,\mathbb R)$
		and $\langle\Psi_{a_0, V_0}'(u),v\rangle
		=\|m_{a_0, V_0}(u)\|_{a_0, V_0}
		\langle J_{a_0, V_0}'(m_{a_0, V_0}(u)),v\rangle$
		for every $u\in\mathbb S_{a_0, V_0}^+$
		and $v\in T_u\mathbb S_{a_0, V_0}^+$;
		
		\item[$(iii)$] if $\{u_n\}$ is a Palais-Smale sequence
		for $\Psi_{a_0, V_0}$, then
		$\{m_{a_0, V_0}(u_n)\}$ is a Palais-Smale
		sequence for $J_{a_0, V_0}$.
		Moreover, if $\{u_n\}\subset\mathcal N_{a_0,V_0}$
		is a bounded Palais-Smale sequence for $J_{a_0, V_0}$, then
		$\{m_{a_0, V_0}^{-1}(u_n)\}$ is a Palais-Smale sequence for $\Psi_{a_0, V_0}$;
		
		\item[$(iv)$]
		$u\in\mathbb S_{a_0, V_0}^+$ is a critical point of $\Psi_{a_0, V_0}$
		if and only if $m_{a_0, V_0}(u)$ is a
		nontrivial critical point of $J_{a_0, V_0}$.
		Moreover, the corresponding critical
		values coincide, and
		\[
		\inf_{u\in\mathbb S_{a_0, V_0}^+}
		\Psi_{a_0, V_0}(u)
		=
		\inf_{u\in\mathcal N_{a_0, V_0}}
		J_{a_0, V_0}(u).
		\]
	\end{itemize}
\end{lemma}


  Furthermore, the ground-state energy level admits the following variational characterization:
    	\[
    		c_{a_0,V_0}
    		=\inf_{u\in\mathcal N_{a_0,V_0}}
    		J_{a_0,V_0}(u)
    		=\inf_{u\in Y_{a_0,V_0}^+}
    		\max_{t\geq0}J_{a_0,V_0}(tu)
    		=\inf_{u\in\mathbb S_{a_0,V_0}^+}
    		\max_{t\geq0}J_{a_0,V_0}(tu).
    	\]
 
     \begin{lemma}\label{Lem:compactunsunYa0V0}
     		Let $\{u_n\}\subset\mathcal{N}_{a_0,V_0}$ be such that
     		$J_{a_0,V_0}(u_n)\to c_{a_0,V_0}$ and
     		$u_n\rightharpoonup u$ in $Y_{a_0,V_0}$.
     		If $u\not\equiv 0$, then, up to a subsequence,
     		$u_n\to u$ strongly in $Y_{a_0,V_0}$.
     
    \end{lemma}
    
    \begin{proof}
    	Since $\{u_n\}\subset\mathcal N_{a_0,V_0}$
    	and $J_{a_0,V_0}(u_n)\to c_{a_0,V_0}$,
    	by applying Lemma \ref{LemautoPsiYa0V0}--$(iv)$, we deduce that
    	\[
    	v_n=m_{a_0,V_0}^{-1}(u_n)
    	=\frac{u_n}{\|u_n\|_{a_0,V_0}}
    	\in\mathbb S_{a_0,V_0}^+
    	\quad  \text{and} \quad  \Psi_{a_0,V_0}(v_n)
    	=J_{a_0,V_0}(u_n)\to c_{a_0,V_0}.
    	\]
    	
    	Hence, by Ekeland's variational principle,
    	we can find a Palais-Smale sequence
    	$\{\widetilde v_n\}\subset\mathbb S_{a_0,V_0}^+$
    	for $\Psi_{a_0,V_0}$ at the level
    	$c_{a_0,V_0}$ such that
    $\|\widetilde v_n-v_n\|_{a_0,V_0} \to 0$ as $n\to\infty.$ Let
    	$\widetilde u_n=m_{a_0,V_0}(\widetilde v_n)$. Then we have
    	$ \|\widetilde u_n-u_n\|_{a_0,V_0} \to 0$ as $n\to\infty.$
    	It follows from Lemma \ref{LemautoPsiYa0V0}--$(iii)$ that
    	$\{\widetilde u_n\}\subset\mathcal N_{a_0,V_0}$
    	is a Palais-Smale sequence for
    	$J_{a_0,V_0}$ at the level $c_{a_0,V_0}$.
    	Moreover, it is clear that
    	$\{\widetilde u_n\}$ is bounded.

    	According to the proof of Lemma \ref{Lemautoprbgrndsol},
    	there exists $\widetilde u\in Y_{a_0,V_0}^+$
    	such that, up to a subsequence,
    	$\widetilde u_n\rightharpoonup\widetilde u$,
    	$J_{a_0,V_0}(\widetilde u)=c_{a_0,V_0}$ and $J_{a_0,V_0}'(\widetilde u)=0.$ Applying the Brezis-Lieb lemma  and
    	a standard argument, we obtain
    	\[
    	J_{a_0,V_0}(\widetilde u_n-\widetilde u)
    	\to0
    	\qquad \text{and} \qquad 
    	J_{a_0,V_0}'(\widetilde u_n-\widetilde u)
    	\to0
    	\quad\text{as }n\to\infty.
    	\]
    	
    	These facts, together with $(f_4)$,
    	yield
    	\[
    	\begin{aligned}
    		o_n(1)
    		={}&J_{a_0,V_0}(\widetilde u_n-\widetilde u)
    		-\frac{1}{\theta}
    		\big\langle
    		J_{a_0,V_0}'(\widetilde u_n-\widetilde u),
    		\widetilde u_n-\widetilde u
    		\big\rangle\\
    		={}&
    		\left(\frac1p-\frac1\theta\right)
    		\|\widetilde u_n-\widetilde u\|_{p,V_0}^p
    		+ a_0	\left(\frac1q-\frac1\theta\right)
    		\|\widetilde u_n-\widetilde u\|_{q,V_0}^q \\
    		 & \quad \quad +	\int_{\mathbb R^N}
    		\left(
    		\int_{\mathbb R^N}
    		\frac{F(\widetilde u_n-\widetilde u)}
    		{H^0(x-y)^\mu}\,dy
    		\right)
    		 \times
    		\left[
    		\frac1\theta
    		f(\widetilde u_n-\widetilde u)
    		(\widetilde u_n-\widetilde u)
    		-\frac12F(\widetilde u_n-\widetilde u)
    		\right]dx\\
    		\geq{}&
    		\left(\frac1p-\frac1\theta\right)
    		\|\widetilde u_n-\widetilde u\|_{p,V_0}^p
    		+a_0	\left(\frac1q-\frac1\theta\right)
    		\|\widetilde u_n-\widetilde u\|_{q,V_0}^q\\
    		\geq{}&
    		C_0\left(
    		\|\widetilde u_n-\widetilde u\|_{p,V_0}^p
    		+
    		a_0\|\widetilde u_n-\widetilde u\|_{q,V_0}^q
    		\right),
    	\end{aligned}
    	\]
    	where $C_0=
    	\min\left\{
    	\frac1p-\frac1\theta,
    	\frac1q-\frac1\theta
    	\right\}>0.$
   Consequently, $\widetilde u_n\to\widetilde u$ strongly
   in $Y_{a_0,V_0}$. Hence, $u_n\to\widetilde u$ strongly
   in $Y_{a_0,V_0}$. By the uniqueness of the weak limit,
   we have $\widetilde u=u$. This completes the proof.
    \end{proof}


We now introduce some technical results that will be
used to establish the multiplicity of nonnegative
solutions to the modified problem \eqref{modiprbcon1}
by means of Lusternik-Schnirelmann category theory.

Let $\delta>0$ be sufficiently small such that
\[
\mathcal O_\delta
=
\bigl\{
x\in\mathbb R^N:
\operatorname{dist}(x,\mathcal O)\leq\delta
\bigr\}
\subset\Lambda.
\]
Let $\eta:[0,+\infty)\to[0,1]$ be a smooth
nonincreasing cut-off function satisfying
$\eta(s)=1$ for $0\leq s\leq\delta/2$,
$\eta(s)=0$ for $s\geq\delta$, and
$|\eta'(s)|\leq C$ for some $C>0$. For every $z\in\mathcal O$, we define
\[
\Psi_{\epsilon,z}(x)
=
\eta(|\epsilon x-z|)
u\left(\frac{\epsilon x-z}{\epsilon}\right),
\]
where $u$ is a positive ground state solution
of the autonomous problem \eqref{FinsAutoprcon1}. It follows from Lemma \ref{Lem:Nehari} that there exists
$t_\epsilon>0$ such that
\[
\max_{t\geq0}I_\epsilon(t\Psi_{\epsilon,z})
=
I_\epsilon(t_\epsilon\Psi_{\epsilon,z}).
\]
Consequently, we define the map
$\Phi_\epsilon:\mathcal O\to\mathcal N_\epsilon$ by
$\Phi_\epsilon(z)
=t_\epsilon\Psi_{\epsilon,z}.$

By the construction of $\Psi_{\epsilon,z}$,
it is clear that $\Phi_\epsilon(z)$ has
compact support for every $z\in\mathcal O$.
The following lemma establishes an important
relationship between the map $\Phi_\epsilon$
and the set $\mathcal O$.


\begin{lemma}\label{Lem:PhiEnergy}
	There holds
	\[
	\lim_{\epsilon\to0}I_\epsilon(\Phi_\epsilon(z))
	=c_{a_0,V_0}
	\quad\text{uniformly for }z\in\mathcal O.
	\]
\end{lemma}

\begin{proof}
   Arguing by contradiction, suppose that there exist
   $\sigma_0>0$, $\{z_n\}\subset\mathcal O$ and
   $\epsilon_n\to0$ such that
	\begin{equation}\label{eq:PhiCon1}
		\left|
		I_{\epsilon_n}(\Phi_{\epsilon_n}(z_n))
		-c_{a_0,V_0}
		\right|\geq\sigma_0 \quad \text{for every } n\in\mathbb N.
	\end{equation}
	
Considering the changes of variables
$\widetilde{x}=(\epsilon_nx-z_n)/\epsilon_n$
and $\widetilde{y}=(\epsilon_ny-z_n)/\epsilon_n$,
we observe that if
$\widetilde{x}\in B_{\delta/\epsilon_n}(0)$,
then $\epsilon_n\widetilde{x}\in B_\delta(0)$,
and hence $\epsilon_n\widetilde{x}+z_n
\in B_\delta(z_n)
\subset\mathcal O_\delta\subset\Lambda.$

	Since $g_{\epsilon_n}(x,s)=f(s)$ and
	$G_{\epsilon_n}(x,s)=F(s)$ for
	$x\in\Lambda_{\epsilon_n}$, and
	$\langle I_{\epsilon_n}'(t_{\epsilon_n}\Psi_{\epsilon_n,z_n}),
	t_{\epsilon_n}\Psi_{\epsilon_n,z_n}\rangle=0$,
	we obtain
	\begin{equation} \label{eq:etacon1}
	\begin{aligned}
		& t_{\epsilon_n}^p
		\int_{\mathbb R^N}
		\Big[
		H\big(\nabla(\eta(\epsilon_n|\widetilde{x}|)
		u(\widetilde{x}))\big)^p +
		V(\epsilon_n\widetilde{x}+z_n)
		|\eta(\epsilon_n|\widetilde{x}|)u(\widetilde{x})|^p
		\Big]\,d\widetilde{x}\\
		& +	t_{\epsilon_n}^q
		\int_{\mathbb R^N}
		a(\epsilon_n\widetilde{x}+z_n)
		\Big[
		H\big(\nabla(\eta(\epsilon_n|\widetilde{x}|)
		u(\widetilde{x}))\big)^q +
		V(\epsilon_n\widetilde{x}+z_n)
		|\eta(\epsilon_n|\widetilde{x}|)u(\widetilde{x})|^q
		\Big]\,d\widetilde{x}\\
		&=
		\int_{\mathbb R^N}  \left( \int_{\mathbb R^N}
		\frac{
			F(t_{\epsilon_n}\eta(\epsilon_n|\widetilde{y}|)
			u(\widetilde{y}))
		}{
			H^0(\widetilde{x}-\widetilde{y})^\mu
		}   	\,d\widetilde{y}  \right)
			f(t_{\epsilon_n}\eta(\epsilon_n|\widetilde{x}|)
		u(\widetilde{x}))
		t_{\epsilon_n}\eta(\epsilon_n|\widetilde{x}|)
		u(\widetilde{x}) \,d\widetilde{x}.
	\end{aligned}
	\end{equation}
By the properties of the Finsler norm $H$
and the Lebesgue dominated convergence theorem,
we obtain
\begin{equation}\label{eq:PhiCon2}
		\|\Psi_{\epsilon_n,z_n}\|_{p,\epsilon_n}^p
		=
		\int_{\mathbb R^N}
		\Big[
		H\big(\nabla(\eta(\epsilon_n|\widetilde{x}|)
		u(\widetilde{x}))\big)^p
		+
		V(\epsilon_n\widetilde{x}+z_n)
		|\eta(\epsilon_n|\widetilde{x}|)
		u(\widetilde{x})|^p
		\Big]\,d\widetilde{x}  \to \|u\|_{p,V_0}^p.
\end{equation}

Similarly, we have
\small \begin{equation}\label{eq:PhiCon3}
		\|\Psi_{\epsilon_n,z_n}\|_{q,a_{\epsilon_n}}^q
		=
		\int_{\mathbb R^N}
		a(\epsilon_n\widetilde{x}+z_n)
		\Big[
		H\big(\nabla(\eta(\epsilon_n|\widetilde{x}|)
		u(\widetilde{x}))\big)^q +
		V(\epsilon_n\widetilde{x}+z_n)
		|\eta(\epsilon_n|\widetilde{x}|)
		u(\widetilde{x})|^q
		\Big]\,d\widetilde{x}\\
		\to a_0\|u\|_{q,V_0}^q.
\end{equation}

Moreover, by $(f_2)$, $(f_3)$,
the Lebesgue dominated convergence theorem
and Proposition \ref{FHLS}, we deduce that
\begin{equation}\label{eq:PhiCon4}
		\int_{\mathbb R^N}\int_{\mathbb R^N}
		\frac{
			F(\eta(\epsilon_n|\widetilde{x}|)
			u(\widetilde{x}))
			F(\eta(\epsilon_n|\widetilde{y}|)
			u(\widetilde{y}))
		}{
			H^0(\widetilde{x}-\widetilde{y})^\mu
		}\,d\widetilde{x}\,d\widetilde{y}
	\to	\int_{\mathbb R^N}\int_{\mathbb R^N}
		\frac{F(u(x))F(u(y))}
		{H^0(x-y)^\mu}\,dx\,dy.
\end{equation}

We now show that $\{t_{\epsilon_n}\}$ is bounded.
Suppose, on the contrary, that $t_{\epsilon_n}\to+\infty$.
Since $u$ is positive, there exist a bounded measurable
set $D\subset\mathbb R^N$ of positive measure and
$\rho>0$ such that $u\geq\rho$ a.e. in $D$.
Moreover, $\eta(\epsilon_n|x|)=1$ on $D$
for all sufficiently large $n$.
By $(f_4)$, there exists $C>0$ such that
$F(s)\geq Cs^\theta$ for all sufficiently large $s$,
where $\theta>q$. Hence, using $(f_4)$ and
\eqref{eq:etacon1}--\eqref{eq:PhiCon3}, we obtain
\[
\begin{aligned}
	C(t_{\epsilon_n}^p+t_{\epsilon_n}^q)
	&\geq
	\int_D\int_D
	\frac{
		F(t_{\epsilon_n}u(y))
		f(t_{\epsilon_n}u(x))t_{\epsilon_n}u(x)
	}{
		H^0(x-y)^\mu
	}\,dy\,dx\\
	&\geq
	\theta\int_D\int_D
	\frac{
		F(t_{\epsilon_n}u(x))
		F(t_{\epsilon_n}u(y))
	}{
		H^0(x-y)^\mu
	}\,dy\,dx\\
	&\geq C_0t_{\epsilon_n}^{2\theta},
\end{aligned}
\]
for some $C_0>0$ independent of $n$. Since $2\theta>q$, this contradicts $t_{\epsilon_n}\to+\infty$. Hence, $\{t_{\epsilon_n}\}$ is bounded.

Furthermore, 
by $(f_2)$, $(f_3)$, \eqref{eq:etacon1} and Proposition \ref{FHLS}, we obtain
\[
t_{\epsilon_n}^p
\|\Psi_{\epsilon_n,z_n}\|_{p,\epsilon_n}^p
\leq C\left(t_{\epsilon_n}^{2p}
+t_{\epsilon_n}^{p+\tau}
+t_{\epsilon_n}^{2\tau}\right).
\]
In view of \eqref{eq:PhiCon2},
$\{t_{\epsilon_n}\}$ is bounded away from zero.
Consequently, up to a subsequence,
$t_{\epsilon_n}\to t_0>0$.

Passing to the limit in \eqref{eq:etacon1},
using \eqref{eq:PhiCon2}, \eqref{eq:PhiCon3},
the Lebesgue dominated convergence theorem
and Proposition \ref{FHLS}, we obtain
\[
	t_0^p\|u\|_{p,V_0}^p
	+a_0t_0^q\|u\|_{q,V_0}^q =
	\int_{\mathbb R^N}\int_{\mathbb R^N}
	\frac{F(t_0u(y))f(t_0u(x))t_0u(x)}
	{H^0(x-y)^\mu}\,dy\,dx.
\]
Thus, $t_0u\in\mathcal N_{a_0,V_0}$.
Since $u\in\mathcal N_{a_0,V_0}$,
the uniqueness of the positive Nehari scaling
implies that $t_0=1$. Consequently,
$t_{\epsilon_n}\to1$.

Finally, by \eqref{eq:PhiCon2}--\eqref{eq:PhiCon4},
$t_{\epsilon_n}\to1$, the Lebesgue dominated
convergence theorem and Proposition \ref{FHLS},
we deduce that
\[
\begin{aligned}
	I_{\epsilon_n}(\Phi_{\epsilon_n}(z_n))
	&\to
	\frac1p\|u\|_{p,V_0}^p
	+\frac{a_0}{q}\|u\|_{q,V_0}^q
	-\frac12
	\int_{\mathbb R^N}\int_{\mathbb R^N}
	\frac{F(u(x))F(u(y))}
	{H^0(x-y)^\mu}\,dx\,dy\\
	&=J_{a_0,V_0}(u)=c_{a_0,V_0},
\end{aligned}
\]
which contradicts \eqref{eq:PhiCon1}.
The proof is complete.
\end{proof}


We next introduce the barycentre map. Fix $\delta>0$ such that
$\mathcal O_\delta\subset\Lambda$, and choose $R=R(\delta)>0$
sufficiently large so that $\mathcal O_\delta\subset B_R(0)$.
Define $\Upsilon:\mathbb R^N\to\mathbb R^N$ by
\[
\Upsilon(x)=
\begin{cases}
	x, & \text{if } |x|\leq R,\\[2mm]
	\dfrac{Rx}{|x|}, & \text{if } |x|>R.
\end{cases}
\]
The barycentre map
$\beta_\epsilon:\mathcal N_\epsilon\to\mathbb R^N$
is then defined by
\[
\beta_\epsilon(u)=
\frac{\displaystyle\int_{\mathbb R^N}
	\Upsilon(\epsilon x)|u(x)|^p\,dx}
{\displaystyle\int_{\mathbb R^N}|u(x)|^p\,dx}.
\]

\begin{lemma}\label{Lem:Barycentre}
	The following convergence holds:
	\[
	\lim_{\epsilon\to0}\beta_\epsilon(\Phi_\epsilon(z))
	=z
	\quad\text{uniformly for }z\in\mathcal O.
	\]
\end{lemma}

\begin{proof}
	Suppose, by contradiction, that there exist
	$\sigma_0>0$, $\{z_n\}\subset\mathcal O$ and
	$\epsilon_n\to0$ such that
	\begin{equation}\label{Beta:Phi:epscontra1}
	\left|\beta_{\epsilon_n}(\Phi_{\epsilon_n}(z_n))
	-z_n\right|\geq\sigma_0
	\quad\text{for every }n\in\mathbb N.
	\end{equation}
	Recalling that
	$\Phi_{\epsilon_n}(z_n)
	=t_{\epsilon_n}\Psi_{\epsilon_n,z_n}$
	and performing the change of variables
	$\widetilde{x}=(\epsilon_nx-z_n)/\epsilon_n$,
	we obtain
	\[
		\beta_{\epsilon_n}(\Phi_{\epsilon_n}(z_n))-z_n=
		\frac{\displaystyle\int_{\mathbb R^N}
			\big[\Upsilon(\epsilon_n\widetilde{x}+z_n)-z_n\big]
			|\eta(\epsilon_n|\widetilde{x}|)|^p
			|u(\widetilde{x})|^p\,d\widetilde{x}}
		{\displaystyle\int_{\mathbb R^N}
			|\eta(\epsilon_n|\widetilde{x}|)|^p
			|u(\widetilde{x})|^p\,d\widetilde{x}}.
	\]
	
	By the choice of $R$, we have
	$\Upsilon(\epsilon_n\widetilde{x}+z_n)
	=\epsilon_n\widetilde{x}+z_n$
	on the support of $\eta(\epsilon_n|\widetilde{x}|)$.
	Therefore,
	\[ \beta_{\epsilon_n}(\Phi_{\epsilon_n}(z_n))-z_n =
		\frac{\displaystyle\int_{\mathbb R^N}
			\epsilon_n\widetilde{x}
			|\eta(\epsilon_n|\widetilde{x}|)|^p
			|u(\widetilde{x})|^p\,d\widetilde{x}}
		{\displaystyle\int_{\mathbb R^N}
			|\eta(\epsilon_n|\widetilde{x}|)|^p
			|u(\widetilde{x})|^p\,d\widetilde{x}}
		\to0,
	\]
	by the Lebesgue dominated convergence theorem,
	since $u\in L^p(\mathbb R^N)$ and
	$\epsilon_n|\widetilde{x}|
	|\eta(\epsilon_n|\widetilde{x}|)|^p\leq\delta$.
	This contradicts \eqref{Beta:Phi:epscontra1}
	and completes the proof.
\end{proof}


We now establish a compactness result, which will play
a crucial role in showing that solutions of the modified
problem \eqref{modiprbcon1} are also solutions of the original problem \eqref{Finsdblcon1}.

\begin{lemma}\label{Lem:Compactnessznhat}
	Let $\epsilon_n\to0$ and
	$\{u_n\}\subset\mathcal N_{\epsilon_n}$ be a sequence
	such that
	$I_{\epsilon_n}(u_n)\to c_{a_0,V_0}$.
	Then there exists a sequence
	$\{\widehat z_n\}\subset\mathbb R^N$ such that
	$v_n(x)=u_n(x+\widehat z_n)$ admits a convergent
	subsequence. Moreover, up to a subsequence,
	$z_n\to z\in\mathcal O$, where
	$z_n=\epsilon_n\widehat z_n$.
\end{lemma}

\begin{proof}
 Since $I_{\epsilon_n}(u_n)\to c_{a_0,V_0}>0$ and
 $\langle I_{\epsilon_n}'(u_n),u_n\rangle=0$,
 assumption $(g_3)$ and $q<2p$ imply that
 $\{u_n\}$ is uniformly bounded in
 $E_{a_{\epsilon_n}}$ and bounded away from zero. Arguing as in Lemma \ref{Lemintroyepscon1}, we deduce that
	there exist $R,\sigma>0$ and
	$\{\widehat z_n\}\subset\mathbb R^N$
	such that
	\[
	\liminf_{n\to\infty}
	\int_{B_R(\widehat z_n)}|u_n|^p\,dx
	\geq\sigma.
	\]
	Setting $v_n(x)=u_n(x+\widehat z_n)$,
	we may assume, up to a subsequence, that
	$v_n\rightharpoonup v \not \equiv 0$ in $Y_{a_0,V_0}$.
	By Lemma \ref{LemautoYa0V0}, there exists $t_n>0$
	such that $t_nv_n\in\mathcal N_{a_0,V_0}$. Since $V\geq V_0$, $a\geq a_0$ and
	$G_{\epsilon_n}(x,s)\leq F(s)$, we obtain
	\[
	c_{a_0,V_0}
	\leq J_{a_0,V_0}(t_nv_n)
	\leq I_{\epsilon_n}(t_nu_n)
	\leq I_{\epsilon_n}(u_n)
	\to c_{a_0,V_0}.
	\]
	Consequently,
	$J_{a_0,V_0}(t_nv_n)\to c_{a_0,V_0}$. In particular, setting $\widetilde v_n=t_nv_n$, we have $\widetilde v_n\rightharpoonup\widetilde v$ and $t_n\to t_0>0$. By the uniqueness of the weak limit, it follows that $\widetilde v=t_0v\not\equiv0$.
	Applying Lemma \ref{Lem:compactunsunYa0V0}, we deduce that $\widetilde v_n\to\widetilde v$
	strongly in $Y_{a_0,V_0}$.
	Consequently, $v_n\to v$ strongly
	in $Y_{a_0,V_0}$, with
	$J_{a_0,V_0}(\widetilde v)
	=c_{a_0,V_0}$ and
	$\langle J_{a_0,V_0}'(\widetilde v), \widetilde v \rangle=0$.

To complete the proof, let $z_n=\epsilon_n\widehat z_n$.
We first show that $\{z_n\}$ is bounded.
Suppose, by contradiction, that, up to a subsequence,
$|z_n|\to+\infty$. Since $\langle I_{\epsilon_n}'(u_n),u_n\rangle=0$
and $I_{\epsilon_n}(u_n)\to c_{a_0,V_0}>0$,
proceeding as in the proof of Lemma \ref{LemPSseqbcon1},
we deduce that there exists $n_0\in\mathbb N$ such that
$u_n\in\mathcal X$ for all $n\geq n_0$. Then, by Lemma \ref{Leml0Gep}, we have
\[
\sup_{n\geq n_0}
\left\|
\int_{\mathbb R^N}
\frac{G_{\epsilon_n}(y,u_n)}
{H^0(x-y)^\mu}\,dy
\right\|_{L^\infty(\mathbb R^N)}
\leq\frac{l_0}{2}.
\]
Choose $R>0$ such that $\Lambda\subset B_R(0)$,
for sufficiently large $n$, we have $|z_n|>2R$.
Thus, for every $x\in B_{R/\epsilon_n}(0)$,
$|\epsilon_nx+z_n|
\geq |z_n|-|\epsilon_nx|>R,$
which implies that $\epsilon_nx+z_n\notin\Lambda$. Hence, using $\langle I_{\epsilon_n}^\prime (u_n), u_n\rangle =0$,
$V\geq V_0$, $a\geq a_0$ and $(g_3)$,
we obtain
\begin{equation}\label{inq:vnz0inO}
\begin{aligned}
	\|v_n\|_{p,V_0}^p
	+a_0\|v_n\|_{q,V_0}^q
	&\leq
	\int_{\mathbb R^N}
	\left(
	\int_{\mathbb R^N}
	\frac{G(\epsilon_ny+z_n,v_n(y))}
	{H^0(x-y)^\mu}\,dy
	\right)
	g(\epsilon_nx+z_n,v_n(x))v_n(x)\,dx\\
	&\leq
	\frac{l_0}{2}
	\left[
	\int_{B_{R/\epsilon_n}(0)}
	g(\epsilon_nx+z_n,v_n)v_n\,dx
	+
	\int_{B_{R/\epsilon_n}^c(0)}
	g(\epsilon_nx+z_n,v_n)v_n\,dx
	\right]\\
	&\leq
	\frac{l_0}{2}
	\left[
	\frac{V_0}{l_0}
	\int_{B_{R/\epsilon_n}(0)}|v_n|^p\,dx
	+
	\int_{B_{R/\epsilon_n}^c(0)}
	g(\epsilon_nx+z_n,v_n)v_n\,dx
	\right]\\
	&\leq
	\frac{V_0}{2}\|v_n\|_{L^p(\mathbb R^N)}^p
	+o_n(1),
\end{aligned}
\end{equation}
where the last inequality follows from
$v_n\to v$ strongly in $Y_{a_0,V_0}.$ Consequently,
\[
\int_{\mathbb R^N}H(\nabla v_n)^p\,dx
+\frac{V_0}{2}\|v_n\|_{L^p(\mathbb R^N)}^p
+a_0\|v_n\|_{q,V_0}^q
\leq o_n(1).
\]
This implies that $v_n\to0$ in $Y_{a_0,V_0}$,
contradicting $v\not\equiv0$.
Therefore, $\{z_n\}$ is bounded and,
up to a subsequence, $z_n\to z_0\in\mathbb R^N$.

We now show that $z_0\in\mathcal O$. We first observe that $z_0\in\overline\Lambda$.
Indeed, if $z_0\notin\overline\Lambda$,
there exists $r>0$ such that
$B_r(z_0)\subset\Lambda^c$. Repeating the argument leading to \eqref{inq:vnz0inO}
with $B_{r/(2\epsilon_n)}(0)$, we again obtain
a contradiction. Next, suppose that $V(z_0)>V_0$ or
$a(z_0)>a_0$. Since $\widetilde v_n=t_nv_n\to\widetilde v
\not\equiv0$ strongly in $Y_{a_0,V_0}$,
using $(g_2)$ and Fatou's lemma, we obtain
\[
\begin{aligned}
	c_{a_0,V_0}
	=J_{a_0,V_0}(\widetilde v)
	<{}&
	\frac{1}{p}\|\widetilde v\|_{p,V(z_0)}^p
	+\frac{a(z_0)}{q}\|\widetilde v\|_{q,V(z_0)}^q
	      -\frac{1}{2}\int_{\mathbb R^N}
	\left(
	\int_{\mathbb R^N}
	\frac{F(\widetilde v(y))}
	{H^0(x-y)^\mu}\,dy
	\right)F(\widetilde v(x))\,dx\\
	\leq{}&
	\liminf_{n\to\infty}
	\Bigg[
	\frac{1}{p}\int_{\mathbb R^N}
	H(\nabla\widetilde v_n)^p\,dx
	     +\frac{1}{q}\int_{\mathbb R^N}
	a(\epsilon_nx+z_n)
	H(\nabla\widetilde v_n)^q\,dx\\
	&\qquad +\int_{\mathbb R^N}
	V(\epsilon_nx+z_n)
	\left(
	\frac{1}{p}|\widetilde v_n|^p
	+\frac{a(\epsilon_nx+z_n)}{q}
	|\widetilde v_n|^q
	\right)\,dx\\
	& \qquad -\frac{1}{2}\int_{\mathbb R^N}
	\left(
	\int_{\mathbb R^N}
	\frac{F(\widetilde v_n(y))}
	{H^0(x-y)^\mu}\,dy
	\right)F(\widetilde v_n(x))\,dx
	\Bigg] \\
	\leq{} & 
	\liminf_{n\to\infty}
	I_{\epsilon_n}(t_nu_n)
	\leq
	\liminf_{n\to\infty}
	I_{\epsilon_n}(u_n)
	=c_{a_0,V_0},
\end{aligned}
\]
which is a contradiction.
Therefore, $V(z_0)=V_0$ and $a(z_0)=a_0$.
Moreover, $(V_2)$ implies that
$z_0\notin\partial\Lambda$.
Hence, $z_0\in\mathcal O$, and
the proof is complete.
\end{proof}


Let $Q_\epsilon:\mathbb R^+\to\mathbb R^+$ be the function defined by
\[
Q_\epsilon
=\max_{z\in\mathcal O}
\left|I_\epsilon(\Phi_\epsilon(z))-c_{a_0,V_0}\right|.
\]
By Lemma \ref{Lem:PhiEnergy}, we have $Q_\epsilon\to0$ as
$\epsilon\to0$. We introduce the following subset of
$\mathcal N_\epsilon$:
\[
\widetilde{\mathcal N}_\epsilon
=\left\{
u\in\mathcal N_\epsilon:
I_\epsilon(u)\leq c_{a_0,V_0}+Q_\epsilon
\right\}.
\]
Clearly, $\Phi_\epsilon(z)\in
\widetilde{\mathcal N}_\epsilon$ for every
$z\in\mathcal O$. Thus,
$\widetilde{\mathcal N}_\epsilon$ is nonempty.

\begin{lemma} \label{Lem:limsupinfCon1}
	For every $\delta>0$, the following limit holds:
	\[
	\lim_{\epsilon\to0}
	\sup_{u\in\widetilde{\mathcal N}_\epsilon}
	\inf_{z\in\mathcal O_\delta}
	|\beta_\epsilon(u)-z|=0.
	\]
\end{lemma}

\begin{proof}
Suppose, by contradiction, that the conclusion fails.
Then there exist $\delta,\sigma>0$, $\epsilon_n\to0$
and $\{u_n\}\subset\widetilde{\mathcal N}_{\epsilon_n}$
such that
\[
\inf_{z\in\mathcal O_\delta}
|\beta_{\epsilon_n}(u_n)-z|\geq\sigma.
\]
Since $u_n\in\mathcal N_{\epsilon_n}$, we have
\[
c_{a_0,V_0}
\leq\max_{t\geq0}J_{a_0,V_0}(tu_n)
\leq\max_{t\geq0}I_{\epsilon_n}(tu_n)
=I_{\epsilon_n}(u_n)
\leq c_{a_0,V_0}+Q_{\epsilon_n}.
\]
Consequently,
$I_{\epsilon_n}(u_n)\to c_{a_0,V_0}$.
By Lemma \ref{Lem:Compactnessznhat}, there exists
a sequence $\{\widehat z_n\}\subset\mathbb R^N$
such that $v_n(x)=u_n(x+\widehat z_n)$
converges strongly to some $v\not\equiv0$
in $Y_{a_0,V_0}$. Moreover, up to a subsequence,
$z_n=\epsilon_n\widehat z_n\to z\in\mathcal O$.
By the definition of $\beta_{\epsilon_n}$,
a change of variables yields
\[
\begin{aligned}
	\beta_{\epsilon_n}(u_n)
	&=\frac{\displaystyle\int_{\mathbb R^N}
		\Upsilon(\epsilon_nx+z_n)
		|u_n(x+\widehat z_n)|^p\,dx}
	{\displaystyle\int_{\mathbb R^N}
		|u_n(x+\widehat z_n)|^p\,dx}\\
	&=z_n+
	\frac{\displaystyle\int_{\mathbb R^N}
		\big(\Upsilon(\epsilon_nx+z_n)-z_n\big)
		|v_n(x)|^p\,dx}
	{\displaystyle\int_{\mathbb R^N}|v_n(x)|^p\,dx}.
\end{aligned}
\]
Since $z_n\to z\in\mathcal O$, $\Upsilon(z)=z$,
and $v_n\to v$ strongly in $L^p(\mathbb R^N)$,
the boundedness and continuity of $\Upsilon$,
together with the dominated convergence theorem,
imply that
\[
\lim_{n\to\infty}
|\beta_{\epsilon_n}(u_n)-z_n|=0.
\]
Furthermore, $z_n\in\mathcal O_\delta$
for all sufficiently large $n$. Hence,
\[
\sigma\leq
\inf_{y\in\mathcal O_\delta}
|\beta_{\epsilon_n}(u_n)-y|
\leq|\beta_{\epsilon_n}(u_n)-z_n|
\to0,
\]
which is a contradiction. The proof is complete.
\end{proof}


To establish the multiplicity result, we recall two
classical results from Lusternik--Schnirelmann
category theory (see \cite{BenCer94,Wil96, CinLaz00}).

\begin{proposition}[see \cite{Wil96}] \label{Prop:LS1}
	Let $U$ be a complete $C^1$ Finsler manifold
	and $\varphi\in C^1(U,\mathbb R)$ be bounded
	from below. Suppose that
	$-\infty<\inf_U\varphi<d<k<+\infty$,
	$\varphi$ satisfies the Palais-Smale condition
	on $\varphi^k$, and $d$ is not a critical
	level of $\varphi$. Then
	\[
	\operatorname{card}
	\{u\in\varphi^d:\varphi'(u)=0\}
	\geq\operatorname{cat}_{\varphi^d}(\varphi^d),
	\]
	where $\varphi^d=\{u\in U:\varphi(u)\leq d\}$.
\end{proposition}

The following topological result relates the
category of a sublevel set to that of a
prescribed subset of $\mathbb R^N$.

\begin{proposition}[see \cite{BenCer94, CinLaz00}]\label{Prop:LS2}
	Let $\Omega,\Omega_1$ and $\Omega_2$ be
	closed sets with $\Omega_1\subset\Omega_2$.
	Suppose that there exist continuous maps
	$\phi:\Omega_1\to\Omega$ and
	$\pi:\Omega\to\Omega_2$ such that
	$\pi\circ\phi$ is homotopic to the inclusion
	$\Omega_1\hookrightarrow\Omega_2$. Then
	\[
	\operatorname{cat}_{\Omega}(\Omega)
	\geq\operatorname{cat}_{\Omega_2}(\Omega_1).
	\]
\end{proposition}

We now apply the above results to obtain
multiple positive solutions of the modified
problem \eqref{modiprbcon1}. Since $\mathcal N_\epsilon$
is not necessarily a $C^1$-manifold, we work with
the reduced functional $\Psi_\epsilon$ defined on
$\mathbb S_\epsilon^+$. By Lemma \ref{Lem:Nehari},
$m_\epsilon:\mathbb S_\epsilon^+\to\mathcal N_\epsilon$
is a homeomorphism, and the critical points of
$\Psi_\epsilon$ correspond to nontrivial critical
points of $I_\epsilon$. Moreover, Lemma
\ref{Lem:Nehari}--$(iv)$ ensures that the sublevel
sets of $\Psi_\epsilon$ stay away from
$\partial\mathbb S_\epsilon^+$.
Combining this correspondence with the
preceding category estimates, we obtain
the following multiplicity result.

\begin{lemma}\label{Lem:LSMultiplicity}
	For every $\delta>0$ such that
	$\mathcal O_\delta\subset\Lambda$,
	there exists $\epsilon_\delta>0$ such that,
	for every $\epsilon\in(0,\epsilon_\delta)$,
	the modified problem \eqref{modiprbcon1} admits at least
	$\operatorname{cat}_{\mathcal O_\delta}(\mathcal O)$ distinct positive solutions.
\end{lemma}

\begin{proof}
	For each $\epsilon>0$, define
	$\pi_\epsilon:\mathcal O\to\mathbb S_\epsilon^+$ by
	\[
	\pi_\epsilon(z)=m_\epsilon^{-1}(\Phi_\epsilon(z)).
	\]
	By Lemma \ref{Lem:Nehari}--$(iii)$, $\pi_\epsilon$
	is continuous. Moreover, Lemma \ref{Lem:PhiEnergy}
	yields
	\[
	\lim_{\epsilon\to0}\Psi_\epsilon(\pi_\epsilon(z))
	=\lim_{\epsilon\to0}I_\epsilon(\Phi_\epsilon(z))
	=c_{a_0,V_0}
	\quad\text{uniformly in }z\in\mathcal O.
	\]
	Set $Q_\epsilon=\sup_{z\in\mathcal O}
	\left|\Psi_\epsilon(\pi_\epsilon(z))
	-c_{a_0,V_0}\right|$, so that
	$Q_\epsilon\to0$ as $\epsilon\to0$.
	If $\Psi_\epsilon$ has infinitely many critical
	points, the conclusion follows immediately.
	Otherwise, we choose
	$\widehat Q_\epsilon\in(Q_\epsilon,Q_\epsilon+\epsilon)$
	such that $d_\epsilon=c_{a_0,V_0}+\widehat Q_\epsilon$
	is not a critical level of $\Psi_\epsilon$.
	Consider the sublevel set
	\[
	\widetilde{\mathbb S}_\epsilon^+
	=\left\{u\in\mathbb S_\epsilon^+:
	\Psi_\epsilon(u)\leq d_\epsilon\right\}.
	\]
	Clearly, $\pi_\epsilon(\mathcal O)
	\subset\widetilde{\mathbb S}_\epsilon^+$.
	By Lemma \ref{Lem:Nehari}--$(iv)$, this sublevel
	stays away from $\partial\mathbb S_\epsilon^+$,
	while Lemma \ref{Lem:PsicompactPS} ensures the
	Palais-Smale condition.
	
	Since $\widehat Q_\epsilon\to0$, the argument
	of Lemma \ref{Lem:limsupinfCon1}, based on
	Lemma \ref{Lem:Compactnessznhat}, remains
	valid for this sublevel. Thus, by Lemmas
	\ref{Lem:Nehari}--$(iii)$, \ref{Lem:PhiEnergy}
	and \ref{Lem:limsupinfCon1}, there exists
	$\epsilon_\delta>0$ such that, for every
	$\epsilon\in(0,\epsilon_\delta)$, the following
	diagram is well defined:
	\[
	\mathcal O
	\xrightarrow{\pi_\epsilon}
	\widetilde{\mathbb S}_\epsilon^+
	\xrightarrow{m_\epsilon}
	m_\epsilon(\widetilde{\mathbb S}_\epsilon^+)
	\xrightarrow{\beta_\epsilon}
	\mathcal O_\delta.
	\]
	Here, the last mapping is well defined by
	applying the argument of Lemma
	\ref{Lem:limsupinfCon1} with $\delta/2$.
	Moreover, by Lemma \ref{Lem:Barycentre},
	there exists a continuous map
	$\theta_\epsilon:\mathcal O\to\mathbb R^N$
	such that $\beta_\epsilon(\Phi_\epsilon(z))
	=z+\theta_\epsilon(z),$ and
	$\sup_{z\in\mathcal O}|\theta_\epsilon(z)|\to0.$
	Thus, choosing $\epsilon>0$ sufficiently small,
	we define
	\[
	\mathcal P(t,z)=z+(1-t)\theta_\epsilon(z),
	\qquad (t,z)\in[0,1]\times\mathcal O.
	\]
	Then $\mathcal P:[0,1]\times\mathcal O
	\to\mathcal O_\delta$ is a continuous homotopy
	satisfying
	$\mathcal P(0,z)=\beta_\epsilon(\Phi_\epsilon(z))$
	and $\mathcal P(1,z)=z$ for all $z\in\mathcal O$.
	Consequently,
	$\beta_\epsilon\circ m_\epsilon\circ\pi_\epsilon$
	is homotopic to the inclusion
	$\mathcal O\hookrightarrow\mathcal O_\delta$.
	Applying Proposition \ref{Prop:LS2}, we obtain
	\[
	\operatorname{cat}_{\widetilde{\mathbb S}_\epsilon^+}
	(\widetilde{\mathbb S}_\epsilon^+)
	\geq\operatorname{cat}_{\mathcal O_\delta}(\mathcal O).
	\]
	
	On the other hand, since $d_\epsilon$ is not
	a critical level of $\Psi_\epsilon$ and
	Lemma \ref{Lem:PsicompactPS} guarantees the
	Palais-Smale condition, we may apply
	Proposition \ref{Prop:LS1} to conclude that
	$\Psi_\epsilon$ possesses at least
	$\operatorname{cat}_{\widetilde{\mathbb S}_\epsilon^+}
	(\widetilde{\mathbb S}_\epsilon^+)$
	distinct critical points. Therefore,
	by Lemma \ref{Lem:Nehari}--$(iii)$ and the
	critical-point correspondence for
	$\Psi_\epsilon$, we deduce that $I_\epsilon$
	admits at least
	$\operatorname{cat}_{\mathcal O_\delta}(\mathcal O)$
	distinct nontrivial critical points.
	These correspond to distinct positive solutions
	of the modified problem \eqref{modiprbcon1}.
	This completes the proof.
\end{proof}


\begin{lemma}\label{Lem:vnH0Linf}
	Let $\epsilon_n\to0$ and let
	$\{u_n\}\subset\widetilde{\mathcal N}_{\epsilon_n}$
	be a sequence of solutions of the modified
	problem \eqref{modiprbcon1}. Then
	$v_n(x)=u_n(x+\widehat z_n)$ belongs to
	$L^\infty(\mathbb R^N)$, and there exists
	$C>0$, independent of $n$, such that
	$\|v_n\|_{L^\infty(\mathbb R^N)}\leq C$ for all $n\in\mathbb N,$
	where $\{\widehat z_n\}$ is given by
	Lemma \ref{Lem:Compactnessznhat}. Moreover,
	\[
	\lim_{H^0(x)\to\infty}v_n(x)=0
	\quad\text{uniformly in }n\in\mathbb N.
	\]
\end{lemma}

\begin{proof}
	Since $u_n\in\widetilde{\mathcal N}_{\epsilon_n}$,
	we have $c_{a_0,V_0}\leq I_{\epsilon_n}(u_n)
	\leq c_{a_0,V_0}+Q_{\epsilon_n},$
	where $Q_{\epsilon_n}\to0$. Consequently,
	$I_{\epsilon_n}(u_n)\to c_{a_0,V_0}$.
	By Lemma \ref{Lem:Compactnessznhat},
	there exists $\{\widehat z_n\}\subset\mathbb R^N$
	such that, up to a subsequence,
	$\epsilon_n\widehat z_n\to z_0\in\mathcal O$
	and $v_n=u_n(\cdot+\widehat z_n)$ converges
	strongly in $Y_{a_0,V_0}$.
	Proceeding as in the proof of Lemma 5.4,
	the uniform Moser iteration estimates yield
	the asserted $L^\infty$-bound and uniform
	decay of $\{v_n\}$. This completes the proof.
\end{proof}

We are now in a position to complete the
proof of Theorem \ref{Mainthm2Con1}.

\begin{proof}[\textbf{Proof of Theorem \ref{Mainthm2Con1}}]
	Let $\delta>0$ be such that $\mathcal O_\delta\subset\Lambda$.
	We first show that there exists $\overline\epsilon_\delta>0$
	such that, for every $\epsilon\in(0,\overline\epsilon_\delta)$
	and every positive solution $u_\epsilon$ of the modified
	problem \eqref{modiprbcon1} satisfying
	$I_\epsilon(u_\epsilon)\leq c_{a_0,V_0}+\widehat Q_\epsilon$,
	we have
	\begin{equation}\label{eq:penalizationMultiplicity}
		\|u_\epsilon\|_{L^\infty(\Lambda_\epsilon^c)}<d_0.
	\end{equation}
	
	Assume, by contradiction, that for some sequence
	$\{\epsilon_n\}$ with $\epsilon_n\to0$, we can find
	$u_{\epsilon_n}=u_n$ such that
	\begin{equation}\label{Iepsilonnund0contra}
		I_{\epsilon_n}'(u_n)=0
		\quad\text{and}\quad
		\|u_n\|_{L^\infty(\Lambda_{\epsilon_n}^c)}
		\geq d_0.
	\end{equation}
	
	Since $u_n\in\mathcal N_{\epsilon_n}$ and
	$c_{a_0,V_0}\leq I_{\epsilon_n}(u_n)
	\leq c_{a_0,V_0}+\widehat Q_{\epsilon_n},$
	where $\widehat Q_{\epsilon_n}\to0$, we obtain
	$I_{\epsilon_n}(u_n)\to c_{a_0,V_0}$.
	By Lemma \ref{Lem:Compactnessznhat}, there exists
	a sequence $\{\widehat z_n\}\subset\mathbb R^N$
	such that, up to a subsequence,
	$\epsilon_n\widehat z_n\to z_0\in\mathcal O$
	and $v_n=u_n(\cdot+\widehat z_n)$ converges
	strongly to some $v\not\equiv0$ in $Y_{a_0,V_0}$.
	
	Since $z_0\in\mathcal O\subset\Lambda$,
	we may choose $r>0$ such that
	$B_{2r}(z_0)\subset\Lambda$. Consequently,
	for all sufficiently large $n$,
	$B_{r/\epsilon_n}(\widehat z_n)
	\subset\Lambda_{\epsilon_n}$ and 
	$\Lambda_{\epsilon_n}^c
	\subset B_{r/\epsilon_n}^c(\widehat z_n).$
	By Lemma \ref{Lem:vnH0Linf}, we deduce that
	$\|u_n\|_{L^\infty(\Lambda_{\epsilon_n}^c)}
		\leq
		\sup_{|x|\geq r/\epsilon_n}v_n(x)
		\to0,$
	which contradicts \eqref{Iepsilonnund0contra}.
	Thus, \eqref{eq:penalizationMultiplicity} holds.
	
	Let $\epsilon_\delta>0$ be given by Lemma \ref{Lem:LSMultiplicity}
	and set
	$\widehat\epsilon_\delta
	=\min\{\epsilon_\delta,\overline\epsilon_\delta\}$.
	For every $\epsilon\in(0,\widehat\epsilon_\delta)$,
	Lemma \ref{Lem:LSMultiplicity} guarantees at least
	$\operatorname{cat}_{\mathcal O_\delta}(\mathcal O)$
	distinct positive solutions of the modified problem \eqref{modiprbcon1}.
	Since these solutions satisfy
	\eqref{eq:penalizationMultiplicity}, the definition
	of the penalized nonlinearity implies that they
	also solve the original problem \eqref{Finsdblcon1}.
	Therefore, problem \eqref{Finsdblcon1} admits at least
	$\operatorname{cat}_{\mathcal O_\delta}(\mathcal O)$
	distinct positive solutions.
	
	Finally, the concentration behavior of these
	solutions follows by proceeding as in the proof
	of Theorem \ref{MainTheorem1con1}, using Lemmas
	\ref{Lem:Compactnessznhat} and \ref{Lem:vnH0Linf}.
	This completes the proof.
\end{proof}



\subsection*{Acknowledgements}
Monti Das was supported by the Prime Minister’s Research Fellowship (PMRF ID: 1903301), Ministry of Education, Government of India, during her research at the Indian Institute of Technology Guwahati.


\end{document}